\documentclass[a4paper,11pt]{amsart}

\usepackage[english]{babel}
\usepackage[T1]{fontenc}
\usepackage{lmodern}
\usepackage{microtype}
\usepackage[margin=3cm]{geometry}
\usepackage{amsmath,amssymb,amsthm}
\usepackage{graphicx}
\usepackage{tikz-cd}
\usetikzlibrary{babel}
\usepackage{float}
\usepackage[colorlinks=true,linkcolor=black,citecolor=black,urlcolor=black]{hyperref}

\newtheorem{thm}{Theorem}[section]

\newtheorem{manualtheoreminner}{Theorem}
\newenvironment{thmsinnum}[1]{%
	\renewcommand\themanualtheoreminner{#1}%
	\manualtheoreminner
}{%
	\endmanualtheoreminner
}

\newtheorem{prop}[thm]{Proposition}
\newtheorem{lemma}[thm]{Lemma}
\newtheorem{cor}[thm]{Corollary}

\theoremstyle{definition}

\newtheorem{rmk}{Remark}[section]

\newcommand{\A}{\mathbb{A}}
\newcommand{\R}{\mathbb{R}}
\newcommand{\N}{\mathbb{N}}
\newcommand{\Z}{\mathbb{Z}}

\newcommand{\bbS}{\mathbb{S}}
\newcommand{\Sone}{\bbS^1}

\newcommand{\cA}{\mathcal{A}}
\newcommand{\cI}{\mathcal{I}}

\newcommand{\cU}{\mathcal{U}}

\newcommand{\cX}{\mathcal{X}}
\newcommand{\cC}{\mathcal{C}}
\newcommand{\cR}{\mathcal{R}}

\newcommand{\cE}{\mathcal{E}}
\newcommand{\cM}{\mathcal{M}}

\DeclareMathOperator{\Interior}{Int}

\DeclareMathOperator{\Cl}{Cl}
\DeclareMathOperator{\Fill}{Fill}
\DeclareMathOperator{\Homeo}{Homeo}
\DeclareMathOperator{\Fix}{Fix}
\DeclareMathOperator{\pr}{pr}

\title{Chaotic seas and instability regions in the annulus}
\author{Favio Pirán}
\address{IMERL, Facultad de Ingeniería, Universidad de la República, Uruguay}
\date{}

\begin{document}
	

\begin{abstract}
	For non-wandering homeomorphisms of the annulus isotopic to the identity, we prove that the existence of a Birkhoff instability region is equivalent to the existence of a geometric rotational horseshoe, with a generating rectangle embedded in the annulus itself or a finite annular cover after taking an iterate. The passage from instability to horseshoes uses forcing theory and does not require the non-wandering hypothesis. Conversely, under the non-wandering hypothesis, the global stable and unstable structures of a geometric rotational horseshoe generate two chaotic seas that coincide and determine a regular Birkhoff instability region. Their dense global continua provide geometric counterparts of stable and unstable manifolds. The resulting sea is externally topologically mixing, and its complementary periodic islands have geometry constrained by rotation.
	
	These structures lead to three applications. First, every bounded Birkhoff instability region contains a Mather instability subregion, without differentiability or a non-wandering assumption. Second, in the non-wandering setting, when the associated instability region is bounded, the chaotic sea itself contains Aubry--Mather sets realizing all its rotation numbers, as well as periodic orbits realizing every rational one. Finally, for Aubry--Mather sets contained in the intersection of the sea and the Mather region, we construct orbits connecting their invariant extensions with prescribed backward and forward rotation numbers, together with homoclinic orbits to these extensions.
\end{abstract}
	\maketitle
	\tableofcontents


\section{Introduction}

Franks and Handel's work on area-preserving surface diffeomorphisms established fundamental links between recurrence, rotation and the restrictions imposed by zero entropy \cite{Franks_2003,Franks_2012}. Le Calvez and Tal's forcing theory made it possible to study these links for surface homeomorphisms through transverse foliations and admissible trajectories \cite{fabiopatriceforcing}. Their subsequent work constructs topological horseshoes and gives criteria for their existence in terms of rotation and Birkhoff recurrence \cite{fabiopatricehorseshoes}. In particular, this theory produces horseshoes inside Birkhoff instability regions.

The horseshoe construction takes place in the universal cover of the domain of a maximal isotopy. For the closed annulus, Conejeros and Tal's argument \cite[Section~6.1.2]{Conejeros2019Applications}, adapted by Addas-Zanata and Tal in \cite[Proposition~2]{fabiosalvadorMather}, ensures that the relevant covering transformation has nonzero annular displacement. Guih\'eneuf describes the geometric horseshoe through rectangles and Markovian intersections in this covering space \cite[Theorem~B.19]{GuiHDR}; see also \cite{GuiheneufRotationalHyperbolic}. In the appendix, we first present an argument due to Fabio Tal that gives the required transverse intersection with nonzero annular displacement for arbitrary Birkhoff instability regions. We then obtain a geometric rotational horseshoe with a generating rectangle embedded in the annulus itself or a suitable finite annular cover, after taking an iterate.

This brings the horseshoes supplied by forcing into a geometric framework already present in differentiable dynamics. Hockett and Holmes \cite{HockettHolmes} construct rotational horseshoes from rotary transverse homoclinic orbits and use them to realize intervals of rotation numbers. Geometric rotational horseshoes also arise for attracting circloids with nondegenerate rotation interval \cite{passpotrsamb}, while Passeggi and Tal give criteria for rotational chaos \cite{passeggi2023weak} that support computer-assisted proofs in concrete systems \cite{condannchaoscap,capllavpass}. Our starting point is the rectangular geometry of the horseshoe, independently of the mechanism producing it.

We then study the converse direction: the global instability generated by a geometric rotational horseshoe. Its natural stable and unstable structures define two closed, connected, essential invariant sets, the \emph{stable} and \emph{unstable chaotic seas} $\mathcal S^s(R)$ and $\mathcal S^u(R)$, where $R$ is the generating rectangle. Each sea is the closure of any one of a large class of global stable or unstable continua. These constructions require no non-wandering assumption. Under that hypothesis, the two seas coincide and determine a regular Birkhoff instability region. These global structures will also allow us to construct Mather instability regions, realize rotation numbers within the chaotic sea, and obtain connecting orbits between invariant extensions of Aubry--Mather sets.

We write $\Homeo_0(\A)$ for annulus homeomorphisms isotopic to the identity, with subscript $\mathrm{nw}$ for the non-wandering ones. An invariant open annulus has \emph{Birkhoff-related} ends if positive iterates connect every pair of end neighborhoods in both directions. A \emph{Birkhoff instability region} additionally contains periodic points of different rotations.

An essential open annulus is called \emph{regular} if each of its boundary components in $\A$ is the boundary of a circloid. In the bounded case, its lower and upper boundaries are the boundaries of two disjoint circloids. Recall that a circloid is an essential annular continuum that contains no strictly smaller essential annular continuum.

\begin{thmsinnum}{A}
	\label{thm:chaotic-seas-main-A}
	Let $f\in\Homeo_{0,\mathrm{nw}}(\A)$ admit a rotational horseshoe with generating rectangle $R$. Then
	\[
	\mathcal S^u(R)=\mathcal S^s(R).
	\]
	Also, this set determines a regular Birkhoff instability region $\cI(R)$, with $\mathcal S(R)\subset\Cl(\cI(R))$.
\end{thmsinnum}

Together with Theorem~\ref{thm:app-birkhoff-markov}, Theorem~A shows that, in the non-wandering setting, the existence of a Birkhoff instability region is equivalent to the existence of a geometric rotational horseshoe, allowing an iterate and a finite annular cover. The passage from a Birkhoff instability region to a horseshoe does not require the non-wandering hypothesis.

It is shown that the common sea $\mathcal S(R)$ is externally topologically mixing: for any open sets $U,V$ meeting it, $f^n(U)\cap V\neq\emptyset$ for every sufficiently large $n$. Its inessential complementary components are periodic islands. When $\cI(R)$ is bounded, islands rotating differently from both boundary circloids have bounded lifts, uniformly for bounded periods. Within $\cI(R)$, the sea is exactly the set of dynamically essential points. This connects our geometric construction with the description of chaotic regions and islands by J\"ager and Koropecki--Tal \cite{JagerEllipticStars,KoropeckiStrictly}. Theorem~A also complements our joint work with Passeggi \cite{articuloconrata}: there, criteria producing instability regions yield rotational chaos; here, a geometric rotational horseshoe determines an instability region.

\medskip

The global stable and unstable continua provide geometric tools analogous to invariant manifolds for constructing connecting orbits. Their first application is the passage from Birkhoff to Mather instability, which does not require the non-wandering hypothesis. A \emph{Mather instability region} is a Birkhoff instability region containing an orbit converging from its lower end to its upper end and another converging in the reverse direction, as time runs from $-\infty$ to $+\infty$. Mather obtained such connections for area-preserving twist maps \cite{MatherConnectingOrbits}. Conejeros and Tal discuss the problem of relating the two notions of instability \cite{Conejeros2019Applications}, and Addas-Zanata and Tal proved the existence of a Mather subregion inside a Birkhoff instability region for $C^{1+\varepsilon}$ diffeomorphisms with nondegenerate rotation interval \cite[Theorem~1]{fabiosalvadorMather}. We extend this conclusion to homeomorphisms.

\begin{thmsinnum}{B}
	\label{thm:chaotic-seas-main-B}
	Let $f\in\Homeo_0(\A)$, and let $\mathcal A\subset\A$ be a bounded invariant open annulus whose ends are Birkhoff-related. If $\mathcal A$ contains two recurrent points with different rotation numbers, then it contains a Mather instability region $\cM$.
\end{thmsinnum}

Returning to the non-wandering setting, assume that $\cI(R)$ is bounded. The Mather region constructed inside it retains the full rotation set:
\[
\rho_{\cM}(F)=\rho_{\cI(R)}(F)=\rho_{\mathcal S(R)}(F),
\]
where $F$ is a fixed lift of $f$. Combining Conejeros and Tal's realization theorem \cite{Conejeros2019Applications} with the geometry of the islands, we show that the chaotic sea itself contains sets realizing all its rotation numbers. Following their terminology, an \emph{Aubry--Mather set with rotation number $\alpha$} is a nonempty compact invariant set all of whose points have rotation number $\alpha$.

\begin{thmsinnum}{C}
	\label{thm:chaotic-seas-main-C}
	Let $f\in\Homeo_{0,\mathrm{nw}}(\A)$ admit a rotational horseshoe with generating rectangle $R$, and assume that $\cI(R)$ is bounded. Every number in $\rho_{\mathcal S(R)}(F)$ is realized by an Aubry--Mather set contained in $\mathcal S(R)$. For rational numbers, this set can be chosen to be a periodic orbit.
\end{thmsinnum}

Finally, under the hypotheses of Theorem~C, we use the stable and unstable continua to construct connecting and homoclinic orbits associated with Aubry--Mather sets in $\mathcal S(R)\cap\cM$. Each such set $Q_\alpha$ has an \emph{invariant extension} $\widehat Q_\alpha$: the largest compact invariant subset of $\cI(R)$ containing $Q_\alpha$ whose connected components all meet $Q_\alpha$. We prove that this extension exists, lies in $\cM$, and is itself an Aubry--Mather set with rotation number $\alpha$.

\begin{thmsinnum}{D}
	\label{thm:chaotic-seas-main-D}
	Let $Q_\alpha,Q_\beta\subset\mathcal S(R)\cap\cM$ be Aubry--Mather sets with rotation numbers $\alpha$ and $\beta$. There exists an orbit in $\cM$ approaching $\widehat Q_\alpha$ in backward time and $\widehat Q_\beta$ in forward time. Each extension $\widehat Q_\alpha$ also admits a homoclinic orbit outside $\widehat Q_\alpha$.
\end{thmsinnum}

Here approaching a compact set means that the distance to it tends to zero. The connecting orbit has backward rotation number $\alpha$ and forward rotation number $\beta$; the homoclinic orbit approaches the same extension in both directions. Realizing sets in $\mathcal S(R)\cap\cM$ exist for every rotation number of the sea except possibly the two prime-ends rotation numbers of $\cM$. For rational numbers, these sets can be chosen to be periodic orbits. At either prime-ends rotation number, the connecting-orbit construction also applies whenever such a realizing set is chosen.

\medskip
\noindent\textbf{Organization of the article.} Section~\ref{ch:chaotic-seas-preliminaries} gives the preliminaries. Sections~\ref{ch:chaotic-seas-horseshoe-structure} and~\ref{ch:chaotic-seas-instability-regions} develop the horseshoe geometry and chaotic seas. Section~\ref{ch:chaotic-seas-nonwandering} proves the results on instability regions, realization and connections; the appendix establishes the passage from forcing to geometric rotational horseshoes.

\medskip
\noindent\textbf{Acknowledgements.} I am grateful to Fabio Tal, Pierre-Antoine Guih\'eneuf, and Alejandro Passeggi for many fruitful conversations that helped clarify the proofs and enrich the results presented in this article.

\medskip
\noindent\textbf{Use of artificial intelligence.} During the preparation of this article, I used artificial intelligence tools to assist with revising the exposition and critically reviewing mathematical arguments, including identifying possible gaps and discussing corrections. I take full responsibility for the final text and the mathematical arguments presented.

\section{Preliminaries}
\label{ch:chaotic-seas-preliminaries}

In this section, we collect the notions and results that will be used throughout this article. We begin by recalling the basic topology of the annulus and the elements of rotation theory that will be needed later. We then introduce Birkhoff and Mather regions of instability, recall the prime-ends compactification and the fixed point index, and finally review the definition and basic properties of rotational horseshoes. The latter will provide the starting point for the more explicit constructions developed in the next section.

\subsection{The annulus}

Throughout this article, we model the annulus as
\[
\A:=\Sone\times\R,
\]
where $\Sone=\R/\Z$. We denote by
\[
\pi:\R^2\longrightarrow\A
\]
the universal covering projection. For each $i\in\Z$, we denote by
\[
T_i:\R^2\longrightarrow\R^2,
\qquad
T_i(x)=x+(i,0),
\]
the corresponding deck transformation. In particular, the group of deck transformations of $\pi$ is $\{T_i:i\in\Z\}$, with
\[
T_i\circ T_j=T_{i+j}.
\]
We denote by $\pr_i:\R^2\to\R$ the projection onto the $i$-th coordinate, $i=1,2$. The two ends of $\A$ are denoted by $+\infty$ and $-\infty$, according to the second coordinate. The end compactification
\[
\A\cup\{+\infty,-\infty\}
\]
is homeomorphic to $S^2$.

We now fix some terminology for subsets of $\A$.

\begin{itemize}
	\item An \emph{arc} is a subset of $\A$ homeomorphic to $[0,1]$. The images of $0$ and $1$ under such a homeomorphism are called its endpoints.
	\item An \emph{essential set} is any connected set that cannot be contained in an open topological disk of $\A$.
	\item A \emph{continuum} is a compact connected subset of $\A$.
	\item An \emph{annular continuum} is an essential continuum whose complement consists of two connected components, each of which is a neighborhood of one end of the annulus.
	\item A \emph{circloid} is an annular continuum that contains no proper essential annular continuum.
	\item A \emph{cofrontier} is a circloid with empty interior.
\end{itemize}

Notice that a continuum is essential if and only if it separates the two ends of $\A$.

\medskip

Given an annular continuum $\cA$, we denote by $\cU^+(\cA)$ and $\cU^-(\cA)$ the connected components of $\A\setminus\cA$ containing neighborhoods of the ends $+\infty$ and $-\infty$, respectively. Both $\cU^+(\cA)$ and $\cU^-(\cA)$ are open annuli.

\medskip

There is a natural partial order $\preccurlyeq$ on circloids. Given two circloids $\cC_1$ and $\cC_2$, we write
\[
\cC_1\preccurlyeq\cC_2
\quad\text{if and only if}\quad
\cC_1\subseteq \cU^-(\cC_2) \cup \cC_2.
\]

A \emph{regular annulus} is an open essential subannulus of $\A$ which is either $\A$ itself, of the form $\cU^\pm(\cC)$ for some circloid $\cC$, or of the form
\[
\cU^+(\cC^-)\cap\cU^-(\cC^+),
\]
where $\cC^-$ and $\cC^+$ are two disjoint circloids with $\cC^-\preccurlyeq\cC^+$.

Every annular continuum $\cA$ contains a unique maximum circloid $\cC^+_{\cA}$ and a unique minimum circloid $\cC^-_{\cA}$ with respect to this order, called the \emph{upper} and \emph{lower circloids} of $\cA$, respectively. In particular, every circloid $\cC\subseteq\cA$ satisfies
\[
\cC^-_{\cA}\preccurlyeq\cC\preccurlyeq\cC^+_{\cA}.
\]
This standard fact follows, for instance, from Lemma~3.2 of \cite{JagerToralHomeo}.

Given two distinct circloids $\cC^-$ and $\cC^+$ with $\cC^-\preccurlyeq\cC^+$, we define the \emph{region between $\cC^-$ and $\cC^+$} by
\[
\cR(\cC^-,\cC^+)
:=
\cU^+(\cC^-)\cap\cU^-(\cC^+),
\]
and the \emph{annular continuum delimited by $\cC^-$ and $\cC^+$} by
\[
\cA(\cC^-,\cC^+)
:=
\Cl\bigl(\cU^+(\cC^-)\bigr)
\cap
\Cl\bigl(\cU^-(\cC^+)\bigr).
\]
The region $\cR(\cC^-,\cC^+)$ is nonempty. When $\cC^-$ and $\cC^+$ are disjoint, it is a regular annulus; when they intersect, it is a union of open topological disks.

For a closed connected set $V\subset\A$, we define $\Fill(V)$ as the union of $V$ with all connected components of $\A\setminus V$ that are open topological disks.

\subsection{Rotation theory}

We denote by $\Homeo_0(\A)$ the set of homeomorphisms isotopic to the identity. If $f\in\Homeo_0(\A)$ and $F:\R^2\to\R^2$ is a lift of $f$, then
\[
F(x+(1,0))=F(x)+(1,0)
\]
for every $x\in\R^2$. Every other lift of $f$ differs from $F$ by an integer translation.

For each lift $F$, its \emph{rotation set} $\rho(F)$ is defined by
\[
\rho(F)=
\left\{
\lim_i
\frac{\pr_1\left(F^{n_i}(x_i)-x_i\right)}{n_i}
:
n_i\nearrow+\infty,\ x_i\in\R^2
\right\}.
\]
The rotation set is always a closed interval, possibly trivial or unbounded; see, for instance, \cite{passeggi2023weak}. The rotation set associated with any other lift of $f$ is obtained from $\rho(F)$ by an integer translation.

If $\cX\subseteq\A$ is an $f$-invariant set, we define the \emph{rotation set of $F$ on $\cX$}, denoted by $\rho_{\cX}(F)$, by restricting the definition above to points $x_i\in\pi^{-1}(\cX)$. Whenever $\cX$ is a continuum, $\rho_{\cX}(F)$ is a compact interval.

More generally, if $x\in\A$, $\widetilde x$ is a lift of $x$, and the limit
\[
\rho_x(F)
:=
\lim_{n\to+\infty}
\frac{\pr_1\left(F^n(\widetilde x)-\widetilde x\right)}{n}
\]
exists, we call it the \emph{rotation number} of $x$. This number does not depend on the chosen lift $\widetilde x$. We say that $\rho$ is \emph{realized by $x$} if $\rho_x(F)=\rho$.

In particular, if $x$ is a periodic point of period $q$, then
\[
F^q(\widetilde{x})=\widetilde{x}+(p,0)
\]
for some $p\in\Z$, and hence $\rho_x(F)=p/q$. In this case, we say that $x$ realizes the rational rotation number $p/q$. Although rotation numbers depend on the choice of $F$, the difference between the rotation numbers of any two points for which they are defined is independent of this choice.

In the open annulus, some care is needed when interpreting the rotation number of points whose orbits escape towards the ends. Indeed, as observed by Le Calvez in \cite{LeCalvezInfiniteannulus}, the existence of the above limit is not, in general, preserved by conjugacy when the orbit of the point is unbounded. More precisely, a change of coordinates near the ends may alter the horizontal displacement along an escaping orbit, and Le Calvez gives an example in which a point having a well-defined rotation number is conjugated to one for which the rotation number does not exist. On the other hand, for points with bounded orbits, whenever the above limit exists, its value is preserved by conjugacies isotopic to the identity. This motivates, in the noncompact setting, considering rotation numbers associated with recurrent or, more generally, nonescaping dynamics.

\medskip

We will later use several results concerning the rotation theory of invariant circloids. Koropecki~\cite[Theorem~B]{KoropeckiRealizing} proved that every rational number in the convex hull of the rotation set of an invariant circloid is realized by a periodic point in the circloid. On the other hand, Koropecki and Passeggi~\cite[Theorem~E]{koropeckipasseggi} proved that, if an invariant circloid contains a fixed point but has no fixed point in its boundary, then there exist finitely many pairwise disjoint rotational attractors and repellors contained in the circloid whose basins cover a neighborhood of it.

In the non-wandering setting, we obtain the following consequence.

\begin{prop}
	\label{prop:invariant-circloid-singleton-rotation}
	Let $f\in\Homeo_{\,0,nw}(\A)$ and let $\cC\subset\A$ be an $f$-invariant circloid. Then $\rho_{\cC}(F)$ is a singleton. Moreover, if
	\[
	\rho_{\cC}(F)=\left\{\frac{p}{q}\right\},
	\]
	then $p/q$ is realized by a periodic point in $\partial\cC$.
\end{prop}

\begin{proof}
	Suppose that $\rho_{\cC}(F)$ is not a singleton. By \cite[Theorem~G]{koropeckipasseggi}, there are two periodic points in $\partial\cC$ with different rotation numbers. Adding the lower end of $\A$ gives a plane in which $\cU^-(\cC)$, together with the added fixed point, is an invariant open disk with boundary $\partial\cC$. Since $f$ is non-wandering, \cite[Corollary~2.7]{GuelmanKoropeckiTalAnnularity} implies that these two periodic points have the same rotation number, a contradiction.
	
	The rational assertion follows from the two results recalled above: there is a periodic point realizing $p/q$ in $\cC$, and Theorem~E of \cite{koropeckipasseggi}, applied to $f^q$, gives a fixed point of $f^q$ in $\partial\cC$. Its rotation number must be $p/q$.
\end{proof}

\subsection{Instability regions}

We recall two notions of instability region for annular dynamics that will be used throughout this article: Birkhoff and Mather regions of instability.

Let $A$ be an open annulus. We denote its two ends by $e^+$ and $e^-$ and consider its end compactification
\[
A\sqcup\{e^+,e^-\},
\]
which is homeomorphic to $S^2$. If $A$ is invariant under a homeomorphism $f$ isotopic to the identity, then $f|_A$ extends to this compactification by fixing both ends. In what follows, neighborhoods of the ends, as well as $\alpha$- and $\omega$-limit sets of points in $A$, will be understood in this compactification.

We say that an $f$-invariant open annulus $A$ is a \emph{Birkhoff region of instability} if it contains two periodic points with different rotation numbers and its two ends are Birkhoff-related. More precisely, for every pair of neighborhoods $V^+$ and $V^-$ of $e^+$ and $e^-$, respectively, there exist $n,m>0$ such that
\[
f^n(V^-)\cap V^+\neq\emptyset
\qquad\text{and}\qquad
f^m(V^+)\cap V^-\neq\emptyset.
\]

We will use the following characterization in the non-wandering context.

\begin{prop}
	\label{prop:characterization-birkhoff-instability-region}
	Let $f\in\Homeo_{\,0,nw}(\A)$ and let $A\subset\A$ be an $f$-invariant open annulus containing two periodic points with different rotation numbers. Then $A$ is a Birkhoff region of instability if and only if it contains no $f$-invariant circloid.
\end{prop}

\begin{proof}
	An invariant circloid separates the two ends of $A$ and prevents visits between sufficiently small neighborhoods of these ends. Thus a Birkhoff region of instability cannot contain an invariant circloid.
	
	Conversely, suppose that the ends are not Birkhoff-related. Exchanging their names if necessary, choose disjoint connected end neighborhoods $V^-,V^+\subset A$ such that $f^n(V^-)\cap V^+=\emptyset$ for every $n\geq0$. Set
	\[
	U=\bigcup_{n\geq0}f^n(V^-).
	\]
	This is a connected open set containing a neighborhood of the lower end and avoiding $V^+$. Moreover, $f(U)\subset U$. Since $f$ is non-wandering, $U\subset\Cl_A(f(U))$: otherwise the nonempty open set $U\setminus\Cl_A(f(U))$ would be wandering. Hence $\Cl_A(U)$ is invariant.
	
	Let $V$ be the component of $A\setminus\Cl_A(U)$ containing $V^+$. Its boundary is a compact invariant essential continuum in $A$. Filling its relatively compact complementary components in $A$ gives an invariant annular continuum. Its upper circloid is invariant, and therefore $A$ contains an invariant circloid.
\end{proof}

We will also consider the stronger notion of a region of instability. We say that an $f$-invariant open annulus $A$ is a \emph{Mather region of instability} if it contains two periodic points with different rotation numbers and there exist points $z^+,z^-\in A$ such that
\[
\alpha(z^+)=\{e^-\},
\qquad
\omega(z^+)=\{e^+\},
\]
and
\[
\alpha(z^-)=\{e^+\},
\qquad
\omega(z^-)=\{e^-\}.
\]
Thus, $A$ contains an orbit traveling from its lower end to its upper end and another orbit traveling in the opposite direction.

Every Mather region of instability is, in particular, a Birkhoff region of instability. Indeed, the two connecting orbits imply that the two ends are Birkhoff-related. The converse does not hold in general: there exist Birkhoff regions of instability which are not Mather regions of instability; see \cite{fabiosalvadorMather}.

\subsection{Prime-ends compactification}
\label{subsec:prime-ends-compactification}

Prime-ends theory was originally developed to provide a compactification of topological disks by adjoining an ideal boundary. The classical theory goes back to Carathéodory; see \cite{Carathéodory1913a,Carathéodory1913b} and, for a modern exposition, \cite{milnor1990dynamicscomplexvariableintroductory}. More recent works extend this construction to more general connected open subsets of surfaces; see, for instance, \cite{Koropecki_2015}.

We briefly recall the construction in the particular setting that will be used below. Let $K\subset\A$ be an annular continuum and consider, for instance, $A:=\cU^+(K)$. By adding the end $+\infty$ to $A$, we obtain an open topological disk
\[
D:=A\sqcup\{+\infty\}\subset S^2.
\]
The prime-ends compactification is obtained by adjoining to $D$ an abstract circle which becomes its boundary, and endowing the resulting set with a suitable topology extending the original topology of $D$. We briefly describe the points of this abstract boundary.

A \emph{crosscut} of $A$ is an open arc $C\subset A$ whose closure in $S^2$ is an arc with endpoints in $\partial A$. Every crosscut separates $A$ into two connected components, called \emph{cross-sections}. The one whose closure in $D$ does not contain $+\infty$ will be called the \emph{bounded cross-section} determined by $C$.

A \emph{fundamental chain} is a decreasing sequence $\{R_n\}$ of bounded cross-sections such that, denoting by $C_n=\partial R_n\cap A$ the corresponding crosscuts, the crosscuts $C_n$ are pairwise disjoint and
\[
\operatorname{diam}(C_n)\longrightarrow0.
\]
Two fundamental chains $\{R_n\}$ and $\{R'_n\}$ are said to be \emph{equivalent} if every $R_n$ contains some $R'_m$ and every $R'_n$ contains some $R_m$. A \emph{prime end} is an equivalence class of fundamental chains.

The set
\[
\widehat D
=
D\sqcup
\{\mathcal E:\mathcal E\text{ is a prime end of }D\},
\]
endowed with the prime-ends topology, is homeomorphic to a closed disk. In particular, its prime-ends boundary $\partial_{\mathcal P}D:=\widehat D\setminus D$ is homeomorphic to $\Sone$. Notice that this boundary is abstract: in general, it cannot be naturally identified pointwise with $\partial D=\partial A$. 

If $f\in\Homeo_0(\A)$ leaves $K$ invariant, then it preserves $\cU^\pm(K)$ and sends crosscuts to crosscuts and fundamental chains to fundamental chains. Therefore, $f$ extends naturally to a homeomorphism of the corresponding prime-ends compactifications and, in particular, induces an orientation-preserving circle homeomorphism on each prime-ends boundary.

Given a lift $F$ of $f$, the corresponding lifts of these circle homeomorphisms determine two rotation numbers, called the \emph{upper} and \emph{lower prime-ends rotation numbers} of $K$, which we denote by
\[
\rho_K^+(F)
\qquad\text{and}\qquad
\rho_K^-(F),
\]
respectively. The choice of lifts of the induced circle homeomorphisms is naturally determined by $F$; see, for instance, \cite{HERNÁNDEZ-CORBATO_2017} for further details.

We will also use the relation between prime-ends rotation numbers and the rotation set of the boundary. More precisely, as shown in \cite{HERNÁNDEZ-CORBATO_2017},
\[
\rho_K^\pm(F)\in\rho_{\partial K}(F)\subseteq\rho_K(F).
\]

\subsection{Fixed point index}

We follow the conventions of \cite{koropeckipasseggi}; for further details on fixed point index, see \cite{Dold}.

Let $V\subset\R^2$ be open, let $f:V\to\R^2$ be an orientation-preserving homeomorphism onto its image, and let $D\subset V$ be a closed topological disk such that
\[
\partial D\cap\Fix(f)=\emptyset.
\]
The \emph{fixed point index} of $f$ on $D$, denoted by $i(f,D)$, is the degree of the map
\[
x\longmapsto \frac{f(x)-x}{\|f(x)-x\|},\qquad x\in\partial D,
\]
where $\partial D$ is positively oriented. If $D'\subset V$ is another closed topological disk whose boundary is homotopic to $\partial D$ in $V\setminus\Fix(f)$, then
\[
i(f,D')=i(f,D).
\]

We now consider an orientation-preserving homeomorphism $f:S^2\to S^2$. If $D\subset S^2$ is a closed topological disk such that
\[
\partial D\cap\Fix(f)=\emptyset
\qquad\text{and}\qquad
D\cup f(D)\neq S^2,
\]
we choose a point $\infty\notin D\cup f(D)$ and identify $S^2\setminus\{\infty\}$ with $\R^2$ by an orientation-preserving chart. The planar definition above then defines $i(f,D)$. This index is independent of the choice of $\infty$ and of the chart.

More generally, let $K\subset\Fix(f)$ be compact and suppose that there exist pairwise disjoint closed topological disks $D_1,\ldots,D_r\subset S^2$ such that
\[
K\subset\bigcup_{j=1}^r\Interior(D_j),
\qquad
\Fix(f)\cap\bigcup_{j=1}^r D_j=K,
\]
and $D_j\cup f(D_j)\neq S^2$ for every $j$. We define
\[
i(f,K):=\sum_{j=1}^r i(f,D_j).
\]
This definition is independent of the choice of the disks. In particular, if $p$ is an isolated fixed point of $f$, we simply write $i(f,p)$.

We will use the additivity property of the fixed point index. Namely, if a compact fixed point set $K$ for which the index is defined is the disjoint union
\[
K=K_1\sqcup\cdots\sqcup K_r
\]
of compact fixed point sets for which the corresponding indices are defined, then
\[
i(f,K)=\sum_{j=1}^r i(f,K_j).
\]

We will also use the Lefschetz--Hopf theorem. For a continuous map $f:S\to S$ of a compact surface, the total fixed point index equals the Lefschetz number $L(f)$. In particular, whenever $\Fix(f)$ is the disjoint union of finitely many compact fixed point sets $K_1,\ldots,K_r$ for which the corresponding indices are defined,
\[
\sum_{j=1}^r i(f,K_j)=L(f).
\]
For an orientation-preserving homeomorphism $f:S^2\to S^2$, we have $L(f)=2$, and hence
\[
\sum_{j=1}^r i(f,K_j)=2.
\]

We also use the index on a closed annulus, by which we mean a surface homeomorphic to $\Sone\times[0,1]$. In the case needed below, the index can be defined using the construction on the sphere. Indeed, if $f$ is an orientation-preserving homeomorphism of a closed annulus, isotopic to the identity and with no fixed points on its boundary, then, after identifying the annulus with $\Sone\times[0,1]$, we may extend $f$ to $\A=\Sone\times\R$ by copying the dynamics of each boundary component on every circle $\Sone\times\{t\}$ for $t\notin[0,1]$. This extension introduces no additional fixed points in $\A$ and extends naturally to an orientation-preserving homeomorphism of the end compactification $S^2$. Thus the definition above also applies to compact fixed point sets in the closed annulus.

If $A$ is a closed annulus and $f:A\to A$ is a homeomorphism isotopic to the identity, homotopy invariance of the Lefschetz number gives
\[
L(f)=L(\operatorname{Id}_A)=\chi(A)=0.
\]
Consequently, if $\Fix(f)\cap\partial A=\emptyset$ and $\Fix(f)=K_1\sqcup\cdots\sqcup K_r$ is a decomposition into compact fixed point sets for which the corresponding indices are defined, the Lefschetz--Hopf theorem gives
\[
\sum_{j=1}^r i(f,K_j)=0.
\]

\subsection{Rotational horseshoes}

We conclude the preliminaries by recalling the notion of a rotational horseshoe, which will be the main object studied in the following sections. A rotational horseshoe can be viewed as a topological Smale horseshoe whose dynamics also records the topology of the annulus. Although we retain the term \emph{Markovian intersection}, the definition used in this article is weaker than that used by Guih\'{e}neuf in \cite{GuiHDR}. Here the conditions concern the closure of a selected connected component of the intersection of the interiors of the rectangles.

\medskip

A \emph{rectangle} in a surface $S$ is a topological closed disk $R\subset S$ together with four arcs $R_u$, $R_r$, $R_d$, and $R_l$ (up, right, down, left) whose concatenation in this order gives $\partial R$. We usually abuse notation by calling the rectangle by the same name as the topological disk.

Given a rectangle $Q\subset R$, we call $Q$ a \emph{horizontal subrectangle} of $R$ if $Q_l\subset R_l$ and $Q_r\subset R_r$, and a \emph{vertical subrectangle} if $Q_u\subset R_u$ and $Q_d\subset R_d$. A horizontal path in $R$ joins its two lateral sides; a horizontal continuum is a compact connected subset of $R$ meeting both lateral sides. Horizontal arcs are defined in the same way, and are called proper when their interiors lie in $\operatorname{Int}(R)$. Vertical paths, arcs and continua are defined analogously.

\medskip

Given two closed rectangles $R$ and $R'$ in a surface $S$, we say that $R\cap R'$ defines a \emph{horizontal Markovian intersection} if there exists a connected component $O$ of $\operatorname{Int}(R)\cap\operatorname{Int}(R')$ whose closure $H=\operatorname{Cl}(O)$ satisfies the following conditions:
\begin{enumerate}
	\item There exist two horizontal arcs $H_u$ and $H_d$ of $R$ contained in $\partial H$, with $H_u\subset R'_u$ and $H_d\subset R'_d$, each meeting the lateral sides of $R$ only at its endpoints.
	\item $\partial H\subset R'_u\cup R'_d\cup R_l\cup R_r$.
\end{enumerate}
In this case, we call $H$ a \emph{horizontal Markovian component generated by $R'$ in $R$}. Since $O$ is connected, avoids both arcs and has both in its closure, $H$ is contained in the horizontal subrectangle of $R$ bounded by $H_u$, $H_d$ and the corresponding subarcs of $R_l$ and $R_r$. We call this rectangle the \emph{horizontal completion} of $H$ and denote it by $Q^h(H,R)$. Its upper and lower sides may come from $R'_d$ and $R'_u$, respectively.

\begin{figure}[h!]
	\centering
	\includegraphics[width=320 pt]{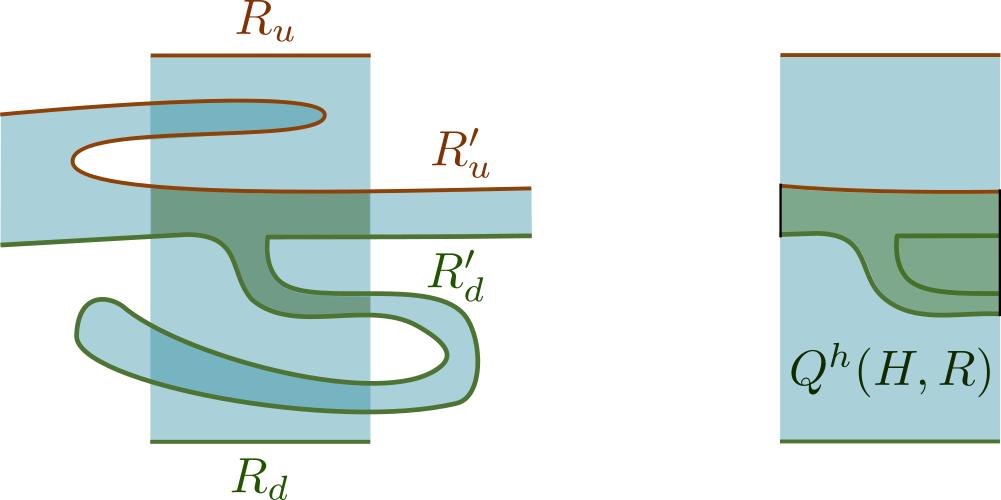}
	\caption{\small On the left, a horizontal Markovian intersection $H$ is shown in green. On the right, its horizontal completion $Q^h(H,R)$.}
\end{figure}

Analogously, we say that $R\cap R'$ defines a \emph{vertical Markovian intersection} if there exists a connected component $O$ of $\operatorname{Int}(R)\cap\operatorname{Int}(R')$ whose closure $V=\operatorname{Cl}(O)$ satisfies the following conditions:
\begin{enumerate}
	\item There exist two vertical arcs $V_l$ and $V_r$ of $R$ contained in $\partial V$, with $V_l\subset R'_l$ and $V_r\subset R'_r$, each meeting the horizontal sides of $R$ only at its endpoints.
	\item $\partial V\subset R'_l\cup R'_r\cup R_u\cup R_d$.
\end{enumerate}
In this case, we call $V$ a \emph{vertical Markovian component generated by $R'$ in $R$}, and define its \emph{vertical completion} $Q^v(V,R)$ analogously. Its left and right sides may come from $R'_r$ and $R'_l$, respectively.

We call $H_u$ and $H_d$, and analogously $V_l$ and $V_r$, the distinguished sides of the corresponding Markovian components. They are the horizontal or vertical sides of their respective completions. These arcs need not be proper. We use the same convention for the distinguished sides of refinement rectangles. The boundary condition concerns the selected component, not its completion: we do not require the other sides of $R'$ to avoid the parts added by completing it.

Since closed rectangles are regular, we have
\[
\operatorname{Int}(H)=O
\qquad\text{and}\qquad
\operatorname{Int}(V)=O
\]
in the respective definitions. In particular, every horizontal or vertical Markovian component has connected interior.

Observe that the sides of a rectangle may be relabeled by exchanging the roles of the upper and lower sides with those of the left and right sides. Under this relabeling, horizontal and vertical Markovian intersections are exchanged. Although this distinction is topologically irrelevant, throughout this article we fix the convention above.

\medskip

Given a homeomorphism $f$ on the space where a rectangle $R$ lies, we naturally consider $f(R)$ as a rectangle by labeling its sides as
\[
f(R)_u=f(R_u),\qquad
f(R)_r=f(R_r),\qquad
f(R)_d=f(R_d),\qquad
f(R)_l=f(R_l).
\]

Let $T(x,y)=(x+1,y)$ be the generator of the covering group of $\A$. We say that $f\in\Homeo_0(\A)$ has a \emph{rotational horseshoe} with $k\geq2$ symbols and period $n\geq1$ if there exist a lift $G$ of $f^n$, a rectangle $\widetilde{R}\subset\R^2$, and integers $d\geq1$ and $\ell\in\Z$ such that, setting $S=T^d$,
\[
\widetilde{R}\cap S^j(\widetilde{R})=\varnothing
\qquad\text{for every }j\in\Z\setminus\{0\},
\]
and, for every $i\in\{1,\ldots,k\}$,
\[
G(\widetilde{R})\cap S^{i+\ell}(\widetilde{R})
\]
contains a horizontal Markovian intersection. Thus consecutive translates in this definition are taken with respect to $S$. The disjointness condition can equivalently be expressed as $\widetilde{R}\cap S(\widetilde{R})=\varnothing$, by the free disk lemma applied to the translation $S$.

Here we allow any lift of $f^n$. If $F$ is a fixed lift of $f$, then $G=T^p\circ F^n$ for some $p\in\Z$. This freedom allows us to normalize the common displacement of the selected intersections without changing the homeomorphism $f^n$.

With our convention, the Markovian intersections appearing in the definition are horizontal. By taking preimages, the corresponding backward Markovian intersections are vertical; this symmetry is proved in Lemma~\ref{lem:markov-duality} below.

\medskip

The rectangle $\widetilde{R}$ need not project injectively to the original annulus $\A$. When it does, its image is a rectangle $R\subset\A$, and we say that the rotational horseshoe is \emph{supported on} $R$.

The disjointness condition in the definition ensures that the projection
\[
\pi_d:\R^2\longrightarrow\check{\A}:=\R^2/\langle S\rangle
\]
is injective on $\widetilde{R}$. Thus $\check{R}:=\pi_d(\widetilde{R})$ is an inessential rectangle in the finite cover $\check{\A}$ of $\A$. Since $G$ commutes with $S$, it induces a homeomorphism $\check{g}$ of $\check{\A}$ lifting $f^n$. All the selected intersections project to returns to $\check{R}$. Consequently, $\check{g}$ has a period-one rotational horseshoe supported on $\check{R}$, and its selected displacements relative to the generator $S$ are $\ell+1,\ldots,\ell+k$.

Accordingly, throughout the subsequent construction we work with a period-one rotational horseshoe supported on a rectangle, denoting the resulting annulus, homeomorphism, lift, rectangle, and covering generator again by $\A$, $f$, $F$, $R$, and $T$. If the above reduction is necessary, these denote the system on the finite cover for the indicated iterate. Conclusions concerning the original homeomorphism will be transferred back explicitly; in the non-wandering setting, the passage for the chaotic sea and its instability region is justified after Theorem~\ref{prop:chaotic-sea-instability-region-birkhoff}. In particular, statements concerning intermediate translates are applied in this setting, where the distinct translates of the lifted rectangle are disjoint.

\medskip

We also record how two distinct Markovian translates can be put into the form required by the definition. Suppose that, for a lift $F$ of $f$ and some $n\geq1$, the intersections
\[
F^n(\widetilde{R})\cap T^a(\widetilde{R}),\qquad
F^n(\widetilde{R})\cap T^b(\widetilde{R})
\]
contain horizontal Markovian intersections, where $a<b$. Set $G=T^{-a}\circ F^n$. Then $G(\widetilde{R})$ has horizontal Markovian intersections with $\widetilde{R}$ and $T^{b-a}(\widetilde{R})$.

Lemma~\ref{lem:markov-concatenation} below shows that horizontal Markovian intersections can be concatenated: two successive components contain a component for the full composition, whose horizontal completion lies in that of the final component. In particular, if a homeomorphism $H$ satisfies that
\[
H(\widetilde{R})\cap\widetilde{R}
\]
contains a horizontal Markovian intersection, then
\[
H^m(\widetilde{R})\cap\widetilde{R}
\]
contains a horizontal Markovian intersection for every $m\geq1$.

Applying Corollary~\ref{cor:markov-iteration} to $G$ and to $T^{-(b-a)}\circ G$, and using that these maps commute with $T$, we obtain for every $m\geq1$ horizontal Markovian intersections
\[
G^m(\widetilde{R})\cap\widetilde{R},\qquad
G^m(\widetilde{R})\cap T^{m(b-a)}(\widetilde{R}).
\]

By compactness of $\widetilde{R}$, choose $m$ sufficiently large that its distinct translates by powers of $S:=T^{m(b-a)}$ are pairwise disjoint. The two displayed intersections then correspond to the consecutive powers $S^0$ and $S^1$. Since $G^m$ is a lift of $f^{nm}$, they define a rotational horseshoe with two symbols and period $nm$ in the sense above.

\medskip

The following proposition follows the formulation of Proposition~9.16 in \cite{PAMiliton} in the annulus setting. We give a proof in the next section for the Markovian condition used here, directly on the invariant compact set in the annulus.

\begin{prop}
	\label{prop:chaoticseas-rotationalhorseshoecoding}
	Assume that $f\in\Homeo_0(\A)$ carries a rotational horseshoe with $k$ symbols and period $1$, supported on a rectangle $R\subset\A$.
	
	Then there exist an $f$-invariant compact set $K\subset R$ and a surjective continuous map
	\[
	h:K\longrightarrow\{1,\ldots,k\}^{\Z}
	\]
	such that the following diagram commutes:
	\[
	\begin{tikzcd}
		K \arrow[r,"f"] \arrow[d,"h"'] & K \arrow[d,"h"]\\
		\{1,\ldots,k\}^{\Z} \arrow[r,"\sigma"'] &
		\{1,\ldots,k\}^{\Z},
	\end{tikzcd}
	\]
	where $\sigma$ denotes the Bernoulli shift. Moreover, if $\xi\in\{1,\ldots,k\}^{\Z}$ satisfies $\sigma^p(\xi)=\xi$, then $h^{-1}(\xi)$ contains a point $x$ such that $f^p(x)=x$.
\end{prop}

In the next section, we will return to Proposition~\ref{prop:chaoticseas-rotationalhorseshoecoding} and describe explicitly the construction of $K$, the assignment of symbols to the corresponding deck transformations, and the rotational information carried by the coding.

For a rotational horseshoe of period $n$ with $k$ symbols, the proposition applied on the finite cover gives a compact invariant set for $\check{g}$ with entropy at least $\log(k)$. The natural finite covering $\check{\A}\to\A$ intertwines $\check{g}$ with $f^n$, and projection preserves entropy on this compact invariant set. Taking the union of the first $n$ iterates of its projection gives a compact $f$-invariant set. Therefore,
\[
h_{\mathrm{top}}(f)\geq\frac{\log(k)}{n}>0.
\]
Here we use the finite-cover entropy argument of Proposition~8.12 and the proof of Proposition~9.17 in \cite{PAMiliton}. In particular, every rotational horseshoe has positive topological entropy.


\section{The Structure of Rotational Horseshoes}
\label{ch:chaotic-seas-horseshoe-structure}

In this section, we describe the dynamical structure carried by a rotational horseshoe on the annulus. We first construct its compact invariant set and establish the realization of periodic itineraries. We then construct nested rectangular refinements using the same Markovian condition. Their limiting horizontal and vertical continua, and especially their distinguished boundaries, provide the geometric structure used throughout the sequel. The symbolic coding and the associated rotational information will be discussed after these constructions.

Throughout the main part of the section, we consider a homeomorphism $f\in\Homeo_0(\A)$ admitting a rotational horseshoe of period $1$ with $k$ symbols, supported on a rectangle $\widetilde R$ in the universal cover, and assume that $\widetilde R$ projects injectively to a rectangle $R\subset\A$. A horseshoe of larger period is treated by passing to the corresponding iterate. The finite-cover case will be treated separately: when the branches occur at powers of a deck transformation $S$ and the translates $S^j(\widetilde R)$ are pairwise disjoint, the construction takes place in the intermediate annulus defined by $S$.

\subsection{Crossing properties and periodic realization}
\label{subsec:composition-markovian}

The topological arguments in this subsection apply to rectangles in any surface. Disjoint horizontal crosscuts are ordered from bottom to top.

Recall that a horizontal Markovian component $H=\overline C$ generated by $R_2$ in $R_1$ has distinguished horizontal sides on opposite horizontal sides of $R_2$, is contained in its horizontal completion $Q^h(H,R_1)$, and satisfies
\[
\partial H\subset (R_2)_u\cup(R_2)_d\cup(R_1)_l\cup(R_1)_r.
\]
We write $R_2\xrightarrow{M}_h R_1$ when such a component exists. The vertical notation is obtained by exchanging the two directions. We also write $\partial_h R=R_u\cup R_d$ and $\partial_v R=R_l\cup R_r$.

We recall the following topological crossing lemma; see~\cite[Lemma~2.11]{PiredduZanolinRemarks2007}. Rectangle coordinates make its formulation independent of the ambient surface.

\begin{lemma}[Crossing Lemma]
	\label{lem:topological-crossing}
	Let $S$ be a compact subset of a rectangle $R$. If $S$ meets every horizontal path in $R$, then $S$ contains a vertical continuum. The same assertion holds with the two directions interchanged.
\end{lemma}

In particular, every horizontal continuum meets every vertical continuum in the same rectangle.

\begin{lemma}
	\label{lem:markov-crossing-arcs}
	Suppose that $R_2\xrightarrow{M}_h R_1$, and let $H$ be a corresponding component. Then:
	\begin{enumerate}
		\item every horizontal path of $R_2$ contains a subpath in $H$ joining the lateral sides of $R_1$;
		\item every horizontal continuum of $R_2$ contains a horizontal continuum of $R_1$ lying in $H$;
		\item every vertical continuum of $R_1$ contains a vertical continuum of $R_2$ lying in $H$.
	\end{enumerate}
\end{lemma}

\begin{proof}
	Write $Q=Q^h(H,R_1)$ and let $C$ be the open component whose closure is $H$. We have $\Interior(H)=C$. Choose an arc $\lambda$ joining the two distinguished horizontal sides, with interior in $C$. This is possible by entering $C$ from each side and connecting inside the open connected set $C$. Thus $\lambda$ is a proper vertical arc of both $Q$ and $R_2$.
	
	The two sides of $\lambda$ in these rectangles agree throughout $C$, after exchanging left and right if necessary. Indeed, a path in $C$ from a point to its first encounter with $\lambda$ identifies the side containing that point with the corresponding local side of $\lambda$. Consequently, $H\cap Q_l$ and $H\cap Q_r$ lie on opposite sides of $\lambda$ in $R_2$.
	
	Let $\gamma$ be a horizontal path of $R_2$ avoiding its horizontal sides. Its endpoints are outside $C$, and every portion of $\gamma$ in $C$ can end only on the lateral sides of $R_1$. Label the sides of $\lambda$ so that $\gamma$ starts on the left and ends on the right. Take its first visit outside $C$ on the right and its last visit outside $C$ on the left before this first right visit. These visits exist because the parameter values outside $C$ split into two disjoint compact sets. The interval between them lies in $H$, with interior in $C$, and its endpoints lie on opposite lateral sides of $R_1$. This proves~(1) for such paths. For a general horizontal path, contract its vertical coordinate slightly toward the middle of $R_2$, apply this argument, and pass to a convergent subsequence of the selected parameter intervals. Closedness of $H$ gives the required subpath of the original path.
	
	For~(3), let $V$ be a vertical continuum of $R_1$. By~(1), every horizontal path of $R_2$ has a horizontal subpath of $R_1$ in $H$, and this subpath meets $V$. The compact set $V\cap H$ therefore meets every horizontal path of $R_2$. By Lemma~\ref{lem:topological-crossing}, $V\cap H$ contains a vertical continuum of $R_2$. Finally, if $L$ is a horizontal continuum of $R_2$, assertion~(3) shows that every vertical path of $R_1$ meets $L\cap H$. Another application of the Crossing Lemma proves~(2).
\end{proof}

\medskip

\begin{lemma}[Duality]
	\label{lem:markov-duality}
	A horizontal Markovian component generated by $R_2$ in $R_1$ is a vertical Markovian component generated by $R_1$ in $R_2$, and conversely.
\end{lemma}

\begin{proof}
Applying~(3) of the preceding lemma to the lateral sides of $R_1$ gives subarcs of these sides joining $(R_2)_u$ to $(R_2)_d$. After trimming them at these horizontal sides, they bound a vertical subrectangle of $R_2$ containing $H$: the connected set $C$ avoids both subarcs and lies between them. The boundary condition is the same in both formulations. This proves the assertion; its converse follows by exchanging the two directions.
\end{proof}

Thus a Markovian component has both completions:
\[
H\subset Q^h(H,R_1)\subset R_1,
\qquad
H\subset Q^v(H,R_2)\subset R_2.
\]
The two completions need not coincide.

Markovian intersections force the existence of fixed points whenever one rectangle is the image of the other. In order to prove this, we use the following consequence of the Crossing Lemma, following the proof of Theorem~2.10 in~\cite{PiredduZanolinRemarks2007}. Suppose that $D\subset R$ is compact, $G=(G_1,G_2):D\to R$ is continuous, and every horizontal path of $R$ has a subpath in $D$ whose image joins $R_l$ to $R_r$. In rectangle coordinates $R=[0,1]^2$, the compact set
\[
S=\{z\in D:G_1(z)=z_1\}
\]
meets every horizontal path, by the intermediate value theorem on the selected subpath. It therefore contains a vertical continuum $L$. On $L\cap R_d$ the function $G_2(z)-z_2$ is nonnegative, and on $L\cap R_u$ it is nonpositive. Connectedness gives a fixed point in $L\subset D$. The set $S$ itself need not be connected.

\begin{prop}
	\label{prop:crossing-realization}
	\label{prop:markov-fixed-point}
	Let $F$ be a homeomorphism of a surface and $R$ a rectangle. Given horizontal Markovian components $H_1,\ldots,H_m$ generated by $F(R)$ in $R$, not necessarily distinct, there exists $x\in R$ such that
	\[
	F^m(x)=x,
	\qquad
	F^j(x)\in H_j\quad\text{for }1\leq j\leq m.
	\]
	In particular, each such component contains a fixed point of $F$.
\end{prop}

\begin{proof}
	Set
	\[
	D=R\cap\bigcap_{j=1}^m F^{-j}(H_j).
	\]
	Given a horizontal path $\gamma$ of $R$, apply (1) of Lemma~\ref{lem:markov-crossing-arcs} to $F\circ\gamma$ and $H_1$. We obtain a subpath $\gamma_1$ of $\gamma$ such that $F\circ\gamma_1$ is horizontal in $R$ and lies in $H_1$. Applying the same assertion to $F^2\circ\gamma_1$ and $H_2$, we get a subpath $\gamma_2$ of $\gamma_1$ such that $F^2\circ\gamma_2$ is horizontal in $R$ and lies in $H_2$. Continuing gives a subpath in $D$ whose image under $F^m$ joins the lateral sides of $R$. Since $D$ is compact and $F^m(D)\subset H_m\subset R$, the preceding fixed-point argument applies to $G=F^m|_D$.
\end{proof}

Notice that the minimal period of the point obtained for a word of length $m$ divides $m$. If the selected components are pairwise disjoint and the symbolic sequence has least period $m$, the point also has least period $m$.

\subsection{The invariant compact set}
\label{subsec:invariant-compact-horseshoe}

Let $H_1,\ldots,H_k$ be the pairwise disjoint horizontal Markovian components associated with the horseshoe, and write $H=H_1\cup\cdots\cup H_k$. The compact invariant set defined by these components is
\[
K:=\bigcap_{j\in\Z}f^j(H).
\]
Thus $x\in K$ precisely when every iterate of $x$ belongs to $H$, and $f(K)=K$.

Every bilateral sequence $(\theta_j)_{j\in\Z}$ of symbols is realized by a point of $K$. Indeed, for each $n$, Proposition~\ref{prop:crossing-realization} gives a periodic orbit realizing the periodic repetition of the word $\theta_{-n},\ldots,\theta_n$. Choose a point $x_n$ on this orbit so that $f^j(x_n)\in H_{\theta_j}$ for $-n\leq j\leq n$. A convergent subsequence gives a point $x$ with $f^j(x)\in H_{\theta_j}$ for every $j\in\Z$. In particular, $K$ is nonempty. If the prescribed sequence is periodic, the same proposition realizes it by a periodic point in $K$.

We now construct the geometric refinements using the same components and the same Markovian condition.

\subsection{Rectangular refinements}
\label{subsec:horizontal-refinements}

We first explain how to select a Markovian component among the horizontal crossings arising from the intersection of two rectangles. Recall that
\[
R_2\xrightarrow{M}_h R_1
\]
means that $R_2$ cuts $R_1$ Markovianly in the horizontal direction: some component of $\Interior(R_2)\cap\Interior(R_1)$ has a closure which is a horizontal Markovian component generated by $R_2$ in $R_1$. The vertical notation is analogous. When several rectangles are involved, we denote by $H_i$ a selected component in $R_i$, generated by $R_{i+1}$. Thus the arrows record the order of the cuts, while the subscript of a component records the rectangle in which it is selected.

The next lemma selects a horizontal Markovian component generated by $R_2$ in the receiving rectangle $R_1$. We start with a family of closures of intersection components contained in a horizontal subrectangle $Q$ of $R_1$. We use $\mathcal Z$ for the family and $Z$ for the closure of its union. Each member is compact, but the union need not be closed when the family is infinite.

\begin{lemma}[Selection of a Markovian component]
	\label{lem:markov-component-selection}
	Let $R_1,R_2$ be rectangles and let $Q$ be a horizontal subrectangle of $R_1$. Let $\mathcal Z$ be a family of sets $H=\overline U$, where $U$ is a component of $\Interior(R_2)\cap\Interior(R_1)$, such that
	\[
	H\subset Q,
	\qquad
	\partial H\subset\partial_hR_2\cup\partial_vR_1.
	\]
	Set
	\[
	Z=\overline{\bigcup_{H\in\mathcal Z}H}.
	\]
	Suppose that every proper horizontal arc of $R_2$ contains a horizontal subarc of $R_1$ lying in $Z$. Then some $H_1\in\mathcal Z$ is a horizontal Markovian component generated by $R_2$ in $R_1$, with
	\[
	Q^h(H_1,R_1)\subset Q.
	\]
	In particular, $R_2\xrightarrow{M}_hR_1$.
\end{lemma}

\begin{proof}
	The set $Z$ is compact and contained in $R_2\cap Q$. Also,
	\[
	\partial Z\subset\partial_hR_2\cup\partial_vR_1,
	\qquad
	\Interior(Z)=\bigcup_{\overline U\in\mathcal Z}U.
	\]

	Notice that, if $\alpha$ is a proper horizontal arc of $R_2$, by hypothesis there exists at least one horizontal subarc $\beta\subset \alpha$ of $R_1$. The interior of $\beta$ avoids both $\partial_hR_2$ and $\partial_vR_1$, so it lies in $\Interior(Z)$, and hence in one of the selected open components.

	Choose a vertical arc $\gamma$ of $Q$ with the least possible finite number of crossings of $\partial Z$, counting an endpoint encounter when a horizontal side of $Q$ lies on $\partial Z$. We allow its endpoints to move along the horizontal sides of $Q$. Such an arc exists: a small perturbation of a proper vertical arc of $Q$, allowing its endpoints to move along the horizontal sides of $Q$, gives finitely many intersections with $\partial_hR_2$ and hence with $\partial Z$.

	We first show that the boundary arcs of $\partial Z$ met by $\gamma$ are horizontal in $R_1$, that is, they join its two lateral sides; see the figure below. Consider first such an arc met by the interior of $\gamma$. It must follow a horizontal side of $R_2$ until reaching $\partial_vR_1$. If both ends of this arc were on the same lateral side, the arc and the intervening segment of that side would bound a disk. An excursion of $\gamma$ into this disk could be replaced by an arc just outside it, removing crossings. If one of the endpoints of $\gamma$ meets $\partial Z$, the boundary arc encountered there cannot bound such a disk either: we can move that endpoint along the corresponding horizontal side of $Q$ and discard the excursion. This horizontal side of $Q$ cannot be contained in the disk, since it joins the two lateral sides of $R_1$. The replacements may be made in a thin collar of the boundary arc and introduce no new crossings. This contradicts the choice of $\gamma$. Consequently, every boundary arc encountered in this way is horizontal in $R_1$.
	
	We claim that $\gamma\cap Z$ contains a vertical subarc of $R_2$. Otherwise, since every nondegenerate subcontinuum of the arc $\gamma$ is a subarc, $\gamma\cap Z$ would contain no vertical continuum of $R_2$. The contrapositive of the Crossing Lemma~\ref{lem:topological-crossing}, applied in the rectangle $R_2$, would give a horizontal path avoiding $\gamma\cap Z$. We may move it slightly away from the horizontal sides of $R_2$ while keeping it disjoint from this compact set, and then select a proper horizontal arc in it. By hypothesis, this arc contains a horizontal subarc of $R_1$ lying in $Z\subset Q$. That subarc crosses $Q$ horizontally and must meet the vertical arc $\gamma$, a contradiction.

	\begin{figure}[h!]
		\centering
		\includegraphics[width=340 pt]{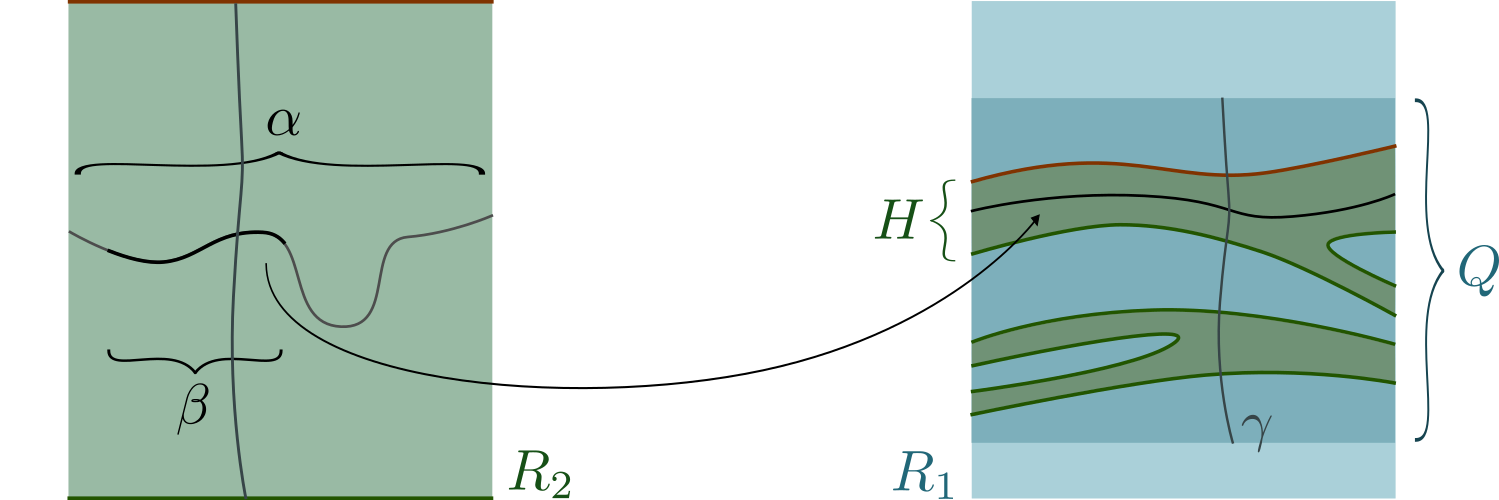}
		\caption{\small On the left, the arcs $\alpha$ and $\beta$ in $R_2$. On the right, a component of $Z$ containing the horizontal arc $\beta$ and a vertical arc $\gamma \subseteq Q$.}
	\end{figure}

	Thus $\gamma$ contains a subarc in $Z$ joining the two horizontal sides of $R_2$. Among its successive boundary encounters, choose two consecutive ones on opposite horizontal sides. The open subarc between them lies in one of the selected components $U$.

	The boundary arcs through these two encounters are horizontal arcs of $R_1$, by the choice of $\gamma$, and belong to opposite horizontal sides of $R_2$. By restricting them if necessary, we obtain two horizontal arcs of $\partial H_1$, where $H_1=\overline U$, meeting the lateral sides of $R_1$ only at their endpoints. Together with the boundary condition on $H_1$, this shows that $H_1$ is a horizontal Markovian component generated by $R_2$ in $R_1$. Since both distinguished arcs are contained in $Q$, we have $Q^h(H_1,R_1)\subset Q$.

\end{proof}

The preceding lemma starts with a given family of closures of intersection components. The following corollary starts only with a compact set $W$, which need not be connected. Its boundary condition ensures that the components of $\Interior(W)$ are whole components of $\Interior(R_2)\cap\Interior(R_1)$, allowing us to apply the lemma.

\begin{cor}
	\label{cor:markov-component-selection-compact}
	Let $R_1,R_2$ be rectangles, let $Q$ be a horizontal subrectangle of $R_1$, and let $W\subset R_2\cap Q$ be compact. Suppose that
	\[
	\partial W\subset\partial_hR_2\cup\partial_vR_1
	\]
	and that every proper horizontal arc of $R_2$ contains a horizontal subarc of $R_1$ lying in $W$. Then $W$ contains a horizontal Markovian component $H$ generated by $R_2$ in $R_1$, with
	\[
	Q^h(H,R_1)\subset Q.
	\]
\end{cor}

\begin{proof}
	Take the closures of the components of $\Interior(W)$ as the family $\mathcal Z$. Each such open component is a whole component of $\Interior(R_2)\cap\Interior(R_1)$ since its boundary is contained in $\partial W$. Given a proper horizontal arc of $R_2$, take a horizontal subarc of $R_1$ contained in $W$, restricting it if necessary so that it meets $\partial_vR_1$ only at its endpoints. Its interior avoids $\partial_hR_2\cup\partial_vR_1$, and hence $\partial W$, so it lies in one component of $\Interior(W)$. Thus the family satisfies the crossing assumption, and Lemma~\ref{lem:markov-component-selection} shows that $W$ contains a Markovian component whose horizontal completion lies in $Q$.
\end{proof}

\begin{lemma}[Concatenation]
	\label{lem:markov-concatenation}
	Suppose that
	\[
	R_3\xrightarrow{M}_hR_2\xrightarrow{M}_hR_1,
	\]
	and let $H_i$ be a horizontal Markovian component generated by $R_{i+1}$ in $R_i$, for $i=1,2$. Then $R_3\xrightarrow{M}_hR_1$. More precisely, there is a corresponding component $H_1'$ such that
	\[
	H_1'\subset H_1\cap H_2,
	\qquad
	Q^h(H_1',R_1)\subset Q^h(H_1,R_1).
	\]
\end{lemma}

\begin{proof}
	We first note that
	\[
	H_1\cap\partial_vR_2\subset\partial_vR_1.
	\]
	A point of this intersection in $\Interior(R_1)$ would force a lateral segment of $R_2$ into $\partial H_1$, contrary to its boundary condition. If the point lies on $\partial_hR_1\setminus\partial_vR_1$, the inclusion $H_1\subset Q^h(H_1,R_1)$ places it on a distinguished horizontal side. It would then be a corner of $R_2$ in the interior of a subarc of one of its horizontal sides, which is impossible.
	
	Set $W=H_1\cap H_2$. We claim that the intermediate rectangle contributes no additional boundary:
	\[
	\partial W\subset\partial_hR_3\cup\partial_vR_1.
	\]
	Indeed, a boundary point of $W$ belongs to $\partial H_1$ or $\partial H_2$. The only pieces not already on the displayed sides lie on $\partial R_2$. A point on $\partial_hR_2$ also belongs to $\partial H_2$, since $H_2\subset R_2$, and hence lies on $\partial_hR_3\cup\partial_vR_2$. The preceding inclusion sends the remaining points on $\partial_vR_2$ into $\partial_vR_1$.
	
	Finally, a horizontal arc of $R_3$ contains a horizontal subarc of $R_2$ in $H_2$, and this subarc contains a horizontal subarc of $R_1$ in $H_1$, by Lemma~\ref{lem:markov-crossing-arcs}. The resulting subarc lies in $W$. Corollary~\ref{cor:markov-component-selection-compact}, with $Q=Q^h(H_1,R_1)$, gives $H_1'$.
\end{proof}

\begin{cor}[Iteration]
	\label{cor:markov-iteration}
	Suppose that
	\[
	R_{m+1}\xrightarrow{M}_hR_m\xrightarrow{M}_h\cdots
	\xrightarrow{M}_hR_2\xrightarrow{M}_hR_1,
	\]
	and let $H_i$ be a selected component generated by $R_{i+1}$ in $R_i$. There are horizontal Markovian components $E_j$ generated by $R_{j+1}$ in $R_1$, with $E_1=H_1$, such that, for $1\leq j<m$,
	\[
	E_{j+1}\subset E_j\cap H_{j+1},
	\qquad
	Q^h(E_{j+1},R_1)\subset Q^h(E_j,R_1).
	\]
	In particular, $R_{j+1}\xrightarrow{M}_hR_1$ for every $1\leq j\leq m$.
\end{cor}

\begin{proof}
	Apply Lemma~\ref{lem:markov-concatenation} successively to $E_j$ and $H_{j+1}$, using $R_{j+1}$ as the intermediate rectangle.
\end{proof}

For a homeomorphism $F$, a Markovian return $F(R)\xrightarrow{M}_hR$ gives the chain
\[
F^m(R)\xrightarrow{M}_hF^{m-1}(R)\xrightarrow{M}_h\cdots
\xrightarrow{M}_hF(R)\xrightarrow{M}_hR,
\]
where every image rectangle carries the sides induced by $F$. More precisely, given components $B_1,\ldots,B_m$ generated by $F(R)$ in $R$, apply the corollary with
\[
R_i=F^{i-1}(R),
\qquad
H_i=F^{i-1}(B_i).
\]
It gives components $E_j$ generated by $F^j(R)$ in $R$, with $E_1=B_1$, satisfying
\[
E_{j+1}\subset E_j\cap F^j(B_{j+1}),
\qquad
Q^h(E_{j+1},R)\subset Q^h(E_j,R).
\]
Thus a Markovian return can be iterated inside its horizontal completion, retaining the selected components at each step.

We also obtain the restriction property as a special case.

\begin{lemma}[Restriction]
	\label{lem:markov-restriction}
	Suppose that $R_2\xrightarrow{M}_hR_1$, and let $H_1$ be a corresponding component. If $P$ is a horizontal subrectangle of $R_2$, then $P\xrightarrow{M}_hR_1$. More precisely, there is a corresponding component $H_1'$ such that
	\[
	H_1'\subset H_1,
	\qquad
	Q^h(H_1',R_1)\subset Q^h(H_1,R_1).
	\]
	The analogous assertion holds for vertical subrectangles and vertical Markovian components.
\end{lemma}

\begin{proof}
	The rectangle $P$ is itself a horizontal Markovian component generated by $P$ in $R_2$. Hence
	\[
	P\xrightarrow{M}_hR_2\xrightarrow{M}_hR_1,
	\]
	and Lemma~\ref{lem:markov-concatenation} gives the assertion. Exchanging the two directions proves the vertical version.
\end{proof}

We now return to the horseshoe. Let $H_1,\ldots,H_k$ be its selected components generated by $f(R)$ in $R$, and set $V_i=f^{-1}(H_i)$. Here the indices label the branches of the horseshoe. By Lemma~\ref{lem:markov-duality}, each $V_i$ is a vertical Markovian component generated by $f^{-1}(R)$ in $R$. Thus
\[
f(R)\xrightarrow{M}_hR,
\qquad
f^{-1}(R)\xrightarrow{M}_vR.
\]
The forward and backward constructions therefore use the same rectangle $R$.

We describe both constructions, retaining $Q$ for the refinement rectangles and $Q^h,Q^v$ for the completions. For the horizontal construction, start with
\[
\mathcal Q_0=\{Q^h(H_i,R):1\leq i\leq k\}.
\]
For $Q=Q^h(H_i,R)$, set $E_Q=H_i$ and $P_Q=R$.

Having defined $\mathcal Q_n$, consider, for every $P,Q\in\mathcal Q_n$, all horizontal Markovian components $E$ witnessing
\[
f(P)\xrightarrow{M}_hQ.
\]
Their horizontal completions $Q'=Q^h(E,Q)$ form the family $\mathcal Q_{n+1}$. Each $Q'$ is a horizontal subrectangle of $R$, and we record
\[
E_{Q'}=E,
\qquad
P_{Q'}=P.
\]
Thus $P_{Q'}\in\mathcal Q_n$ is the \emph{generating rectangle}: its image $f(P_{Q'})$ generates $E_{Q'}$ in the \emph{receiving rectangle} $Q\in\mathcal Q_n$. The new rectangle $Q'\in\mathcal Q_{n+1}$ is the horizontal completion of this component. Geometrically, we call $Q$ the \emph{father} of $Q'$ and $Q'$ a \emph{child} of $Q$. The father records containment in the refinement, while $P_{Q'}$ records the dynamical construction. The rectangles of $\mathcal Q_0$ are the children of $R$ at the initial level. We include all selected components for every pair $P,Q\in\mathcal Q_n$.

For the vertical construction, start with
\[
\mathcal P_1=\{Q^v(V_i,R):1\leq i\leq k\}.
\]
For $Q=Q^v(V_i,R)$, set $E_Q=V_i$ and $P_Q=R$.

Having defined $\mathcal P_n$, consider all vertical Markovian components $E$ witnessing
\[
f^{-1}(P)\xrightarrow{M}_vQ,
\qquad P,Q\in\mathcal P_n.
\]
Their vertical completions $Q'=Q^v(E,Q)$ form $\mathcal P_{n+1}$, and again we set $E_{Q'}=E$ and $P_{Q'}=P$. The generating and receiving rectangles belong to $\mathcal P_n$, while the child $Q'$ belongs to $\mathcal P_{n+1}$. The rectangles of $\mathcal P_1$ are the initial children of $R$. Thus the same terminology is used in both constructions, with $f^{-1}$ replacing $f$ in the vertical one.

Finally, set
\[
K_n=\bigcup_{Q\in\mathcal Q_n}Q\quad(n\geq0),
\qquad
K_{-n}=\bigcup_{Q\in\mathcal P_n}Q\quad(n\geq1).
\]

\begin{prop}
	\label{prop:rectangular-refinements}
	The two constructions have the following properties.
	\begin{enumerate}
		\item Each family is finite, its rectangles have pairwise disjoint interiors, and every rectangle contains a rectangle of the next refinement. In particular,
		\[
		K_{n+1}\subset K_n,
		\qquad
		K_{-(n+1)}\subset K_{-n}.
		\]
		\item Let $Q\in\mathcal Q_n$ and $Q'\in\mathcal Q_{n+1}$ satisfy $Q'\subset Q$. Their associated Markovian components and generating rectangles satisfy
		\[
		E_{Q'}\subset E_Q,
		\qquad
		P_{Q'}\subset P_Q.
		\]
		The analogous assertions hold for vertical refinements.
		\item The two horizontal sides of a rectangle in $\mathcal Q_n$ lie on opposite members of
		\[
		f^{n+1}(R_u),\quad f^{n+1}(R_d),
		\]
		possibly with their labels exchanged. The two vertical sides of a rectangle in $\mathcal P_n$ similarly lie on opposite members of
		\[
		f^{-n}(R_l),\quad f^{-n}(R_r).
		\]
	\end{enumerate}
\end{prop}

\begin{proof}
	We give the horizontal argument.
	
	\smallskip
	\noindent(1) At level zero, the completions have disjoint interiors: otherwise, a distinguished horizontal side of one component would meet a vertical arc whose interior lies in the other component. For each fixed pair of generating and receiving rectangles, there are only finitely many Markovian components, since their distinguished sides are full crossings of two fixed simple arcs, and uniform continuity bounds the number of disjoint full crossings. The same arguments give finiteness and pairwise disjoint interiors at subsequent levels.
	
	Every rectangle has a child by induction. Given $Q\in\mathcal Q_n$, take a child of its generator $P_Q$ given by the preceding induction step and apply $f$. Lemma~\ref{lem:markov-restriction} then gives a Markovian component contained in $E_Q$ whose completion is a child of $Q$. At level zero, we may start with any $P\in\mathcal Q_0$, since $P_Q=R$. Finally, the inclusions between the sets $K_n$ follow directly from the construction.
	
	\smallskip
	\noindent(2) Let $Q\in\mathcal Q_n$, and let $Q'\in\mathcal Q_{n+1}$ be constructed inside $Q$. A horizontal arc with interior in $\Interior(E_{Q'})$ crosses a vertical arc with interior in $\Interior(E_Q)$ joining the horizontal sides of $Q$. Hence
	\[
	\Interior(f(P_{Q'}))\cap\Interior(f(P_Q))\neq\varnothing,
	\]
	and therefore $\Interior(P_{Q'})$ meets $\Interior(P_Q)$. By nesting and the disjointness proved in~(1), $P_{Q'}\subset P_Q$; at level zero this is immediate because $P_Q=R$.
	
	The open component defining $E_{Q'}$ is therefore contained in $\Interior(f(P_Q))\cap\Interior(R)$ and meets the component defining $E_Q$. Connectedness gives $E_{Q'}\subset E_Q$.
	
	\smallskip
	\noindent(3) The horizontal sides of each refinement rectangle come from opposite horizontal sides of its generator after applying $f$. Starting with $P_Q=R$ at level zero, induction gives the assertion.
	
	Applying the same arguments to $f^{-1}$, with horizontal and vertical interchanged, proves the vertical assertions.
\end{proof}

Thus the refinement rectangles have the required boundary ancestry. This assertion concerns their distinguished sides; it does not identify the rectangles themselves with components of intersections involving the whole iterates $f^{n+1}(R)$ or $f^{-n}(R)$.

\subsection{Limiting continua and their boundaries}
\label{subsec:rectangular-limit-continua}

Every nested chain $Q_0\supset Q_1\supset\cdots$, with $Q_n\in\mathcal Q_n$, defines a horizontal continuum
\[
X=\bigcap_{n\geq0}Q_n.
\]
Similarly, every nested chain $P_1\supset P_2\supset\cdots$, with $P_n\in\mathcal P_n$, defines a vertical continuum
\[
Y=\bigcap_{n\geq1}P_n.
\]
These conclusions follow from compactness and connectedness of the nested rectangles. Denote the resulting families of continua by $\mathcal X$ and $\mathcal Y$. Every member of $\mathcal X$ meets every member of $\mathcal Y$. Moreover, the defining rectangles approximate each continuum: for every open neighborhood $U$ of $X$, some $Q_n$ is contained in $U$, and the analogous statement holds for $Y$.

The upper and lower sides of a nested horizontal chain have Hausdorff limits, denoted by $\partial_h^+X$ and $\partial_h^-X$. They are horizontal continua, which we call the upper and lower horizontal boundaries of $X$.

To justify this, work in rectangular coordinates and add a small margin above and below $R$, keeping its lateral sides fixed. Let $U_n$ be the region above $Q_n$ in this enlarged rectangle. These regions increase, and their union $U$ is the upper complementary region of $X$. The limit of the upper sides is precisely
\[
\partial_h^+X=X\cap\Cl(U).
\]
Indeed, every accumulation point of the upper sides belongs to $X\cap\Cl(U)$. Conversely, given $x\in X\cap\Cl(U)$, choose a point of $U$ arbitrarily close to $x$. For all sufficiently large $n$, this point belongs to $U_n$, so the segment joining it to $x$ meets $(Q_n)_u$ arbitrarily close to $x$. This proves Hausdorff convergence. The lower sides are treated in the same way. Since the upper and lower complementary regions are determined by $X$, these limits depend on $X$, not on its defining chain.

We retain the full Hausdorff limits. In particular, a distinguished boundary may contain portions attached through the lateral sides of $R$, and its intersection with $\Interior(R)$ need not be connected. It is a horizontal continuum because it is compact, connected, and meets both lateral sides. The upper and lower boundaries may intersect. We set
\[
\partial_hX=\partial_h^+X\cup\partial_h^-X.
\]
Analogously, write $\partial_vY$ for the union of the two vertical boundaries obtained as the full Hausdorff limits of the corresponding sides of a nested vertical chain. We now define

\[
K^+=\bigcup_{X\in\mathcal X}\partial_hX,
\qquad
K^-=\bigcup_{Y\in\mathcal Y}\partial_vY.
\]
As before, the signs refer to the direction of the iterates used in the construction: $K^+$ records the past and $K^-$ the future. These definitions use the distinguished boundaries of the limiting continua.

\begin{prop}
	\label{prop:boundary-one-sided-invariance}
	For every $X\in\mathcal X$ there are $X'\in\mathcal X$ and a branch $i$ such that
	\[
	f^{-1}(\partial_hX)\subset\partial_hX'\cap V_i.
	\]
	For every $Y\in\mathcal Y$ there are $Y'\in\mathcal Y$ and a branch $i$ such that
	\[
	f(\partial_vY)\subset\partial_vY'\cap H_i.
	\]
	These inclusions also hold for individual distinguished boundaries $\partial_h^\pm$ and $\partial_v^\pm$, with the two labels possibly exchanged.
	Consequently,
	\[
	f^{-1}(K^+)\subset K^+,
	\qquad
	f(K^-)\subset K^-.
	\]
\end{prop}

\begin{proof}
	Let $X$ be represented by $Q_0\supset Q_1\supset\cdots$. For $n\geq1$, let $P_{n-1}\in\mathcal Q_{n-1}$ be the source rectangle of the component whose completion is $Q_n$. Proposition~\ref{prop:rectangular-refinements}(2) gives $P_n\subset P_{n-1}$. Hence these rectangles define $X'\in\mathcal X$. At each finite stage,
	\[
	f^{-1}\bigl((Q_n)_u\cup(Q_n)_d\bigr)
	\subset (P_{n-1})_u\cup(P_{n-1})_d.
	\]
	Passing to Hausdorff limits gives the boundary inclusion. For the individual horizontal boundaries $\partial_h^\pm$, the two horizontal sides of $Q_n$ come from opposite horizontal sides of $f(P_{n-1})$. Pass to a subsequence on which the correspondence between these sides is constant. Taking Hausdorff limits gives the inclusions for the individual boundaries. If both correspondences occur infinitely often, the preimage of each horizontal boundary of $X$ lies in $\partial_h^+X'\cap\partial_h^-X'$, which is possible because the two limiting boundaries need not be disjoint.
	
	To complete the proof for the horizontal boundaries, it remains to verify the inclusion in $V_i$. Let $i$ be such that $Q_0=Q^h(H_i,R)$. By Proposition~\ref{prop:rectangular-refinements}(2), the Markovian components whose horizontal completions are the rectangles $Q_n$ are contained in $H_i$. The horizontal sides of $Q_n$ belong to these components, so taking limits gives $\partial_hX\subset H_i$. Therefore $f^{-1}(\partial_hX)\subset f^{-1}(H_i)=V_i$. The vertical argument is identical, using $f^{-1}$ in the construction and then applying $f$ to the boundaries.
\end{proof}

In particular, $K^+\subset H$ and $K^-\subset f^{-1}(H)$. Their one-sided invariance implies
\[
K^+\cap K^-\subset K.
\]
This intersection is nonempty, since its horizontal and vertical boundary continua cross. The invariant compact set carrying periodic realization remains $K$; the families $K^+$ and $K^-$ provide the one-sided geometric structure. We now introduce the symbolic coding of these objects and relate it to the deck transformations of the horseshoe.

\subsection{The symbolic coding}
\label{subsec:horseshoe-symbolic-coding}

We now describe the symbolic dynamics on $K$. Let $F$ be the normalized lift, and write
\[
T_i(x,y)=(x+i,y),\qquad i\in\Z.
\]
For each symbol $i\in\{1,\ldots,k\}$, the lift $\widetilde H_i$ of the selected component $H_i$ contained in $\widetilde R$ satisfies
\[
\widetilde H_i\subset T_i^{-1}F(\widetilde R)\cap\widetilde R.
\]
The corresponding lift of $V_i=f^{-1}(H_i)$ is
\[
\widetilde V_i=F^{-1}\bigl(T_i(\widetilde H_i)\bigr)\subset\widetilde R.
\]
In particular, $F(\widetilde V_i)=T_i(\widetilde H_i)$. This identity records the displacement associated with each branch.

\begin{figure}[h!]
	\centering
	\includegraphics[width=300 pt]{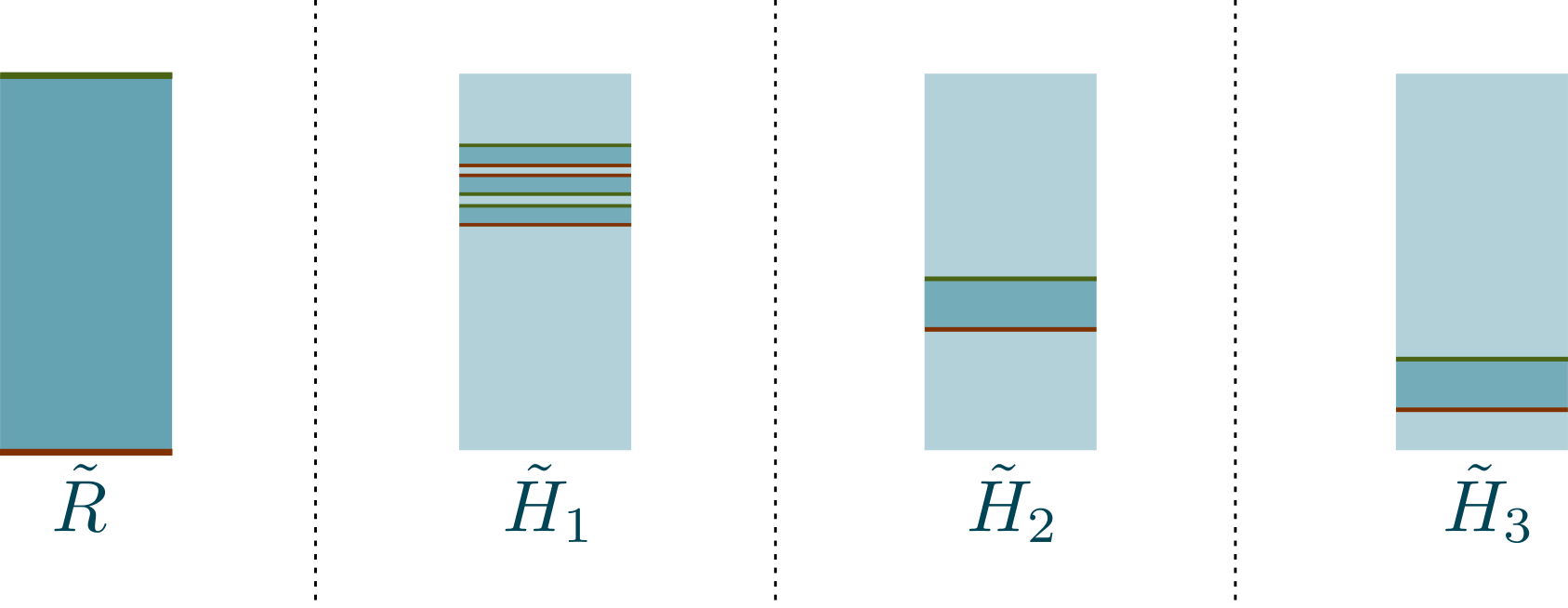}
	\caption{Horizontal branches generated by $F(\widetilde R)$ in the translates $T_1(\widetilde R)$, $T_2(\widetilde R)$ and $T_3(\widetilde R)$.}
\end{figure}

For $z\in K$, define its itinerary $h(z)=\theta_z\in\{1,\ldots,k\}^{\Z}$ by
\[
\theta_z(j)=i\quad\Longleftrightarrow\quad f^j(z)\in H_i.
\]
Equivalently, $\theta_z(j)=i$ if and only if $f^{j-1}(z)\in V_i$. Since the compact sets $H_i$ are pairwise disjoint, each coordinate of $h$ is continuous. The realization established above shows that $h$ is surjective, and
\[
h\circ f=\sigma\circ h,
\qquad
(\sigma\theta)(j)=\theta(j+1).
\]
Thus $f|_{K}$ is semiconjugate to the full shift on $k$ symbols. Every periodic sequence has a periodic point in its fiber, with the same least period, by Proposition~\ref{prop:crossing-realization}. In particular,
\[
h_{\mathrm{top}}(f|_{K})\geq\log k.
\]

Let $\widetilde K\subset\widetilde R$ be the lift of $K$ contained in this rectangle. The branch identities and commutation of $F$ with the deck transformations give, for $z\in K$, its lift $\widetilde z\in\widetilde K$ and $\theta=h(z)$,
\[
F^n(\widetilde z)\in T_{\theta(1)+\cdots+\theta(n)}(\widetilde K),\qquad n\geq1.
\]
This relates the symbolic itinerary to the position of the lifted orbit.

We split a bilateral sequence using the convention
\[
\theta_-(n)=\theta(-n)\quad(n\geq0),
\qquad
\theta_+(n)=\theta(n)\quad(n\geq1).
\]
Thus the past includes the present, and the future starts at time $1$. Denote the corresponding sequence spaces by $\Sigma_-$ and $\Sigma_+$, and their shifts by $\sigma_-$ and $\sigma_+$, respectively; in both cases $(\sigma_\pm\eta)(n)=\eta(n+1)$.

The one-sided invariance proved above also defines itineraries on the boundary families:
\[
\begin{aligned}
	h_-:K^+&\longrightarrow\Sigma_-,
	&h_-(z)(n)=i&\quad\Longleftrightarrow\quad f^{-n}(z)\in H_i,\qquad n\geq0,\\
	h_+:K^-&\longrightarrow\Sigma_+,
	&h_+(z)(n)=i&\quad\Longleftrightarrow\quad f^{n-1}(z)\in V_i,\qquad n\geq1.
\end{aligned}
\]
The latter condition is equivalent to $f^n(z)\in H_i$. These maps are continuous and satisfy
\[
h_-\circ f^{-1}=\sigma_-\circ h_-,
\qquad
h_+\circ f=\sigma_+\circ h_+.
\]
On $K\cap K^+$ and $K\cap K^-$ they agree with the corresponding restrictions of the bilateral itinerary. We next prove that both one-sided maps are surjective and identify their geometric realizations.

\subsection{Local unstable and stable continua}
\label{subsec:horseshoe-local-continua}

We associate finite words with the rectangular refinements. Label $Q^h(H_i,R)\in\mathcal Q_0$ by $(i)$. If a rectangle in $\mathcal Q_{n+1}$ is generated by the image of $P\in\mathcal Q_n$, its word is obtained by placing its present symbol before the word of $P$. Proposition~\ref{prop:rectangular-refinements}(2) ensures that this word extends the word of the receiving rectangle. Thus a rectangle $Q\in\mathcal Q_n$ has a word $(\theta_-(0),\ldots,\theta_-(n))$, read from the present into the past, and
\begin{equation}
	\label{eq:horizontal-refinement-word}
	\partial_h Q\subset\bigcap_{j=0}^n f^j(H_{\theta_-(j)}),
\end{equation}
where $\partial_h Q=Q_u\cup Q_d$. Indeed, the new sides lie in the component with present symbol $\theta_-(0)$, and their preimages lie on the horizontal sides of the source rectangle. Induction proves the formula.

Similarly, label $Q^v(V_i,R)\in\mathcal P_1$ by $(i)$. Each $P\in\mathcal P_n$ then has a future word $(\theta_+(1),\ldots,\theta_+(n))$, and
\begin{equation}
	\label{eq:vertical-refinement-word}
	\partial_v P\subset\bigcap_{j=1}^n f^{-j}(H_{\theta_+(j)}),
\end{equation}
where $\partial_v P=P_l\cup P_r$. Here applying $f$ sends the new vertical sides into the vertical sides of their source rectangle.

Every rectangle with word $(\theta_-(0),\ldots,\theta_-(n))$ has a child with word $(\theta_-(0),\ldots,\theta_-(n),j)$, for each symbol $j$. For $n=0$, apply Lemma~\ref{lem:markov-restriction} to $f(Q^h(H_j,R))\subset f(R)$ and $H_{\theta_-(0)}$. For $n\geq1$, let $P_Q\in\mathcal Q_{n-1}$ be the source of the actual component associated with the receiving rectangle $Q$. Its word is $(\theta_-(1),\ldots,\theta_-(n))$. By induction, $P_Q$ contains a rectangle $P\in\mathcal Q_n$ with word $(\theta_-(1),\ldots,\theta_-(n),j)$. Apply the same lemma to $f(P)\subset f(P_Q)$ and the actual component associated with $Q$. The resulting completion is a child of $Q$ with the required word, and belongs to our refinement because we retained all good components. The vertical argument uses $f^{-1}$ in the same way.

Consequently, every past sequence $\theta_-$ determines at least one nested chain $Q_n\in\mathcal Q_n$ with words $(\theta_-(0),\ldots,\theta_-(n))$. Denote its limiting horizontal continuum by $X_{\theta_-}^{\alpha}$, where $\alpha$ indexes the distinct limits of such chains. Similarly, every future sequence $\theta_+$ determines limiting vertical continua $Y_{\theta_+}^{\beta}$, obtained from chains whose words are $(\theta_+(1),\ldots,\theta_+(n))$. As nested intersections of topological disks, these continua are filled:
\[
\Fill(X_{\theta_-}^{\alpha})=X_{\theta_-}^{\alpha},
\qquad
\Fill(Y_{\theta_+}^{\beta})=Y_{\theta_+}^{\beta}.
\]
Their defining rectangles give the approximations established in the preceding subsection, with their two distinguished sides coming from opposite sides of the appropriate iterate of $R$.

Passing to the limits of the sides in~\eqref{eq:horizontal-refinement-word} and~\eqref{eq:vertical-refinement-word} gives
\[
\partial_h X_{\theta_-}^{\alpha}\subset h_-^{-1}(\theta_-),
\qquad
\partial_v Y_{\theta_+}^{\beta}\subset h_+^{-1}(\theta_+).
\]
The distinguished boundaries depend only on the limiting continuum, and their points have unique itineraries. Thus the sequence associated with a limiting continuum is independent of its representing chain. Since every member of $\mathcal X$ or $\mathcal Y$ arises from such a chain, we have
\[
h_-^{-1}(\theta_-)=\bigcup_\alpha\partial_hX_{\theta_-}^{\alpha},
\qquad
h_+^{-1}(\theta_+)=\bigcup_\beta\partial_vY_{\theta_+}^{\beta}.
\]
In particular, $h_-$ and $h_+$ are surjective and give the one-sided semiconjugacies for $f^{-1}|_{K^+}$ and $f|_{K^-}$.

We refer to $X_{\theta_-}^{\alpha}$ and $Y_{\theta_+}^{\beta}$ as the \emph{local unstable and stable continua} associated with these itineraries. Their symbolic labels and the dynamical inclusions below concern their distinguished boundaries; the filled continua retain the rectangular geometry needed for the approximations. This terminology refers to the prescribed past or future behavior and does not assert metric contraction. The indices $\alpha$ and $\beta$ refer to limits of refinement chains, rather than to connected components of the coding fibers.

The boundary inclusions respect the one-sided itineraries. More precisely, Proposition~\ref{prop:boundary-one-sided-invariance} gives
\[
\begin{aligned}
	f^{-1}(\partial_hX_{\theta_-}^{\alpha})
	&\subset\partial_hX_{\sigma_-\theta_-}^{\alpha'}\cap V_{\theta_-(0)},\\
	f(\partial_vY_{\theta_+}^{\beta})
	&\subset\partial_vY_{\sigma_+\theta_+}^{\beta'}\cap H_{\theta_+(1)}
\end{aligned}
\]
for appropriate limiting continua on the right. These are the inclusions used to extend local boundary continua along compatible chains in the next section.

Finally, fix a bilateral itinerary $\theta$. Every horizontal boundary continuum of $X_{\theta_-}^{\alpha}$ meets every vertical boundary continuum of $Y_{\theta_+}^{\beta}$. Each such intersection is contained in
\[
K^+\cap K^-\cap h^{-1}(\theta)\subset K.
\]
Thus every bilateral itinerary is realized already at an intersection of local unstable and stable boundary continua. Periodic realization, as proved above, is asserted in the invariant compact set $K$.

\subsection{Rotation carried by the coding}

We now return to the rotational information encoded by the symbols. The estimates only require that the relevant half-orbit stay in $R$. Set
\[
C=\sup\{\lvert\pr_1(u)-\pr_1(v)\rvert:u,v\in\widetilde R\}+k-1.
\]

If $z\in K^-$ has future itinerary $\theta_+=h_+(z)$ and $\widetilde z\in\widetilde R$ is its lift, then
\[
F^n(\widetilde z)\in T_{\sum_{j=1}^n\theta_+(j)}(\widetilde R).
\]
This follows by following the successive branches, using $F(\widetilde V_i)=T_i(\widetilde H_i)$. Backward iteration uses the branches ending at times $0,-1,\ldots,-n+1$. Replacing their sum by $\sum_{j=1}^n\theta_-(j)$ changes it by $\theta_-(0)-\theta_-(n)$, whose absolute value is at most $k-1$. Consequently, for every $n\geq1$,
\begin{equation}
	\label{eq:future-symbolic-rotation}
	\left|\frac{\pr_1(F^n(\widetilde z)-\widetilde z)}{n}
	-\frac1n\sum_{j=1}^n\theta_+(j)\right|\leq\frac Cn
	\qquad(z\in K^-),
\end{equation}
and
\begin{equation}
	\label{eq:past-symbolic-rotation}
	\left|\frac{\pr_1(F^{-n}(\widetilde z)-\widetilde z)}{-n}
	-\frac1n\sum_{j=1}^{n}\theta_-(j)\right|\leq\frac Cn
	\qquad(z\in K^+).
\end{equation}
The same estimates hold for every point of $K$, using the corresponding parts of its bilateral itinerary. Both rotation averages start at index $1$; $\theta(0)$ specifies the initial component in the chosen base rectangle $\widetilde R$.

Whenever the limits exist, define
\[
\rho(\theta_-)=\lim_{n\to\infty}\frac1n\sum_{j=1}^{n}\theta_-(j),
\qquad
\rho(\theta_+)=\lim_{n\to\infty}\frac1n\sum_{j=1}^n\theta_+(j).
\]
They equal, respectively, the negative-time and positive-time rotation numbers of the corresponding points. In particular, $\rho(\theta_-)$ is shared by every point of $\partial_hX_{\theta_-}^{\alpha}$, and $\rho(\theta_+)$ by every point of $\partial_vY_{\theta_+}^{\beta}$. If a symbolic average does not converge, the corresponding rotation averages have exactly the same accumulation values.

Periodic one-sided itineraries have rational averages, obtained by averaging over a period. The same holds for eventually periodic itineraries, whose finite initial part does not affect the limit. For a periodic bilateral itinerary, the two averages coincide; we denote their common value by $\rho(\theta)$.

\begin{prop}
	\label{prop:rotation-horseshoe}
	For the compact invariant set $K$ and the normalized lift $F$,
	\[
	\rho_{K}(F)=[1,k].
	\]
	Every number in this interval is realized by a point of $K^+\cap K^-\subset K$. Every rational number in the interval is realized by a periodic point of $K$.
\end{prop}

\begin{proof}
	Every symbolic average lies in $[1,k]$. The uniform estimate~\eqref{eq:future-symbolic-rotation} therefore gives $\rho_{K}(F)\subset[1,k]$.
	
	Conversely, given $\rho\in[1,k]$, choose a future sequence with average $\rho$. Choose a past sequence with the same average and combine them into a bilateral itinerary $\theta$. An intersection of a boundary of $X_{\theta_-}^{\alpha}$ with a boundary of $Y_{\theta_+}^{\beta}$ gives a point of $K^+\cap K^-$ with this itinerary. The two estimates give rotation number $\rho$ in both time directions.
	
	If $\rho$ is rational, the required frequency is rational, so one may choose a periodic word with average $\rho$. Proposition~\ref{prop:crossing-realization} gives a periodic point in $K$ realizing its periodic repetition. Its rotation number is $\rho$ by the same estimate.
\end{proof}

If the initial horseshoe had period $q$ for a map $f_0$, with lift $F_0$, and we normalized by setting $f=f_0^q$ and $F=T_{-\ell}F_0^q$, the rotation numbers for $F_0$ are obtained by the conversion
\[
\rho_0=\frac{\ell+\rho}{q}.
\]
The corresponding compact $f_0$-invariant set is $\bigcup_{j=0}^{q-1}f_0^j(K)$, with rotation interval $[(\ell+1)/q,(\ell+k)/q]$.

\subsection{The finite-cover case}
\label{subsec:horseshoe-finite-cover}

Suppose now that $\widetilde R$ need not project injectively to $\A$. The construction applies without an additional iterate when the branches are arranged along a deck transformation $S=T_N$, with $N\geq1$, such that
\[
\widetilde R\cap S^j(\widetilde R)=\varnothing\quad(j\neq0),
\qquad
F(\widetilde R)\xrightarrow{M}_h S^i(\widetilde R)\quad(1\leq i\leq k).
\]
Consider the intermediate annulus and its covering maps
\[
\R^2\xrightarrow{\check\pi}\check\A:=\R^2/\langle S\rangle
\xrightarrow{p}\A.
\]
The first condition makes $\check R=\check\pi(\widetilde R)$ an embedded rectangle. Since $F$ commutes with $S$, it induces a homeomorphism $\check f$ of $\check\A$, with $p\circ\check f=f\circ p$. Each selected branch projects to a horizontal Markovian component generated by $\check f(\check R)$ in $\check R$. Indeed, projection is injective on both rectangles, and the boundary of the selected open component projects to their boundaries, so its image is a whole component. The distinguished sides and the completion project as well. Thus the entire construction is carried out in $\check\A$ using $\check f$ itself.

The return condition in the preceding display is essential to this application. Choosing a large finite cover merely to embed $\widetilde R$ does not, by itself, turn arbitrary translated intersections into returns to that embedded rectangle. Here the cover is chosen for the deck transformation already defining the branches.

We obtain $\check K$, the boundary families $\check K^+$ and $\check K^-$, and the associated horizontal and vertical continua. Their projections define the corresponding sets downstairs; in particular,
\[
K=p(\check K),\qquad f(K)=K.
\]
The projected boundary families retain their one-sided invariance, and periodic points of $\check K$ project to periodic points of $K$. Their least periods may decrease. The symbolic coding and the rectangular ordering are kept in the intermediate cover: different points of $\check K$ can project to the same point, so a single-valued coding downstairs is not asserted. A distinguished boundary downstairs means the image of the corresponding boundary upstairs; statements using rectangular order or completion are applied before projection.

Intersections carrying prescribed itineraries are likewise formed upstairs and then projected. In particular,
\[
p(\check K^+\cap\check K^-)\subset K.
\]
Additional intersections between projected continua need not arise from intersections of the chosen lifts, so they are not automatically assigned a joint itinerary.

In coordinates where $S$ is one unit of horizontal translation, the rotation interval upstairs is $[1,k]$. In the original coordinates, each symbol $i$ records the displacement $Ni$, so
\[
\rho_{K}(F)=[N,Nk].
\]
The one-sided estimates hold with symbols $Ni$ and with the constant
\[
C_N=\sup\{\lvert\pr_1(u)-\pr_1(v)\rvert:u,v\in\widetilde R\}+N(k-1).
\]
The second term accounts for the backward endpoint correction, just as before. Hence projected boundary points retain their prescribed one-sided rotation behavior, and every rational in this interval is realized by a periodic point of the projected invariant set. If one also passed to an iterate and normalized the lift as above, the conversion for a symbolic average $\rho\in[1,k]$ becomes $\rho_0=(\ell+N\rho)/q$.

Finally, passing through this finite cover preserves entropy on the compact invariant set:
\[
h_{\mathrm{top}}(f|_{K})
=h_{\mathrm{top}}(\check f|_{\check K})
\geq\log k.
\]
Indeed, the deck transformations of $p$ commute with $\check f$. Thus the union of their finitely many translates of $\check K$ has the same entropy as $\check K$ and is exactly $p^{-1}(K)$. Its projection to $K$ is a finite covering and, with the induced covering metrics, a local isometry. Proposition~8.12 of~\cite{PAMiliton} therefore applies. The covering degree does not introduce a time factor; only an actual passage from $f_0$ to $f_0^q$ divides the entropy bound by $q$.


\section{Chaotic Seas}
\label{ch:chaotic-seas-instability-regions}

In this section, we associate with a rotational horseshoe two global invariant sets, the unstable and stable chaotic seas. Starting from the local unstable and stable continua constructed in the previous section, we extend their horizontal and vertical boundary continua along their symbolic itineraries.

The main result of the section shows that the resulting chaotic seas are much more rigid than their definition might suggest. Although they are defined using all symbolic itineraries and all the corresponding boundary continua, each chaotic sea can be recovered from the global dynamics of a single boundary continuum associated with an itinerary which is not eventually $2$-periodic. As a consequence, the unstable and stable chaotic seas are closed, connected, essential, and invariant, and their rotation sets contain the rotation interval carried by the horseshoe.

We then derive dynamical consequences of this characterization. In particular, connected open sets meeting a chaotic sea are stretched arbitrarily far in the appropriate time direction and eventually cross the rectangular refinements associated with the horseshoe. These properties will be fundamental in the non-wandering setting studied in the next section.

As in the previous section, we first work with a rotational horseshoe of period $1$ supported on a rectangle $R\subset\A$.

\subsection{Global stable and unstable structures}
\label{sec:global-stable-unstable-sets}

\subsubsection{Global stable and unstable sets}

Recall that, for every past itinerary $\theta_-$ and future itinerary $\theta_+$, we have the families of local continua
\[
\{X_{\theta_-}^{\alpha}:\alpha\in I_{\theta_-}\},
\qquad
\{Y_{\theta_+}^{\beta}:\beta\in J_{\theta_+}\}.
\]
Their members are limits of nested chains of horizontal and vertical refinement rectangles, respectively. The dynamical inclusions established in the previous section concern their distinguished boundary continua. We use these inclusions to construct the global sets.

We do not assume any identification between the index sets associated with different itineraries. Whenever an argument concerns a single local continuum, we will usually fix one and omit the superscript $\alpha$ or $\beta$ in order to simplify the notation.

Recall that, with our convention $\theta_-(n)=\theta(-n)$ for $n\in\N$, the shift on a past itinerary corresponds to the inverse shift on the associated bi-infinite itinerary. More precisely,
\[
(\sigma_-\theta_-)(n)=\theta_-(n+1)=\theta(-(n+1))=(\sigma^{-1}\theta)(-n).
\]
Thus, applying $\sigma_-$ to a past itinerary amounts to moving one step backwards in the corresponding bi-infinite itinerary.

We begin with the unstable construction. The following observation is the key ingredient for extending a local boundary continuum.

\begin{lemma}
	\label{lem:extension-local-unstable-continuum}
	Let $C_0$ be either horizontal boundary continuum of $X_{\theta_-}^{\alpha}$. There is a sequence of horizontal boundary continua $C_n$, associated with the itineraries $\sigma_-^n\theta_-$, such that
	\[
	f^{-1}(C_n)\subset C_{n+1}\qquad(n\geq0).
	\]
	Similarly, if $D_0$ is either vertical boundary continuum of $Y_{\theta_+}^{\beta}$, there is a sequence of vertical boundary continua $D_n$, associated with $\sigma_+^n\theta_+$, such that
	\[
	f(D_n)\subset D_{n+1}\qquad(n\geq0).
	\]
\end{lemma}

\begin{proof}
	Use the individual-boundary inclusions established in Proposition~\ref{prop:boundary-one-sided-invariance}, first for $C_0$ and then successively for the resulting boundary continua. At each step the itinerary is shifted by $\sigma_-$, as established in the symbolic coding. The stable statement follows in the same way, using $f$ and $\sigma_+$.
\end{proof}

For each horizontal boundary continuum, fix one of the continuations supplied by the lemma and use this choice whenever that continuum occurs. Make the analogous choices for vertical boundary continua. Thus the sequence starting at $C_n$ is the tail $C_n,C_{n+1},\ldots$ of the sequence starting at $C_0$, and similarly for the stable construction. All the arguments below apply to any such fixed choices.

For
\[
C_0=\partial_h^+X_{\theta_-}^{\alpha}
\qquad\text{or}\qquad
C_0=\partial_h^-X_{\theta_-}^{\alpha},
\]
define the corresponding \emph{global unstable set} by
\[
W^u(C_0):=\bigcup_{n\geq0}f^n(C_n).
\]

\begin{figure}[h!]
	\centering
	\includegraphics[width=340 pt]{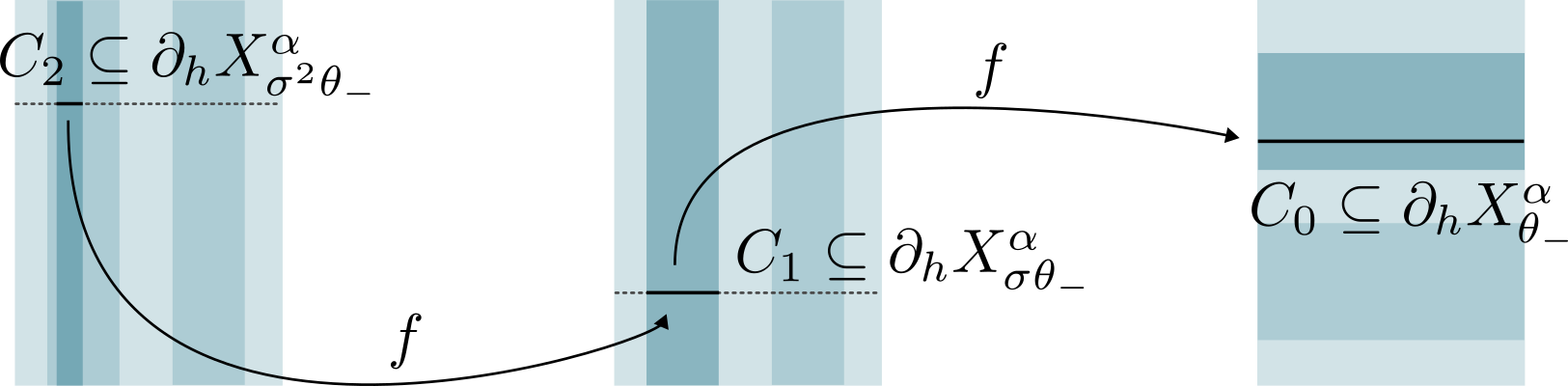}
	\caption{\small \centering Sequence of horizontal boundary continua used in the definition of the global unstable set $W^u(C_0)$.}
\end{figure}

Since
\[
C_0\subset f(C_1)\subset f^2(C_2)\subset\cdots,
\]
this is an increasing union of continua and is therefore connected. The upper or lower character of $C_n$ need not be preserved along the sequence.

\medskip

Likewise, for
\[
D_0=\partial_v^+Y_{\theta_+}^{\beta}
\qquad\text{or}\qquad
D_0=\partial_v^-Y_{\theta_+}^{\beta},
\]
define the corresponding \emph{global stable set} by
\[
W^s(D_0):=\bigcup_{n\geq0}f^{-n}(D_n).
\]
These sets are also increasing unions of continua and hence connected. Recall that $\partial_v^+$ and $\partial_v^-$ denote the right and left vertical boundary continua, respectively; their signs may also change along the sequence.

These constructions are compatible with the shift. Indeed,
\[
f^{-1}(W^u(C_0))
=\bigcup_{n\geq0}f^n(C_{n+1})
=W^u(C_1),
\qquad
f(W^s(D_0))=W^s(D_1).
\]
Here the first equality uses $f^{-1}(C_0)\subset C_1$, and the last equalities use our consistent choices of continuations. More generally,
\[
f^{-m}(W^u(C_0))=W^u(C_m),
\qquad
f^m(W^s(D_0))=W^s(D_m)
\qquad(m\geq0).
\]

The stable and unstable sets do not exhibit uniform contraction and expansion, respectively. Nevertheless, the rectangle $R$ plays the role of an attracting region for forward iterates of the stable sets and backward iterates of the unstable sets, as stated in the following remark.

\begin{rmk}
	Let $X$ and $Y$ be continua contained in finite stages of the corresponding global constructions. More precisely, suppose that, for some $m\geq0$,
	\[
	X\subset f^m(C_m),
	\qquad
	Y\subset f^{-m}(D_m).
	\]
	Then, for every $n\geq m$,
	\[
	f^{-n}(X)\subset C_n\subset R,
	\qquad
	f^n(Y)\subset D_n\subset R.
	\]
\end{rmk}

\subsubsection{Crossing the rectangular refinements}

We record the iterated crossing property, following the generating rectangles associated with each refinement. Recall that, for $Q\in\mathcal Q_n$ with $n\geq1$, its generating rectangle $P_Q$ belongs to $\mathcal Q_{n-1}$. Its image $f(P_Q)$ generates the component $E_Q$ whose horizontal completion is $Q$. At the initial level, $P_Q=R$.

\begin{lemma}
	\label{lem:iterated-refinement-crossing}
	For every $Q\in\mathcal Q_n$, the following properties hold.
	\begin{enumerate}
		\item If $C$ is a horizontal continuum of $R$, then $f^{n+1}(C)\cap Q$ contains a horizontal continuum of $Q$.
		\item Every vertical arc $\gamma$ of $Q$ contains a subarc $\alpha$ such that $f^{-(n+1)}(\alpha)$ is a vertical arc of $R$.
	\end{enumerate}
	The analogous statements hold for $Q\in\mathcal P_n$, exchanging horizontal and vertical and replacing $f^{n+1}$ by $f^{-n}$.
\end{lemma}

\begin{proof}
	Let $Q\in\mathcal Q_n$. By Lemma~\ref{lem:markov-crossing-arcs}, for every horizontal continuum $C$ of its generating rectangle $P_Q$, the set $f(C)$ contains a horizontal continuum of $Q$ lying in $E_Q$. The same lemma shows that every vertical arc of $Q$ contains a subarc in $E_Q$ joining the horizontal sides of $f(P_Q)$. Its preimage is a vertical arc of $P_Q$.
	
	At level zero, $P_Q=R$, so these are the required assertions. For $n\geq1$, the generating rectangle $P_Q\in\mathcal Q_{n-1}$ satisfies the assertions by induction. Applying the one-step crossing just described proves~(1). For~(2), apply the induction hypothesis to the vertical arc obtained in $P_Q$, and then apply $f$ to its selected subarc. Reversing time and exchanging the two directions gives the vertical statements.
\end{proof}

We make these generating chains explicit by writing
\[
P\leadsto Q\qquad\text{when }P=P_Q.
\]

\begin{figure}[h!]
	\centering
	\includegraphics[width=280 pt]{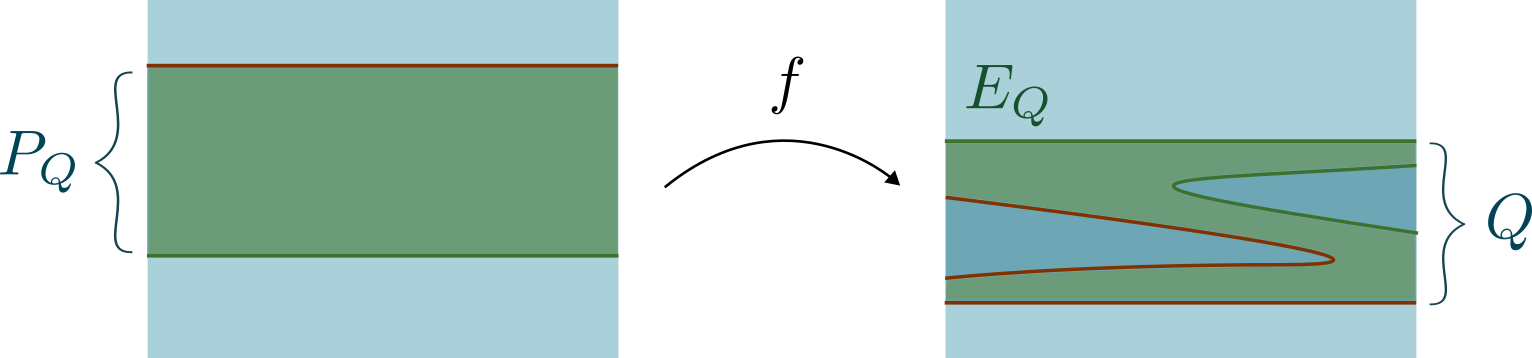}
\end{figure}

For horizontal refinements, this means that $f(P)$ generates the selected component $E_Q$ and that $Q$ is its horizontal completion. In particular, $f(P)\xrightarrow{M}_hQ$. The curved arrow records the generating relation, including the selected completion. It does not assert containment of one rectangle in the other.

Every $Q\in\mathcal Q_n$ therefore comes with a chain
\[
R\leadsto Q_0\leadsto Q_1\leadsto\cdots\leadsto Q_n=Q,
\qquad Q_j\in\mathcal Q_j,
\]
obtained by setting $Q_{j-1}=P_{Q_j}$ successively. These are the generating rectangles followed in the preceding proof. They need not form a nested chain: at each step, the geometric father of $Q_j$ is the receiving rectangle in $\mathcal Q_{j-1}$ that contains it, while $Q_{j-1}$ is its generating rectangle. Applying Lemma~\ref{lem:markov-concatenation} along the chain also gives
\[
f^{n+1}(R)\xrightarrow{M}_h Q.
\]

\begin{figure}[h!]
	\centering
	\includegraphics[width=340 pt]{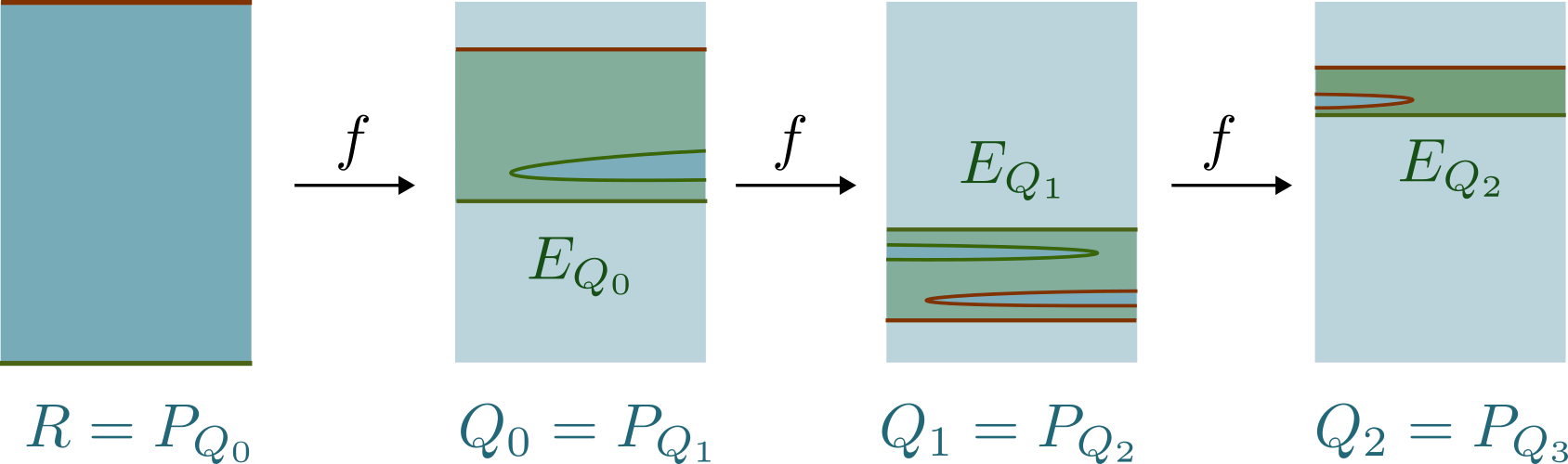}
	\caption{\small \centering A chain of generating rectangles}
\end{figure}

For a vertical refinement $Q\in\mathcal P_n$, we use the same curved arrow for the generating relation under $f^{-1}$. Thus its chain has the form
\[
R\leadsto Q_1\leadsto\cdots\leadsto Q_n=Q,
\qquad Q_j\in\mathcal P_j,
\]
and $f^{-n}(R)\xrightarrow{M}_vQ$. The family under consideration specifies the time direction.

\subsection{Chaotic seas}
\label{sec:chaotic-seas}

\subsubsection{Definition and main result}
\leavevmode\par
Motivated by the accumulation of stable and unstable manifolds in hyperbolic dynamics, we seek a common set accumulated on by the global unstable or stable sets generated by the horseshoe. We therefore consider, separately for each family, the intersection of their closures. Working with the distinguished boundary continua keeps this construction tied to the dynamical structure established above, without attributing that structure to the interiors of the filled local continua.

We define the \emph{unstable} and \emph{stable chaotic seas} associated with $R$, respectively, by
\[
\mathcal S^u(R)
:=
\bigcap_{\substack{
		\theta_-\in\{1,\ldots,k\}^{\N}\\
		\alpha\in I_{\theta_-}
}}
\left(
\Cl\left(W^u\bigl(\partial_h^+X^\alpha_{\theta_-}\bigr)\right)
\cap
\Cl\left(W^u\bigl(\partial_h^-X^\alpha_{\theta_-}\bigr)\right)
\right),
\]
and
\[
\mathcal S^s(R)
:=
\bigcap_{\substack{
		\theta_+\in\{1,\ldots,k\}^{\N^*}\\
		\beta\in J_{\theta_+}
}}
\left(
\Cl\left(W^s\bigl(\partial_v^+Y^\beta_{\theta_+}\bigr)\right)
\cap
\Cl\left(W^s\bigl(\partial_v^-Y^\beta_{\theta_+}\bigr)\right)
\right).
\]

These definitions involve all symbolic itineraries and both distinguished boundaries of every associated local continuum. Recall that a given itinerary may correspond to more than one local continuum: these are indexed by $\alpha\in I_{\theta_-}$ in the unstable case and by $\beta\in J_{\theta_+}$ in the stable case.

We say that a past itinerary $\theta_-$ is \emph{eventually $2$-periodic} if $\theta_-(n+2)=\theta_-(n)$ for all sufficiently large $n$. The same definition applies to future itineraries.

The resulting sets are, however, much more rigid than the definition suggests: a single itinerary which is not eventually $2$-periodic already determines the whole corresponding chaotic sea. The main result of the section is the following.

\begin{thm}
	\label{thm:properties-chaotic-sea}
	The unstable chaotic sea $\mathcal S^u(R)$ is a closed, connected, essential and $f$-invariant set. For the compact invariant set $K$ defined by the horseshoe,
	\[
	\rho_{K}(F)\subseteq\rho_{\mathcal S^u(R)}(F).
	\]
	Moreover, if $\theta_-$ is a past itinerary which is not eventually $2$-periodic, then, for every $\alpha\in I_{\theta_-}$ and either horizontal boundary continuum of $X^\alpha_{\theta_-}$,
	\[
	\Cl\left(W^u\bigl(\partial_h^\pm X^\alpha_{\theta_-}\bigr)\right)
	=\mathcal S^u(R).
	\]
	The analogous statements hold for the stable chaotic sea $\mathcal S^s(R)$, replacing past itineraries by future itineraries.
\end{thm}

The proof of Theorem~\ref{thm:properties-chaotic-sea} will be built through the next two subsubsections. We first identify the symbolic mechanism that guarantees accumulation from both sides of the relevant continua, and then establish the topological properties needed to conclude the proof.

\subsubsection{Non-extremal itineraries and two-sided accumulation}

The only symbolic obstruction to two-sided accumulation is persistent extremality in the successive rectangular refinements. We first make this precise.

The role of the hypothesis ``not eventually $2$-periodic'' is analogous to the distinction between interior and boundary points in the Cantor set arising in the classical Smale horseshoe. In that case, the sets determined by one-sided symbolic itineraries form a Cantor family of horizontal continua. The itineraries which are eventually constant correspond to boundary points of the complementary intervals appearing in the successive Cantor constructions, whereas the other points are accumulated from both sides by other elements of the Cantor set.

In our setting, the successive refinements may reverse the local order. For this reason, the exceptional itineraries are not necessarily eventually constant, but eventually $2$-periodic. The relevant feature of an itinerary which is not eventually $2$-periodic is that its defining rectangles cannot remain extremal at all sufficiently deep levels. This is the property that will be used in this section.

Let $\mathcal Q_n(\theta_-)$ denote the rectangles in $\mathcal Q_n$ with word $(\theta_-(0),\ldots,\theta_-(n))$. Recall that these are horizontal subrectangles of $R$ with pairwise disjoint interiors. Their horizontal sides come from opposite sides of $f^{n+1}(R)$, possibly with their labels exchanged, and satisfy
\[
f^{-j}(\partial_h Q)\subset H_{\theta_-(j)}
\qquad\text{for every }0\leq j\leq n.
\]
Thus the points of their horizontal sides follow the prescribed finite past itinerary. Set
\[
K_n(\theta_-):=\bigcup_{Q\in\mathcal Q_n(\theta_-)}Q.
\]
In particular,
\[
K_0(\theta_-)=Q^h(H_{\theta_-(0)},R).
\]
For $X=X_{\theta_-}^{\alpha}$, choose one of its defining chains and write
\[
W_n\in\mathcal Q_n(\theta_-),
\qquad
W_{n+1}\subset W_n,
\qquad
X=\bigcap_{n\geq0}W_n.
\]
Thus every neighborhood of $X$ contains all sufficiently deep rectangles $W_n$.

We use the vertical order on horizontal refinement rectangles, writing $Q_1\preccurlyeq_R Q_2$ when $Q_1$ lies below $Q_2$. Rectangles at the same level have pairwise disjoint interiors and are ordered in this way. For $Q\in\mathcal Q_n$, denote by $Q^{\max}$ and $Q^{\min}$ its uppermost and lowermost children in $\mathcal Q_{n+1}$, respectively. To include the initial level in this notation, let $R^{\max}$ and $R^{\min}$ denote the uppermost and lowermost rectangles of $\mathcal Q_0$.

Recall that $P_Q\leadsto Q$ denotes the generating relation introduced after Lemma~\ref{lem:iterated-refinement-crossing}: $f(P_Q)$ generates the component $E_Q$ whose horizontal completion is $Q$. Here $Q\in\mathcal Q_n$ and $P_Q\in\mathcal Q_{n-1}$ for $n\geq1$; at level zero, $P_Q=R$.

The horizontal sides of $Q$ come from opposite sides of $P_Q$ after applying $f$. Define
\[
\varepsilon(Q)=
\begin{cases}
	+1,& Q_u\subset f((P_Q)_u),\\
	-1,& Q_u\subset f((P_Q)_d).
\end{cases}
\]

\begin{figure}[h!]
	\centering
	\includegraphics[width=220 pt]{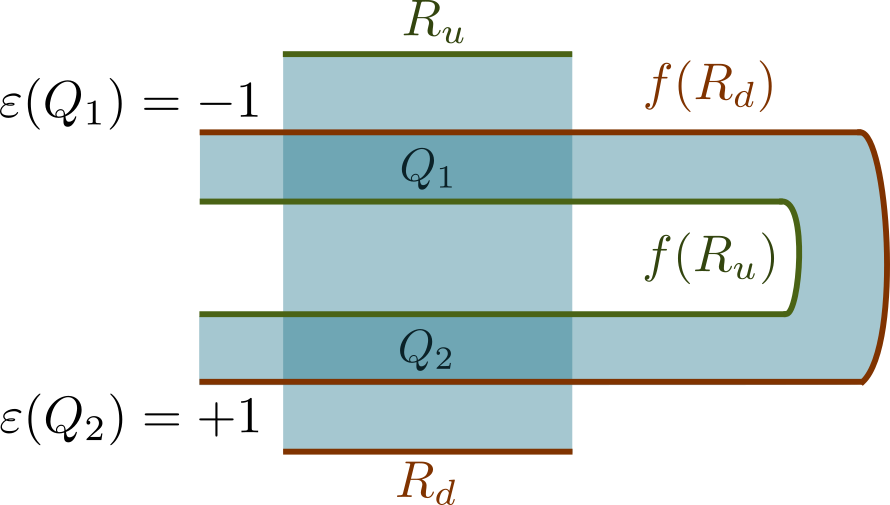}
	\caption{\small \centering The rectangles $Q_1$ and $Q_2$ are horizontal Markovian refinements at level $n=0$. The local vertical order is reversed in $Q_1$, so $\varepsilon(Q_1)=-1$, and preserved in $Q_2$, so $\varepsilon(Q_2)=+1$.}
\end{figure}

This records whether the horizontal sides preserve or reverse their order in the passage $P_Q\leadsto Q$.

\begin{lemma}
	\label{lem:transport-horizontal-extremal}
	The extremal children of $P_Q$ generate the extremal children of $Q$. If $\varepsilon(Q)=+1$, the uppermost child generates the uppermost child and the lowermost generates the lowermost:
	\[
	(P_Q)^{\max}\leadsto Q^{\max},
	\qquad
	(P_Q)^{\min}\leadsto Q^{\min}.
	\]
	If $\varepsilon(Q)=-1$, this correspondence is reversed:
	\[
	(P_Q)^{\min}\leadsto Q^{\max},
	\qquad
	(P_Q)^{\max}\leadsto Q^{\min}.
	\]
	Moreover, both passages between the corresponding children preserve the order of the horizontal sides if $P_Q\leadsto Q$ preserves it, and reverse that order if $P_Q\leadsto Q$ reverses it. Equivalently,
	\[
	\varepsilon(Q^{\max})=\varepsilon(Q^{\min})=\varepsilon(Q).
	\]
	The analogous assertions hold for vertical refinements, with $f^{-1}$ in place of $f$.
\end{lemma}

\begin{proof}
	Write $Q\in\mathcal Q_n$. By Proposition~\ref{prop:rectangular-refinements}(2), its children are generated precisely by the rectangles $P\in\mathcal Q_n$ contained in $P_Q$. Each of these rectangles generates at least one good component in $Q$, by Lemma~\ref{lem:markov-restriction}. We compare the uppermost and lowermost of all these components.
	
	First suppose that the horizontal sides of these rectangles are proper crosscuts of $P_Q$ and that the rectangles are pairwise disjoint. Choose a vertical arc of $Q$ with interior in $\Interior(E_Q)$, transverse to their boundary images and with the smallest possible finite number of intersections. As in the proof of Lemma~\ref{lem:markov-component-selection}, an arc that returns to the same lateral side can be avoided by a small deformation. The same deformation removes repeated crossings of a single horizontal crosscut. Thus the remaining boundary arcs cross $Q$ horizontally and are encountered once, in their vertical order.
	
	Suppose that $\varepsilon(Q)=+1$ and follow this vertical arc from top to bottom. Its preimage goes from the upper to the lower side of $P_Q$. Before crossing any non-extremal rectangle from one horizontal side to the other, it must cross the uppermost rectangle in the family. This first passage enters through its upper side and leaves through its lower side. It therefore gives the uppermost good component in $Q$, generated by $(P_Q)^{\max}$, with the same orientation as $Q$. Reading from the bottom gives the corresponding assertion for $(P_Q)^{\min}$. If $\varepsilon(Q)=-1$, the preimage runs in the opposite direction, so the two extremal rectangles are interchanged and both resulting orientations are negative. This proves the assertions in this case.
	
	For boundary contacts, replace each rectangle by increasing horizontal subrectangles whose horizontal sides are proper crosscuts of $P_Q$. The approximating rectangles are pairwise disjoint, so the preceding argument applies. Every original good component contains good components generated by these subrectangles, by Lemma~\ref{lem:markov-restriction}. Conversely, pass to a subsequence of approximating components lying in one original open component; only finitely many original components cross $Q$ horizontally, since their boundary crossings lie on two fixed simple arcs. The distinguished crossings converge to crossings on opposite original horizontal sides. They remain disjoint, since those sides are disjoint compact sets, and bound the original component's horizontal completion. Consequently, an uppermost approximating component can only limit to the uppermost original component: otherwise, an original component above it would itself contain approximating good components above it. The same holds for the lowermost components, and the assignment of their two sides is preserved in the limit. This proves the general case. Reversing time and exchanging the directions gives the vertical assertions.
\end{proof}

\begin{figure}[h!]
	\centering
	\includegraphics[width=380 pt]{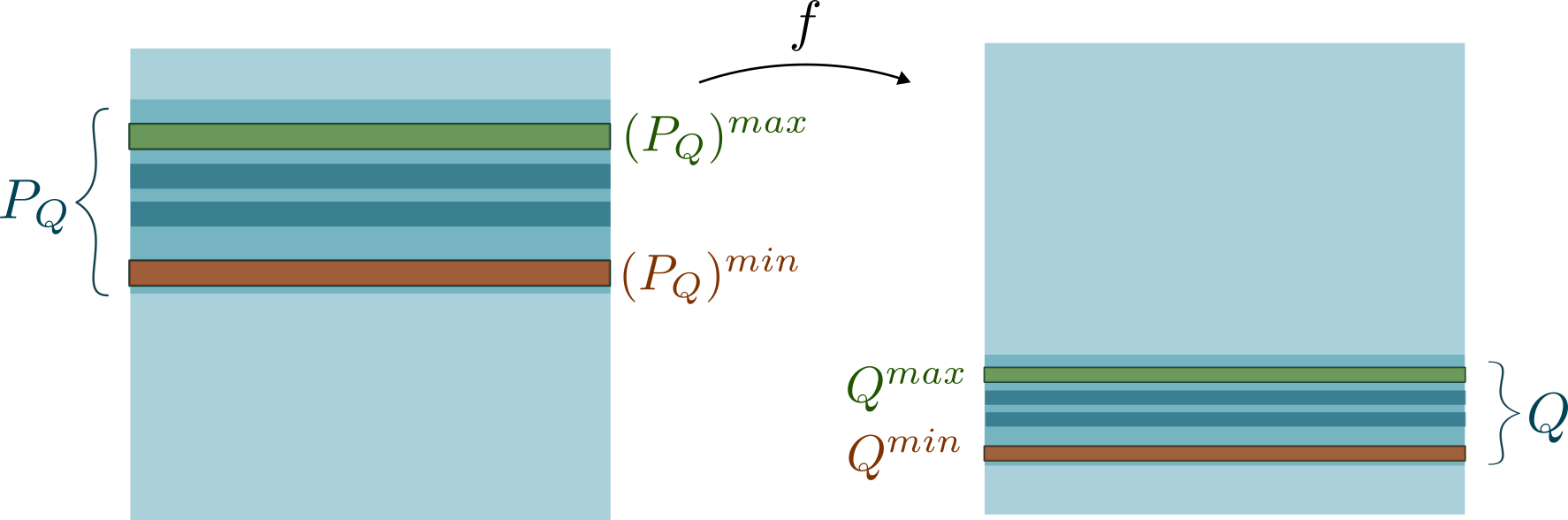}
	\caption{\small \centering Behaviour of the extremal children when $\varepsilon(Q)=+1$.}
\end{figure}

The next proposition identifies the symbolic consequence of remaining extremal at every sufficiently deep refinement.

\begin{prop}
	\label{prop:eventually-two-periodic}
	Let $\theta_-$ be a past itinerary and let $X_{\theta_-}^{\alpha}$ be one of its associated unstable continua, with defining rectangles $W_n$. Assume that there exists $n_0\in\N$ such that $W_{n+1}=W_n^{\max}$ for every $n\geq n_0$. Then
	\[
	\theta_-(n+2)=\theta_-(n)
	\qquad\text{for every }n\geq n_0+2.
	\]
	In particular, $\theta_-$ is eventually $2$-periodic. The analogous statement holds if $W_{n+1}=W_n^{\min}$ for every $n\geq n_0$.
\end{prop}

\begin{proof}
	Let $U_n$ and $D_n$ denote the uppermost and lowermost rectangles of the entire family $\mathcal Q_n$, ordered in $R$. Thus $U_n$ and $D_n$ are global extrema at level $n$, whereas $Q^{\max}$ and $Q^{\min}$ denote the extremal immediate children within a given rectangle $Q$. Since every rectangle has children,
	\[
	U_{n+1}=U_n^{\max},
	\qquad
	D_{n+1}=D_n^{\min}.
	\]
	
	Define
	\[
	\varepsilon_u:=\varepsilon(U_0),
	\qquad
	\varepsilon_d:=\varepsilon(D_0),
	\]
	the orientations of the uppermost and lowermost rectangles at level zero. By Lemma~\ref{lem:transport-horizontal-extremal}, these orientations persist along the corresponding extremal chains:
	\[
	\varepsilon(U_n)=\varepsilon_u,
	\qquad
	\varepsilon(D_n)=\varepsilon_d
	\qquad(n\geq0).
	\]
	
	The orientations $\varepsilon_u$ and $\varepsilon_d$ determine which extremal rectangles generate the next global extrema. The four possibilities are:
	\[
	\begin{array}{c|cc|cc}
		&\varepsilon_u&\varepsilon_d&\text{Uppermost}&\text{Lowermost}\\\hline
		(1)&+1&+1&U_n\leadsto U_{n+1}&D_n\leadsto D_{n+1}\\
		(2)&+1&-1&U_n\leadsto U_{n+1}&U_n\leadsto D_{n+1}\\
		(3)&-1&+1&D_n\leadsto U_{n+1}&D_n\leadsto D_{n+1}\\
		(4)&-1&-1&D_n\leadsto U_{n+1}&U_n\leadsto D_{n+1}
	\end{array}
	\]
	Thus, in Case~(1), each extremal chain comes from itself; in Case~(2), both come from the uppermost chain; in Case~(3), both come from the lowermost chain; and in Case~(4), the two chains are exchanged.
	
	To verify the table, start with $R\leadsto U_0$ and $R\leadsto D_0$. The transport lemma gives the first step directly, since $R^{\max}=U_0$ and $R^{\min}=D_0$. The same correspondence then persists by induction: the orientations remain constant along the extremal chains, and the transport lemma sends extremal children to the corresponding extremal children of their source rectangles.
	
Recall that the word of a refinement rectangle is defined by placing its present symbol before the word of its generator. Thus, if $Q\in\mathcal Q_m$, with $m\geq1$, has word
\[
(\theta_-(0),\ldots,\theta_-(m)),
\]
then $P_Q\in\mathcal Q_{m-1}$ has word
\[
(\theta_-(1),\ldots,\theta_-(m)).
\]
This is the precise sense in which passing to the generator removes the first symbol.

First assume that $n_0=0$ and $W_{n+1}=W_n^{\max}$ for every $n$. The orientations $\varepsilon(W_n)$ are all equal to $\varepsilon(W_0)$. Applying Lemma~\ref{lem:transport-horizontal-extremal} successively gives
\[
\begin{aligned}
	U_n&\leadsto W_{n+1} &&\text{if }\varepsilon(W_0)=+1,\\
	D_n&\leadsto W_{n+1} &&\text{if }\varepsilon(W_0)=-1.
\end{aligned}
\]
Since $W_{n+1}$ has word $(\theta_-(0),\ldots,\theta_-(n+1))$, its generator has word $(\theta_-(1),\ldots,\theta_-(n+1))$. Consequently, the tail
\[
(\theta_-(1),\theta_-(2),\ldots)
\]
is the itinerary of the chain $(U_n)$ or $(D_n)$, according to the sign of $\varepsilon(W_0)$.

The table determines these two itineraries. Indeed, successive passages to the generator successively remove their first symbols. Also, since $U_n\subset U_0$ and $D_n\subset D_0$, the present symbol of each rectangle is the symbol labelling $U_0$ or $D_0$, respectively. In Case~(1), each passage stays in the same extremal chain, so the tail is constant. In Case~(2), after one passage all generators belong to the uppermost chain, so $\theta_-(n)$ is the symbol of $U_0$ for every $n\geq2$. In Case~(3), the same holds with $D_0$. In Case~(4), the passages alternate between the two chains, so their symbols alternate. In every case,
\[
\theta_-(n+2)=\theta_-(n)
\qquad(n\geq2).
\]
The case $W_{n+1}=W_n^{\min}$ is identical, with the initial extremal choice interchanged.

Now suppose that $n_0>0$. Trace the chain $(W_n)$ back through its generators. By the transport lemma, passing to the generators of a chain that is persistently uppermost or lowermost from level $m>0$ gives a chain that is persistently uppermost or lowermost from level $m-1$. The extremal choice may be reversed, but it remains constant because the orientations along the original extremal tail are constant.

Each such passage removes the first symbol of the itinerary. After $n_0$ passages, we therefore obtain a chain that is persistently extremal from level zero, with itinerary
\[
(\theta_-(n_0),\theta_-(n_0+1),\theta_-(n_0+2),\ldots).
\]
By the case already proved, this tail is $2$-periodic from its index $2$ onward. Hence the original itinerary has the form
\[
\theta_-=
(\theta_-(0),\ldots,\theta_-(n_0+1),a,b,a,b,\ldots),
\]
for some symbols $a,b$, possibly equal. Thus $\theta_-(n+2)=\theta_-(n)$ for every $n\geq n_0+2$.
\end{proof}

The contrapositive mechanism is the one relevant for chaotic seas: an itinerary which is not eventually $2$-periodic cannot remain trapped in an extremal position. Its defining rectangles therefore have siblings above and below at arbitrarily deep levels, which will give accumulation on both distinguished boundaries.

\begin{prop}
	\label{prop:non-eventually-periodic-boundary-chaotic-sea}
	Let $C$ be either the upper or lower horizontal boundary continuum of some $X_{\omega_-}^{\gamma}$. If $\theta_-$ is a past itinerary which is not eventually $2$-periodic, then
	\[
	\partial_h^+X_{\theta_-}^{\alpha},
	\ \partial_h^-X_{\theta_-}^{\alpha}
	\subset
	\Cl\bigl(W^u(C)\bigr)
	\]
	for every $\alpha\in I_{\theta_-}$. Since $C$ is arbitrary among the horizontal boundary continua used in the definition of the unstable chaotic sea, it follows that
	\[
	\partial_h^\pm X_{\theta_-}^{\alpha}\subset\mathcal S^u(R)
	\qquad\text{for every }\alpha\in I_{\theta_-}.
	\]
	
	The analogous statements hold for the stable chaotic sea, replacing horizontal boundary continua and global unstable sets by vertical boundary continua and global stable sets.
\end{prop}

We emphasize that the converse is not asserted: an eventually $2$-periodic itinerary may also determine continua whose horizontal or vertical boundaries are contained in the corresponding chaotic sea. The hypothesis ensures that the defining chain has refinements on both sides at arbitrarily deep levels.

\begin{proof}
	We prove the unstable statement. Fix $X=X_{\theta_-}^{\alpha}$, an arbitrary horizontal boundary continuum $C$, and a defining chain
	\[
	W_n\in\mathcal Q_n(\theta_-),
	\qquad W_{n+1}\subset W_n,
	\qquad X=\bigcap_{n\geq0}W_n.
	\]
	The construction of $W^u(C)$ provides, for every $n\geq0$, a horizontal boundary continuum $C_{n+1}$ such that
	\[
	f^{n+1}(C_{n+1})\subset W^u(C).
	\]
	By Lemma~\ref{lem:iterated-refinement-crossing}(1), $W^u(C)$ therefore contains a horizontal continuum in every rectangle of $\mathcal Q_n$.
	
	We show that $\partial_h^+X\subset\Cl(W^u(C))$. First let $z\in\partial_h^+X$ be accessible from above, and choose an arc $\gamma$ from $R_u$ to $z$ whose interior lies in $\Interior(R)$ above $X$. Fix a neighborhood $U$ of $z$ and a final subarc of $\gamma$ contained in $U$. The remaining initial portion of $\gamma$ is compact and disjoint from $X$, so all sufficiently deep rectangles $W_n$ avoid it.
	
	Since $\theta_-$ is not eventually $2$-periodic, Proposition~\ref{prop:eventually-two-periodic} gives arbitrarily large $n$ for which $W_{n+1}\neq W_n^{\max}$. Choose such an $n$ after the preceding avoidance holds, and a child $Q\subset W_n$ above $W_{n+1}$. The arc $\gamma$ starts above $Q$ and ends at $z\in W_{n+1}$, below $Q$ or on its lower side. It therefore contains a vertical subarc in $Q$. Since $Q\subset W_n$, this subarc lies in $U$. It meets the horizontal continuum of $Q$ contained in $W^u(C)$, proving that $U\cap W^u(C)\neq\emptyset$.
	
	Points accessible from above are dense in $\partial_h^+X$. Indeed, in a rectangular chart, choose a point of the upper complementary region close to a prescribed point of $\partial_h^+X$, and join it by a segment to a nearest point of $X$. The interior of this segment stays in the upper complementary region, and its endpoint is an accessible point arbitrarily close to the prescribed point. This applies to the full boundary, including portions attached through the lateral sides of $R$. Closedness of $\Cl(W^u(C))$ therefore gives
	\[
	\partial_h^+X\subset\Cl(W^u(C)).
	\]
	
	Using children below $W_{n+1}$ and access arcs from below gives the same conclusion for $\partial_h^-X$.
	
	\begin{figure}[h!]
		\noindent\hspace*{3.5cm}
		\includegraphics[width=300pt]{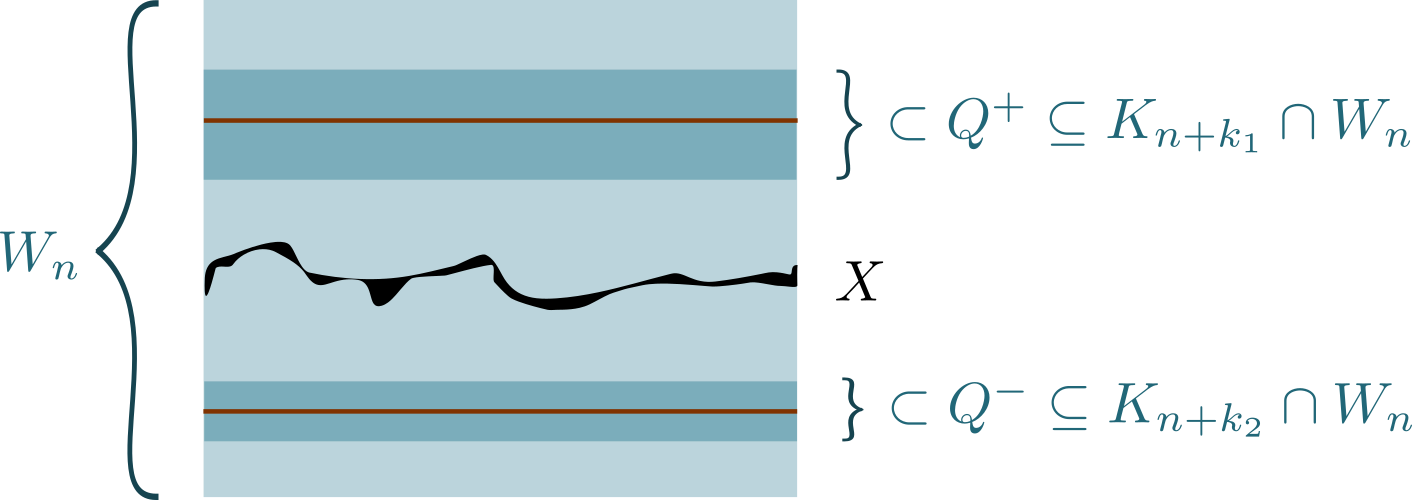}
		\caption{\centering The set $W^u(C)$, represented in red, crosses refinement rectangles above and below $X$.}
	\end{figure}
	
	Since $C$ was arbitrary, the definition of the unstable chaotic sea gives $\partial_h^{\pm}X\subset\mathcal S^u(R)$. The stable statement follows by reversing time and exchanging the two directions.
\end{proof}

\subsubsection{Topological and rotational properties}

We now establish the topological ingredients needed to complete the proof of Theorem~\ref{thm:properties-chaotic-sea}. The first one is a general criterion for essentiality.

\begin{lemma}
	\label{lem:essential-set-unbounded-lift}
	Let $R\subset\mathbb A$ be a compact inessential set and let $\cX\subset\mathbb A$ be a closed connected set. Let $\widetilde{\cX}$ be a lift of $\cX$ to the universal cover and assume that $\widetilde{\cX}$ meets infinitely many distinct lifts of $R$. Then $\cX$ is essential.
\end{lemma}

\begin{proof}
	Fix a lift $\widetilde R$ of $R$ and choose points
	\[
	\widetilde x_i\in\widetilde{\cX}\cap T_{m_i}(\widetilde R)
	\]
	with different integers $m_i$. By compactness of $R$ and closedness of $\cX$, after passing to a subsequence their projections converge to a point $x\in R\cap\cX$.
	
	Suppose that $\cX$ is inessential, and choose an open disk $U$ containing it. Also choose an open disk $O$ containing $R$, and a small disk $B$ about $x$ contained in $U\cap O$. Fix the lift $\widetilde O$ containing $\widetilde R$, and let $\widetilde B\subset\widetilde O$ be the corresponding lift of $B$. For all sufficiently large $i$,
	\[
	\widetilde x_i\in T_{m_i}(\widetilde B).
	\]
	But $\widetilde{\cX}$ is connected and contained in a single lift of $U$, which contains only one lift of $B$. This contradicts the fact that the integers $m_i$ are all different.
\end{proof}

\medskip

We now turn to the global unstable sets arising from the horizontal boundary continua of the horseshoe. The next lemma shows that these sets already exhibit the unbounded homotopical behavior that will later imply the essentiality of the unstable chaotic sea.

\begin{lemma}
	\label{lemma:unstable-boundary-infinite-homotopical-length}
	Let $\theta_-$ be a past itinerary, let $\alpha\in I_{\theta_-}$, and let
	\[
	C_0=\partial_h^+X_{\theta_-}^\alpha
	\qquad\text{or}\qquad
	C_0=\partial_h^-X_{\theta_-}^\alpha.
	\]
	Then a lift of $W^u(C_0)$ intersects infinitely many distinct translates of $\widetilde R$.
\end{lemma}

\begin{proof}
	Let $C_n$ be the sequence of horizontal boundary continua defining $W^u(C_0)$, so that
	\[
	W^u(C_0)=\bigcup_{n\geq0}f^n(C_n),
	\qquad
	C_0\subset f(C_1)\subset f^2(C_2)\subset\cdots.
	\]
	Fix a lift $\widetilde C_0$ of $C_0$ and choose lifts $\widetilde C_n$ coherently so that the continua $F^n(\widetilde C_n)$ form an increasing family containing $\widetilde C_0$. Their union is therefore contained in a fixed lift of $W^u(C_0)$.
	
	For every $n$, the continuum $C_n$ is horizontal and hence intersects every vertical continuum in $R$. Fix vertical boundary continua $D_1$ and $D_k$ associated with the constant future itineraries $1^{\infty}$ and $k^{\infty}$, respectively, and choose
	\[
	x_n\in C_n\cap D_1,
	\qquad
	y_n\in C_n\cap D_k.
	\]
	Let $\widetilde x_n,\widetilde y_n\in\widetilde C_n$ be the lifts of $x_n$ and $y_n$, respectively. Since $C_n\subset R$, there exists a unique $q_n\in\Z$ such that
	\[
	\widetilde C_n\subset\widetilde R+q_n.
	\]
	Since $F$ is the normalized lift,
	\[
	F^n(\widetilde x_n)\in \widetilde R+(q_n+n),
	\qquad
	F^n(\widetilde y_n)\in \widetilde R+(q_n+kn).
	\]
	Both points belong to $F^n(\widetilde C_n)$ and hence to the fixed lift of $W^u(C_0)$ considered above.
	
	The indices of these two translates differ by
	\[
	(k-1)n,
	\]
	which tends to infinity. Therefore the fixed lift of $W^u(C_0)$ intersects translates of $\widetilde R$ with arbitrarily large differences of indices, and hence it intersects infinitely many distinct translates of $\widetilde R$.
\end{proof}

\medskip

Recall that, for $f\in\Homeo_0(\A)$ admitting a rotational horseshoe in a rectangle $R$, we always consider the normalized lift $F$ of $f$, unless otherwise specified. We are now ready to prove Theorem~\ref{thm:properties-chaotic-sea}.

\begin{proof}[\textbf{Proof of Theorem \ref{thm:properties-chaotic-sea}}]
	Fix $\theta_-$ not eventually $2$-periodic, $\alpha\in I_{\theta_-}$, and one of the two horizontal boundary continua
	\[
	C=\partial_h^+X^\alpha_{\theta_-}
	\qquad\text{or}\qquad
	C=\partial_h^-X^\alpha_{\theta_-}.
	\]
	We first prove that
	\[
	\Cl\bigl(W^u(C)\bigr)=\mathcal S^u(R).
	\]
	The inclusion $\mathcal S^u(R)\subseteq\Cl(W^u(C))$ follows directly from the definition of the unstable chaotic sea. For the reverse inclusion, the same definition reduces the problem to showing that
	\[
	\Cl\bigl(W^u(C)\bigr)\subseteq\Cl\bigl(W^u(B)\bigr)
	\]
	for every horizontal boundary continuum $B$ appearing in that definition.
	
	Fix such a continuum $B$. Write $C=C_0$ and $B=B_0$, and let $C_0,C_1,\ldots$ and $B_0,B_1,\ldots$ be their associated sequences of horizontal boundary continua. Thus
	\[
	W^u(C)=\bigcup_{n\geq0}f^n(C_n).
	\]
	We show that each piece $f^n(C_n)$ is contained in $\Cl(W^u(B))$. Since every shifted itinerary $\sigma_-^n\theta_-$ is still not eventually $2$-periodic, Proposition~\ref{prop:non-eventually-periodic-boundary-chaotic-sea} gives
	\[
	C_n\subset\mathcal S^u(R)\subseteq\Cl\bigl(W^u(B_n)\bigr).
	\]
	Compatibility with the shift gives $W^u(B_n)=f^{-n}(W^u(B))$. Applying $f^n$ to the preceding inclusion therefore yields
	\[
	f^n(C_n)\subseteq
	f^n\left(\Cl\bigl(W^u(B_n)\bigr)\right)
	=
	\Cl\bigl(W^u(B)\bigr).
	\]
	Taking the union over $n$ and then its closure proves the required inclusion. Since $B$ was arbitrary, we conclude that
	\[
	\Cl\bigl(W^u(C)\bigr)=\mathcal S^u(R).
	\]
	
	By construction, $W^u(C)$ is an increasing union of continua, so its closure is connected. Hence $\mathcal S^u(R)$ is connected; its closedness follows directly from its definition.
	
	To prove invariance, use again compatibility with the shift:
	\[
	f^{-1}\bigl(W^u(C_0)\bigr)=W^u(C_1).
	\]
	The itinerary associated with $C_1$ is also not eventually $2$-periodic, so the equality just proved applies to both $C_0$ and $C_1$. Consequently,
	\[
	f^{-1}\bigl(\mathcal S^u(R)\bigr)
	=
	f^{-1}\left(\Cl\bigl(W^u(C_0)\bigr)\right)
	=
	\Cl\bigl(W^u(C_1)\bigr)
	=
	\mathcal S^u(R).
	\]
	
	We now prove essentiality. By Lemma~\ref{lemma:unstable-boundary-infinite-homotopical-length}, a lift of $W^u(C)$ intersects infinitely many distinct translates of $\widetilde R$. Since $\Cl(W^u(C))=\mathcal S^u(R)$, the component of $\pi^{-1}(\mathcal S^u(R))$ containing this lift also intersects infinitely many distinct translates of $\widetilde R$. As $R$ is compact and inessential, Lemma~\ref{lem:essential-set-unbounded-lift} implies that $\mathcal S^u(R)$ is essential.
	
	The corresponding topological properties for $\mathcal S^s(R)$ follow analogously, exchanging horizontal and vertical continua and forward and backward iterates.
	
	Finally, we prove the assertion concerning rotation numbers by realizing each $\rho\in\rho_K(F)$ at a point of $\mathcal S^u(R)\cap\mathcal S^s(R)$. We choose a future itinerary with average $\rho$ and a past itinerary, both not eventually $2$-periodic. The future itinerary determines the rotation, while the non-eventual periodicity places the corresponding boundary continua in the two chaotic seas.
	
	Fix $\rho\in\rho_K(F)$. By Proposition~\ref{prop:rotation-horseshoe}, there is a future itinerary with average $\rho$. We may choose it not eventually $2$-periodic: if necessary, modify its symbols along an infinite set of indices of zero asymptotic density to destroy eventual $2$-periodicity. Since the symbols belong to the finite set $\{1,\ldots,k\}$, these modifications preserve the average. Denote the resulting itinerary by $\omega_+$, so that
	\[
	\rho=\lim_{n\to\infty}\frac{1}{n}\sum_{j=1}^n\omega_+(j).
	\]
	Choose also a past itinerary $\omega_-$ which is not eventually $2$-periodic, and fix $\alpha\in I_{\omega_-}$ and $\beta\in J_{\omega_+}$. Let $C$ be either horizontal boundary continuum of $X^\alpha_{\omega_-}$ and $D$ either vertical boundary continuum of $Y^\beta_{\omega_+}$.
	
	Since every horizontal continuum of $R$ intersects every vertical continuum of $R$, there exists $x\in C\cap D$. Proposition~\ref{prop:non-eventually-periodic-boundary-chaotic-sea} gives
	\[
	C\subset\mathcal S^u(R),
	\qquad
	D\subset\mathcal S^s(R),
	\]
	and therefore
	\[
	x\in\mathcal S^u(R)\cap\mathcal S^s(R).
	\]
	The future itinerary of $x$ is $\omega_+$, so its rotation number is $\rho$. Since $\rho\in\rho_K(F)$ was arbitrary, this proves
	\[
	\rho_K(F)\subseteq
	\rho_{\mathcal S^u(R)}(F)\cap
	\rho_{\mathcal S^s(R)}(F).
	\]
\end{proof}

\subsection{Dynamical consequences}
\label{subsec:dynamical-consequences-chaotic-seas}

The characterization obtained in Theorem~\ref{thm:properties-chaotic-sea} allows us to turn the symbolic rotational information of the horseshoe into strong geometric consequences for sets meeting a chaotic sea. We first record the stretching mechanism produced by two distinct rotations.

Recall that a past itinerary $\theta_-$ with associated rotation
\[
\rho=\lim_{n\to\infty}\frac1n\sum_{j=1}^n\theta_-(j)
\]
determines the negative-time displacement of every point on its horizontal boundary continua. The same holds for every point of the corresponding global unstable sets: after finitely many backward iterates, such a point lies on a boundary continuum with a shifted itinerary. Thus, for any lift $\widetilde x$ of such a point,
\[
\lim_{n\to\infty}\frac{\pr_1(F^{-n}(\widetilde x)-\widetilde x)}{n}=-\rho.
\]

\begin{lemma}
	\label{lem:backward-stretching-different-past-rotations}
	Let $C_1,C_2$ be horizontal boundary continua with past itineraries $\theta_-^1,\theta_-^2$ and associated rotations $\rho_1<\rho_2$. If $U\subset\A$ is connected and open and
	\[
	U\cap W^u(C_i)\neq\emptyset
	\qquad(i=1,2),
	\]
	then, for every lift $\widetilde U$ of $U$,
	\[
	\liminf_{n\to\infty}\frac{\operatorname{diam}(\pr_1(F^{-n}(\widetilde U)))}{n}
	\geq\rho_2-\rho_1.
	\]
	In particular, its horizontal diameter tends to infinity.
\end{lemma}

\begin{proof}
	Choose $x_i\in U\cap W^u(C_i)$ and lifts $\widetilde x_i\in\widetilde U$. The negative-time displacement formula gives
	\[
	\frac{\pr_1(F^{-n}(\widetilde x_1))-
		\pr_1(F^{-n}(\widetilde x_2))}{n}
	\longrightarrow\rho_2-\rho_1.
	\]
	Both points lie in $F^{-n}(\widetilde U)$, proving the assertion.
\end{proof}

For invariant continua, the same argument gives both a topological and a rotational consequence.

\begin{prop}
	\label{prop:invariant-continuum-two-past-rotations}
	Let $\cX\subset\A$ be an $f$-invariant continuum. Suppose that $C_1,C_2$ are horizontal boundary continua with past itineraries $\theta_-^1,\theta_-^2$ and associated rotations $\rho_1<\rho_2$, and that
	\[
	\cX\cap C_i\neq\emptyset
	\qquad(i=1,2).
	\]
	Then $\cX$ is essential and
	\[
	[\rho_1,\rho_2]\subseteq\rho_{\cX}(F).
	\]
\end{prop}

\begin{proof}
	Choose $x_i\in\cX\cap C_i$. If $\cX$ were inessential, a lift $\widetilde{\cX}$ would be compact, and $F^{-n}(\widetilde{\cX})$ would be a translate of it for every $n$. Choose lifts $\widetilde x_i\in\widetilde{\cX}$. As in the preceding lemma, the horizontal distance between $F^{-n}(\widetilde x_1)$ and $F^{-n}(\widetilde x_2)$ tends to infinity, contradicting the fixed horizontal diameter of these translates. Thus $\cX$ is essential.
	
	For the rotational assertion, choose arbitrary lifts $\widetilde x_i$ of $x_i$ and regard the backward orbit segment ending at $x_i$ as a forward orbit segment starting at $f^{-n}(x_i)\in\cX$. Its average displacement is
	\[
	\frac{\pr_1(\widetilde x_i-F^{-n}(\widetilde x_i))}{n}
	\longrightarrow\rho_i.
	\]
	Thus $\rho_1,\rho_2\in\rho_{\cX}(F)$. Since the rotation set of an invariant continuum is an interval, the conclusion follows.
\end{proof}

As a direct consequence of Theorem~\ref{thm:properties-chaotic-sea} and Lemma~\ref{lem:backward-stretching-different-past-rotations}, every connected open set meeting the unstable chaotic sea is stretched arbitrarily far in the horizontal direction under backward iteration. Here and in what follows, the \emph{horizontal diameter} of a set $\widetilde U\subset\R^2$ is the diameter of $\pr_1(\widetilde U)\subset\R$. In particular, we say that $\widetilde U$ is \emph{horizontally unbounded} when $\pr_1(\widetilde U)$ is unbounded.

\begin{cor}
	\label{cor:disk-meeting-chaotic-sea-unbounded-diameter}
	Let $U\subset\A$ be a connected open set such that
	\[
	U\cap\mathcal S^u(R)\neq\emptyset.
	\]
	Then, for every lift $\widetilde U$ of $U$, the horizontal diameter of $F^{-n}(\widetilde U)$ tends to infinity as $n\to+\infty$. In particular, if $U$ is $f$-invariant, then every lift of $U$ is horizontally unbounded.
	
	The analogous statement holds for the stable chaotic sea, replacing backward iterates by forward iterates.
\end{cor}

\begin{proof}
	Choose horizontal boundary continua $C_1,C_2$ whose past itineraries are not eventually $2$-periodic and have distinct associated rotations $\rho_1<\rho_2$. By Theorem~\ref{thm:properties-chaotic-sea},
	\[
	\Cl(W^u(C_1))=\Cl(W^u(C_2))=\mathcal S^u(R).
	\]
	Since $U$ is open and meets the chaotic sea, it meets both global unstable sets. Lemma~\ref{lem:backward-stretching-different-past-rotations} gives the required divergence of horizontal diameters.
	
	If $U$ is invariant, each $F^{-n}(\widetilde U)$ is a translate of $\widetilde U$. Their horizontal diameters are therefore equal, so this common diameter must be infinite. The stable statement follows by reversing time.
\end{proof}

\medskip

From now on we will call any horizontal boundary continuum
\[
C=\partial_h^\pm X_{\theta_-}^{\alpha},
\]
with $\theta_-$ not eventually $2$-periodic, a \emph{horizontal generator} of the unstable chaotic sea. Analogously, the vertical boundary continua $\partial_v^\pm Y_{\theta_+}^{\beta}$ associated with future itineraries which are not eventually $2$-periodic will be called \emph{vertical generators} of the stable chaotic sea.

\begin{lemma}
	\label{lem:backward-iterates-open-set-vertical-crossing}
	Let $D\subset\A$ be a connected open set such that
	\[
	D\cap\mathcal S^u(R)\neq\emptyset.
	\]
	Then there exists $M\geq0$ such that, for every $k\geq M$, the set $f^{-k}(D)\cap R$ contains a vertical arc of $R$. In particular, every horizontal continuum of $R$ intersects $f^{-k}(D)$ for every $k\geq M$.
	
	Analogously, if $D\cap\mathcal S^s(R)\neq\emptyset$, then there exists $M\geq0$ such that, for every $k\geq M$, the set $f^k(D)\cap R$ contains a horizontal arc of $R$ and every vertical continuum of $R$ intersects $f^k(D)$ for every $k\geq M$.
\end{lemma}

\begin{proof}
	Fix a horizontal generator $C_0$. By Theorem~\ref{thm:properties-chaotic-sea},
	\[
	\Cl(W^u(C_0))=\mathcal S^u(R).
	\]
	Since $D$ is open and meets this closure, it meets some finite stage $f^{n_0}(C_{n_0})$ of $W^u(C_0)$. Choose $x\in C_{n_0}$ and an open neighborhood $V$ of $x$ such that $f^{n_0}(V)\subset D$.
	
	Let $X=X_{\theta_-}^{\alpha}$ have $C_{n_0}$ as one of its horizontal boundary continua, and choose a defining chain $W_n\in\mathcal Q_n(\theta_-)$. Its itinerary is not eventually $2$-periodic. Suppose that $C_{n_0}=\partial_h^+X$; the lower case is analogous. As in the proof of Proposition~\ref{prop:non-eventually-periodic-boundary-chaotic-sea}, choose $z\in C_{n_0}\cap V$ accessible from above and an access arc $\gamma$ from $R_u$ to $z$, with a final subarc contained in $V$.
	
	Take $n_1$ large enough that $W_{n_1}$ avoids the remaining initial portion of $\gamma$ and $W_{n_1+1}\neq W_{n_1}^{\max}$. Choose a child $Q\in\mathcal Q_{n_1+1}$ of $W_{n_1}$ above $W_{n_1+1}$. The access arc crosses $Q$ vertically inside $V$. After a small adjustment within $V$, if necessary, we obtain a vertical arc of $Q$ contained in $V$. By Lemma~\ref{lem:iterated-refinement-crossing}(2), it contains a subarc $\gamma''_{n_1}$ for which
	\[
	\lambda:=f^{-(n_1+2)}(\gamma''_{n_1})
	\]
	is a vertical arc of $R$. Since $\gamma''_{n_1}\subset V$,
	\[
	\lambda\subset f^{-(n_1+2)}(V)
	\subset f^{-(n_0+n_1+2)}(D).
	\]
	
	\begin{figure}[h!]
		\centering
		\includegraphics[width=390pt]{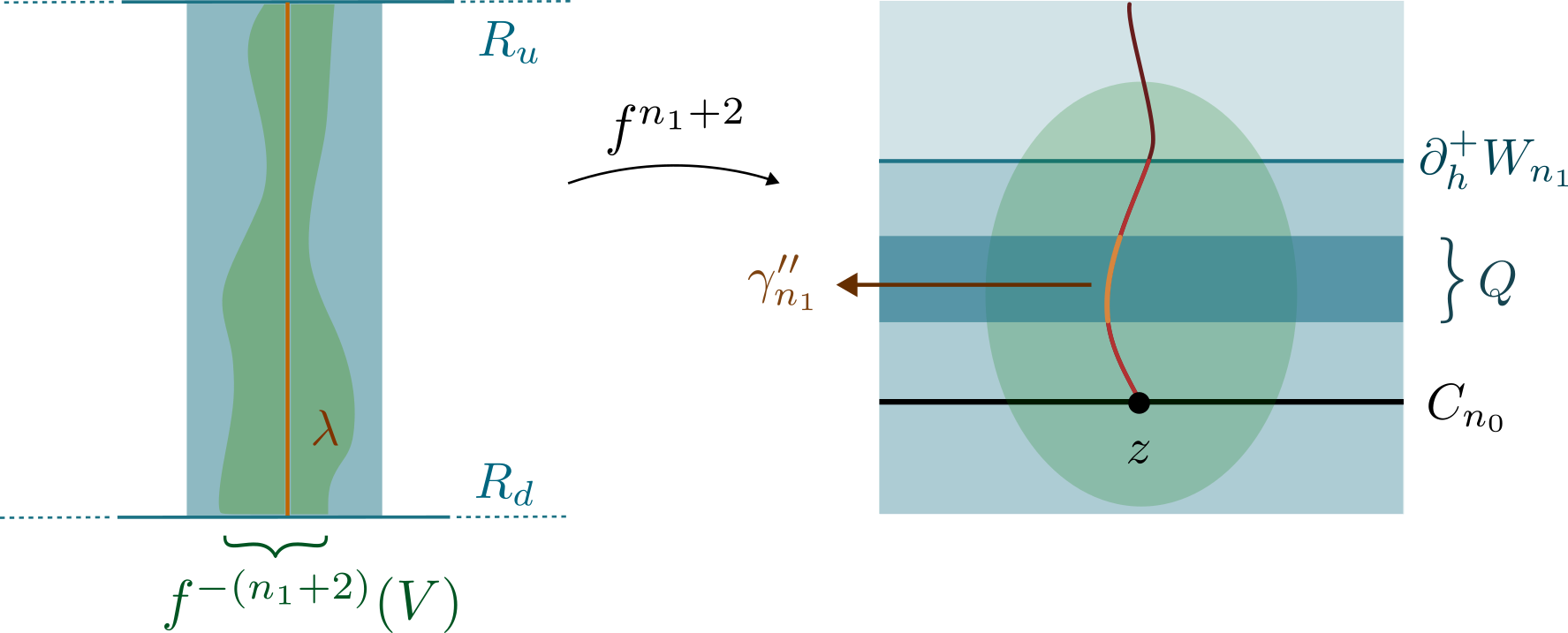}
		\caption{\small\centering On the left, the vertical arc $\lambda$ in $R$. On the right, a portion of $R$, with $V$ shown in green. The selected arc $\gamma''_{n_1}$ lies in $Q\cap V$ and pulls back to $\lambda$.}
	\end{figure}
	
	The crossing property at level zero also shows that the preimage of every vertical arc of $R$ contains a vertical arc of $R$. Applying it repeatedly to $\lambda$, for every $j\geq0$ we obtain a vertical arc
	\[
	\lambda_j\subset f^{-j}(\lambda)\cap R
	\subset f^{-(n_0+n_1+2+j)}(D).
	\]
	Taking $M=n_0+n_1+2$ proves the first assertion. Every horizontal continuum of $R$ meets each of these vertical arcs. The stable statement follows by reversing time and exchanging the directions.
\end{proof}




\begin{cor}
	\label{cor:backward-iterates-cross-all-refinements}
	Let $D\subset\A$ be connected and open, with $D\cap\mathcal S^u(R)\neq\emptyset$. There exists $M\geq0$ such that, for every $s\geq1$ and $k\geq M+s$, the set $f^{-k}(D)$ contains a vertical arc of each rectangle in $\mathcal P_s$.
	
	Analogously, if $D\cap\mathcal S^s(R)\neq\emptyset$, there exists $M\geq0$ such that, for every $s\geq0$ and $k\geq M+s$, the set $f^k(D)$ contains a horizontal arc of each rectangle in $\mathcal Q_s$.
\end{cor}

\begin{proof}
	For the unstable assertion, let $M$ be given by Lemma~\ref{lem:backward-iterates-open-set-vertical-crossing}. If $k\geq M+s$, choose a vertical arc
	\[
	\lambda\subset f^{-(k-s)}(D)\cap R.
	\]
	The vertical version of Lemma~\ref{lem:iterated-refinement-crossing}(1) shows that $f^{-s}(\lambda)$ contains a vertical continuum in every rectangle of $\mathcal P_s$. Since $f^{-s}(\lambda)$ is an arc, each such continuum is a subarc. These subarcs lie in $f^{-k}(D)$.
	
	For the stable assertion, let $M_0$ be the bound in the stable version of the preceding lemma and set $M=M_0+1$. If $k\geq M+s$, there is a horizontal arc in $f^{k-(s+1)}(D)\cap R$. Its image under $f^{s+1}$ contains a horizontal arc of every rectangle in $\mathcal Q_s$, by Lemma~\ref{lem:iterated-refinement-crossing}(1), and is contained in $f^k(D)$.
\end{proof}

\subsubsection{Consequences of the coincidence of the chaotic seas}

Throughout this subsubsection, assume that
\[
\mathcal S^u(R)=\mathcal S^s(R)=\mathcal S(R).
\]
The conclusions below use this equality and the crossing properties established above, without any non-wandering assumption. In the next section, we will prove that the two chaotic seas always coincide in the non-wandering setting.

A natural question is whether the dynamics on the chaotic sea is topologically transitive, or even topologically mixing. Although we do not address these questions for the restriction of the dynamics to the chaotic sea, the crossing properties established above imply a corresponding mixing property in the ambient annulus.

\begin{prop}
	\label{prop:chaotic-sea-external-mixing}
	Assume that $\mathcal S^u(R)=\mathcal S^s(R)=\mathcal S(R)$. Then $\mathcal S(R)$ is \emph{externally topologically mixing}: for every $x_1,x_2\in\mathcal S(R)$ and every pair of respective neighborhoods $U_1,U_2\subset\A$, there exists $N>0$ such that
	\[
	f^n(U_1)\cap U_2\neq\emptyset
	\]
	for every $n\geq N$.
\end{prop}

\begin{proof}
	Let $x_1,x_2\in\mathcal S(R)$ and let $U_1,U_2\subset\A$ be respective neighborhoods, which we may assume to be open and connected. Since $U_1\cap\mathcal S^s(R)\neq\emptyset$, the stable statement of Lemma~\ref{lem:backward-iterates-open-set-vertical-crossing} implies that there exists $M_1\geq0$ such that, for every $k\geq M_1$, the set $f^k(U_1)\cap R$ contains a horizontal arc of $R$. Fix $n_1\geq M_1$ and let
	\[
	\lambda\subset f^{n_1}(U_1)\cap R
	\]
	be such a horizontal arc.
	
	On the other hand, since $U_2\cap\mathcal S^u(R)\neq\emptyset$, the first statement of Lemma~\ref{lem:backward-iterates-open-set-vertical-crossing} gives $M_2\geq0$ such that every horizontal continuum of $R$ intersects $f^{-m}(U_2)$ for every $m\geq M_2$.
	
	Let $n\geq n_1+M_2$. Then $n-n_1\geq M_2$, and therefore
	\[
	\lambda\cap f^{-(n-n_1)}(U_2)\neq\emptyset.
	\]
	Since $\lambda\subset f^{n_1}(U_1)$, it follows that
	\[
	f^{n_1}(U_1)\cap f^{-(n-n_1)}(U_2)\neq\emptyset,
	\]
	and hence
	\[
	f^n(U_1)\cap U_2\neq\emptyset.
	\]
	Since this holds for every $n\geq n_1+M_2$, the set $\mathcal S(R)$ is externally topologically mixing.
\end{proof}

\medskip

We now relate the chaotic sea to the notion of dynamically essential points introduced by Koropecki and Tal~\cite{KoropeckiStrictly} in the torus setting. We use the analogous definition in the annulus. Recall that an open subset of $\A$ is inessential if every loop contained in it is homotopically trivial in $\A$.

For an open set $U\subset\A$, write
\[
\mathcal O_f(U):=\bigcup_{j\in\Z}f^j(U).
\]
A point $x\in\A$ is \emph{dynamically inessential} if it admits an open neighborhood $U$ such that $\mathcal O_f(U)$ is inessential. Otherwise, $x$ is \emph{dynamically essential}. Denote these sets by $\operatorname{Ine}(f)$ and $\operatorname{Ess}(f)$, respectively. They are $f$-invariant, $\operatorname{Ine}(f)$ is open, and $\operatorname{Ess}(f)=\A\setminus\operatorname{Ine}(f)$ is closed.

The crossing properties imply that every neighborhood of a point of the chaotic sea has an essential orbital saturation. In contrast, the disk complementary components consist entirely of dynamically inessential points.

\begin{prop}
	\label{prop:chaotic-sea-dynamically-essential}
	Assume that $\mathcal S^u(R)=\mathcal S^s(R)=\mathcal S(R)$. Then every point of $\mathcal S(R)$ is dynamically essential, and every disk complementary component of $\mathcal S(R)$ is contained in $\operatorname{Ine}(f)$. Consequently,
	\[
	\operatorname{Ess}(f)\cap\Fill(\mathcal S(R))=\mathcal S(R).
	\]
\end{prop}

\begin{proof}
	We first consider a point $x$ in a disk complementary component $D$ of $\mathcal S(R)$. Choose an open neighborhood $U\subset D$ of $x$. Invariance of $\mathcal S(R)$ implies that the sets $f^j(D)$, $j\in\Z$, are disk complementary components and are equal or disjoint. Hence
	\[
	\mathcal O_f(U)\subset\bigcup_{j\in\Z}f^j(D).
	\]
	Every loop in this union, being connected, is contained in a single such disk and is therefore contractible in $\A$. Consequently,
	\[
	D\subset\operatorname{Ine}(f).
	\]
	
	Now let $x\in\mathcal S(R)$ and let $U\subset\A$ be an open neighborhood of $x$, which we may assume to be connected. Since $U$ meets both chaotic seas, Lemma~\ref{lem:backward-iterates-open-set-vertical-crossing} gives $M_-,M_+\geq0$ such that $f^{-m}(U)\cap R$ contains a vertical arc for every $m\geq M_-$, while $f^n(U)\cap R$ contains a horizontal arc for every $n\geq M_+$. Fix such $m,n$ and choose a vertical arc $\lambda$ and a horizontal arc $C$ of $R$ satisfying
	\[
	\lambda\subset f^{-m}(U)\cap R,
	\qquad
	C\subset f^n(U)\cap R.
	\]
	
	Choose lifts $\widetilde\lambda,\widetilde C\subset\widetilde R$. We have that $F(\widetilde C)$ crosses $T_1(\widetilde R)$ and $T_2(\widetilde R)$ horizontally, through the corresponding lifts of $H_1$ and $H_2$. It therefore meets both $T_1(\widetilde\lambda)$ and $T_2(\widetilde\lambda)$. Choose intersection points $a$ and $b$, respectively. Since $a\in T_1(\widetilde\lambda)$, we have $T_1(a)\in T_2(\widetilde\lambda)$. Follow $F(\widetilde C)$ from $a$ to $b$, and then follow $T_2(\widetilde\lambda)$ from $b$ to $T_1(a)$. This path projects to a essential loop contained in
	\[
	f(C)\cup\lambda\subset\mathcal O_f(U).
	\]
	Thus $\mathcal O_f(U)$ is essential in $\A$. Since $U$ was arbitrary,
	\[
	\mathcal S(R)\subset\operatorname{Ess}(f).
	\]
	Finally, the identity of the statement follows from the definition of the fill and the first part of the proof.
\end{proof}

Once the invariant annular region $\cI\subset\Interior(\Fill(\mathcal S(R)))$ is constructed in the next section, this proposition gives
\[
\operatorname{Ess}(f)\cap\cI=\mathcal S(R)\cap\cI,
\qquad
\operatorname{Ine}(f)\cap\cI=\cI\setminus\mathcal S(R).
\]
Since $\cI$ is invariant and is an essential subannulus of $\A$, the same identities hold when essentiality is defined for $f|_{\cI}$, using neighborhoods and homotopy in $\cI$.

\medskip

In the finite-cover case of Subsection~\ref{subsec:horseshoe-finite-cover}, the rectangular constructions and the preceding proofs are given in the adapted intermediate annulus $\check\A$. Let $f_0$ denote the original homeomorphism, and suppose that the homeomorphism considered on $\check\A$ lifts $f_0^q$. The chaotic seas for $f_0^q$ downstairs are the projections of those upstairs. This agrees with taking the intersection of the closures of all projected global sets: every such closure contains the projected sea, and the closure of any projected generator equals it. Closedness follows because the covering is finite; connectedness, invariance and essentiality also descend. Rectangular crossing statements are understood in $\check R$ before projection, and rotations are converted as in that subsection.

Writing $p:\check\A\to\A$ for the covering, we define the seas for $f_0$ by
\[
\mathcal S_{f_0}^{u,s}(R)
=\bigcup_{j=0}^{q-1} f_0^j\bigl(p(\check{\mathcal S}^{u,s}(\check R))\bigr).
\]
These sets are closed, essential and $f_0$-invariant. They are connected as well: their finitely many connected components are essential and are permuted cyclically by $f_0$, so preservation of their vertical order forces there to be only one. In the non-wandering setting, Proposition~\ref{prop:chaotic-sea-descent} shows that the projected sea is already $f_0$-invariant, and transfers regularity, external mixing and the characterization by dynamical essentiality. Thus the finite union introduces no change to the sea in that setting.


\section{The Non-Wandering Setting}
\label{ch:chaotic-seas-nonwandering}

In the previous section, the stable and unstable chaotic seas were constructed without any recurrence assumption. In general, these two sets need not coincide. In this section, we show that the non-wandering hypothesis forces a much stronger structure. We first prove that the stable and unstable chaotic seas coincide and that their common value determines a Birkhoff instability region (Theorem~\ref{thm:chaotic-seas-main-A-section}). We then study the dynamical behavior of the disk complementary components of the chaotic sea, which we call islands, and establish rational realization. We temporarily drop the non-wandering hypothesis to construct Mather instability regions (Theorem~\ref{thm:mather-region-nonwandering}), and then return to it for realization in the chaotic sea (Theorem~\ref{prop:realization-chaotic-sea}) and connecting orbits (Theorem~\ref{thm:connecting-invariant-extensions}).

Except in the subsection on Mather instability regions, we assume that
\[
f\in\Homeo_{0,\mathrm{nw}}(\A)
\]
admits a rotational horseshoe of period $1$ supported on a rectangle $R\subset\A$. As before, $F$ denotes the normalized lift of $f$. For a horseshoe of higher period, we first apply the arguments to the iterate corresponding to its period. In the finite-cover case, the rectangular constructions are performed in the adapted intermediate annulus of Subsection~\ref{subsec:horseshoe-finite-cover}. The passage back to the original map and annulus is justified by Proposition~\ref{prop:chaotic-sea-descent}.

\subsection{Coincidence of the stable and unstable chaotic seas}

Since both $\mathcal S^u(R)$ and $\mathcal S^s(R)$ are closed, connected, and essential, their complementary components are open topological disks or essential open subannuli. Every disk component is periodic: its iterates are equal or disjoint, and an infinite orbit of components would contradict the non-wandering hypothesis. Each annular component is invariant. We treat both cases with the same argument. For an annular component, we add the corresponding end of $\A$, obtaining an open disk on which the added end is a fixed point.

We will use the following topological lemma.

\begin{lemma}
	\label{lemmaKuratowski}
	Let $D\subset S^2$ be an open disk and let $K\subset\overline D$ be a continuum. If $K\cap\partial D$ is not connected, then $D\setminus K$ is not connected.
\end{lemma}

\begin{proof}
	We use the following consequence of Kuratowski's separation theorem: if two continua in $S^2$ have disconnected intersection, then the complement of their union is disconnected; see \cite[Section~61.I, Corollary~6'']{kuratowski1966topology2}. Since $S^2\setminus D$ is a continuum and $K\cap(S^2\setminus D)=K\cap\partial D$ is not connected, the complement
	\[
	S^2\setminus\bigl(K\cup(S^2\setminus D)\bigr)=D\setminus K
	\]
	is not connected.
\end{proof}

\begin{thm}
	\label{thm:stable-unstable-chaotic-seas-coincide}
	\label{prop:chaotic-sea-does-not-enter-disk}
	\label{prop:stable-unstable-annular-regions-coincide}
	No complementary component of either chaotic sea intersects the other. Consequently, the two chaotic seas, and hence all their complementary components, coincide:
	\[
	\mathcal S^u(R)=\mathcal S^s(R).
	\]
\end{thm}

\begin{proof}
	Let $D$ be a disk component of $\A\setminus\mathcal S^s(R)$, and suppose, by contradiction, that
	\[
	D\cap\mathcal S^u(R)\neq\emptyset.
	\]
	Let $N\geq1$ be the period of $D$. The restriction $f^N|_D$ is non-wandering, so Brouwer's plane translation theorem gives a fixed point $p\in D$.
	
	Choose a sufficiently deep vertical refinement rectangle $V$ with vertical generators $Y_l,Y_r\subset\mathcal S^s(R)$ on opposite sides of it, separating $V$ from $R_l$ and $R_r$, respectively. By Corollary~\ref{cor:backward-iterates-cross-all-refinements}, for every sufficiently large $k$, the set $f^{-k}(D)$ contains a vertical arc crossing $V$. Choosing $k$ to be a multiple of $N$, we obtain a vertical arc
	\[
	\lambda\subset D\cap V
	\]
	joining $R_u$ to $R_d$, whose interior lies in $\Interior(R)$.
	
	Choose a horizontal generator $X=\partial_h^+X_{\theta_-}^{\alpha}$ with a past itinerary which is not eventually periodic. Let $W_j$ be defining refinement rectangles for $X_{\theta_-}^{\alpha}$. Their upper sides approximate $X$. Each of these horizontal arcs meets $Y_l$ and $Y_r$, which are disjoint from $D$. Since $\lambda\subset D$, the points of the arc outside $D$ lie on one side or the other of $\lambda$. Along a subarc from $Y_l$ to $Y_r$, take the first such point on the right and the last such point on the left preceding it. The arc between them has interior in $D$ and endpoints in $\partial D$ on opposite sides of $\lambda$.
	
	\begin{figure}[h!]
		\centering
		\includegraphics[width=350pt]{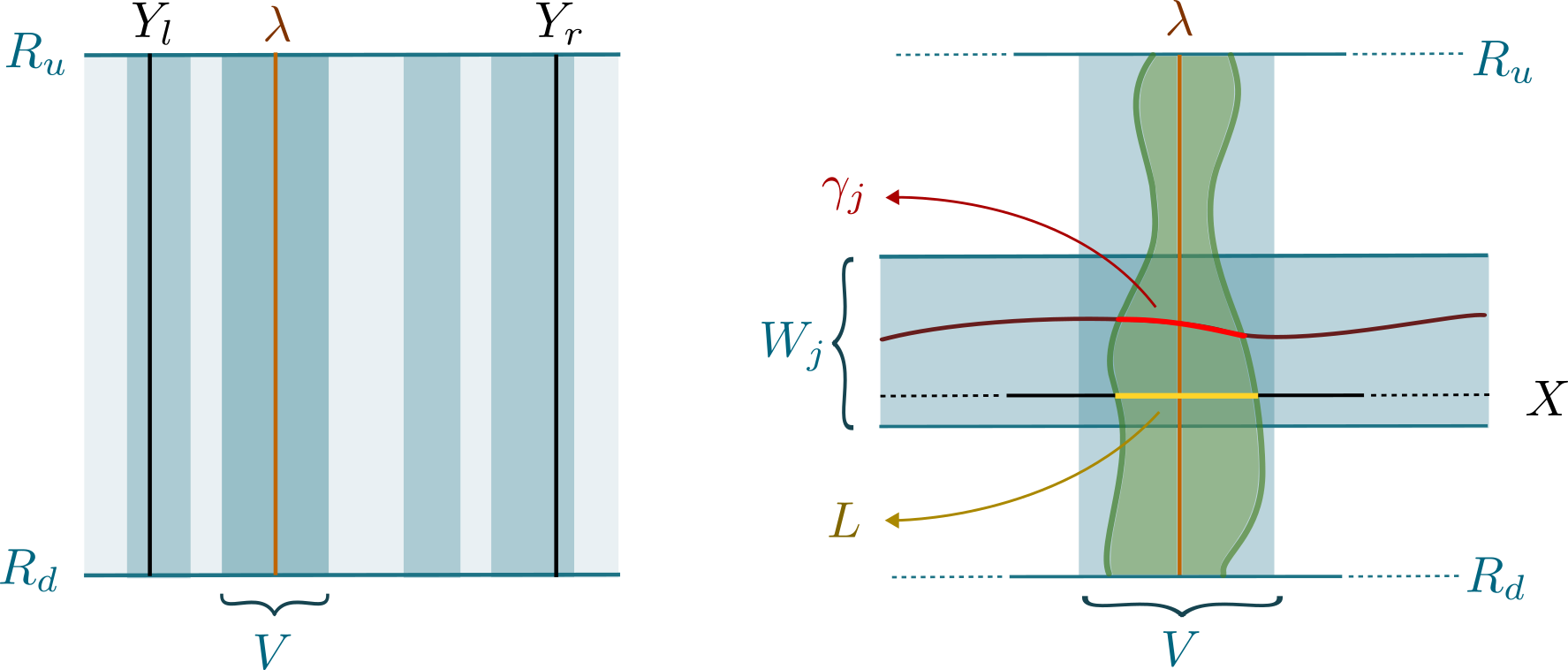}
		\caption{\small \centering On the left, the vertical arc $\lambda\subset D$ lies in a non-extremal refinement rectangle. On the right, $V\cap D$ is shown in green, and the arcs $\gamma_j$ approximate the compact set $L$.}
	\end{figure}
	
	Denote the resulting compact subarcs by $\gamma_j$. Passing to a Hausdorff-convergent subsequence gives a continuum
	\[
	K\subset X\cap\overline D
	\]
	meeting $\partial D$ on both sides of $\lambda$. Since $K\subset R$ and $\lambda$ is disjoint from $\partial D$, the set $K\cap\partial D$ is disconnected. Lemma~\ref{lemmaKuratowski} therefore implies that $D\setminus K$ is disconnected.
	
	The point $p$ does not belong to $X$, since its past itinerary is periodic. Choose $q\in D\setminus K$ in a component different from the one containing $p$. We now use Newman's separation theorem: a closed subset of the plane separating two points has a connected component separating them~\cite[Theorem~14.3]{Newman1992}. Applying it in $D\simeq\R^2$ to the relatively closed set $K\cap D$, we obtain a connected set $L\subset K\cap D$, closed in $D$, which separates $p$ from $q$.
	
	Let $B$ be the component of $D\setminus L$ containing $q$. Then $p\notin\Cl_D(B)$ and $\partial_D B\subset L$. Moreover, $D\setminus B$ is connected: it is the union of the connected set $L$ and the other components of $D\setminus L$, each of whose closure meets $L$.
	
	For every $k\geq1$,
	\[
	L\cap f^{-kN}(L)=\emptyset.
	\]
	Indeed, a point in this intersection would have both past itineraries $\theta_-$ and $\sigma_-^{kN}\theta_-$, contrary to the choice of $\theta_-$. Here we only use the coding of points on the boundary generators and its behavior under backward iteration.
	
	Non-wandering gives $k\geq1$ such that $B\cap f^{-kN}(B)\neq\emptyset$. Set $g=f^{-kN}$. The connected set $g(L)$ is disjoint from $L$, so it is either contained in $B$ or disjoint from $B$. In the latter case, $B$ lies in a component of $D\setminus g(L)$ and meets $g(B)$, hence $B\subset g(B)$. In the former case, the connected set $D\setminus B$ avoids $g(L)$ and contains the fixed point $p$; it therefore lies in the component of $D\setminus g(L)$ containing $p$, and $g(B)\subset B$.
	
	These inclusions are strict, since the nonempty relative boundaries of $B$ and $g(B)$ are disjoint. The relative closure of the smaller region is contained in the larger one. Thus the nonempty open region between them has pairwise disjoint iterates under $g$ or $g^{-1}$, contradicting non-wandering. This proves that $D\cap\mathcal S^u(R)=\emptyset$.
	
	If the complementary component is annular, compactify the corresponding end to obtain an invariant open disk $D$ and take the added end as $p$, with $N=1$. The extended map is non-wandering, and the preceding argument applies unchanged: all the arcs and continua used in $R$ remain in the original annulus. Hence no annular complementary component of $\mathcal S^s(R)$ meets $\mathcal S^u(R)$ either.
	
	We have proved $\mathcal S^u(R)\subset\mathcal S^s(R)$. Reversing time gives the opposite inclusion and completes the proof.
\end{proof}

In the non-wandering setting, we write
\[
\mathcal S(R):=\mathcal S^u(R)=\mathcal S^s(R)
\]
and call it simply the \emph{chaotic sea} associated with the rotational horseshoe. Its disk complementary components will be called \emph{islands}. The results on external mixing and dynamically essential points proved in the preceding section now apply to $\mathcal S(R)$.

\subsection{The instability region determined by the chaotic sea}

We now associate an instability region with the chaotic sea generated by a rotational horseshoe. It will be obtained by filling the complementary disk components of $\mathcal S(R)$ and considering the annular part of the interior of the resulting set.

\begin{lemma}
	\label{lem:chaotic-sea-not-circloid}
	The chaotic sea $\mathcal S(R)$ is not a circloid.
\end{lemma}

\begin{proof}
	By Theorem~\ref{thm:properties-chaotic-sea}, the rotation set of $\mathcal S(R)$ is nontrivial. On the other hand, Proposition~\ref{prop:invariant-circloid-singleton-rotation} gives a singleton rotation set for every invariant circloid in the non-wandering setting.
\end{proof}

The following observation describes how an invariant circloid can be positioned with respect to the continua generating the chaotic sea. We state it also for circloids invariant under an iterate, as this will be useful when studying periodic islands.

\begin{lemma}
	\label{lem:circloid-does-not-separate-generating-continua}
	Let $\cE$ be a circloid invariant under a positive iterate of $f$. Then either
	\[
	\mathcal S(R)\subset\Cl\bigl(\cU^+(\cE)\bigr),
	\qquad\text{or}\qquad
	\mathcal S(R)\subset\Cl\bigl(\cU^-(\cE)\bigr).
	\]
\end{lemma}

\begin{proof}
	Suppose that $f^q(\cE)=\cE$. By Proposition~\ref{prop:invariant-circloid-singleton-rotation}, write $\rho_{\cE}(F^q)=\{q\rho_{\cE}\}$. Choose a past itinerary $\theta_-$ which is not eventually $2$-periodic and whose rotation $\rho$ is different from $\rho_{\cE}$, and let $C=\partial_h^\pm X_{\theta_-}^{\alpha}$ be a corresponding horizontal generator.
	
	We claim that $W^u(C)\cap\cE=\emptyset$. Otherwise, the backward displacement estimates at times $qn$ for a point in this intersection give $q\rho\in\rho_{\cE}(F^q)$, arguing as in Proposition~\ref{prop:invariant-continuum-two-past-rotations}. This contradicts $\rho\neq\rho_{\cE}$. Since $W^u(C)$ is connected, it lies in one component of $\A\setminus\cE$. Its closure is $\mathcal S(R)$ by Theorem~\ref{thm:properties-chaotic-sea}, proving the assertion.
\end{proof}

\begin{prop}
	\label{prop:unique-annular-component-filled-chaotic-sea}
	The set $\Interior\bigl(\Fill(\mathcal S(R))\bigr)$ has a unique annular connected component. This component is invariant and regular. Its finite ends are determined by disjoint invariant circloids, and the chaotic sea is contained in its closure.
\end{prop}

\begin{proof}
	We first produce an essential curve in $\Interior(\Fill(\mathcal S(R)))$. Choose three ordered disjoint horizontal generators and three ordered disjoint vertical generators in $R$, and let $z$ be an intersection of the two middle generators. The four outer generators bound a component $P$ of their complement containing $z$, with
	\[
	P\subset\Interior(R),
	\qquad
	\partial P\subset\mathcal S(R).
	\]
	Indeed, the horizontal and vertical crossings prevent this component from reaching any side of $R$. Every complementary component of the sea meeting $P$ is contained in $P$ and is therefore a disk. Consequently $P\subset\Interior(\Fill(\mathcal S(R)))$.
	
	Let $I_0$ be the component of this interior containing $P$. Since $z\in\mathcal S(R)$, the ambient-annulus statement of Proposition~\ref{prop:chaotic-sea-dynamically-essential} implies that $\mathcal O_f(P)$ contains an essential loop. The map $f$ permutes the components of $\Interior(\Fill(\mathcal S(R)))$, so this connected loop lies in one iterate of $I_0$. Thus $I_0$ is essential and contains an essential simple closed curve $\gamma$. Non-wandering makes $I_0$ periodic; its finite orbit consists of disjoint ordered essential components, and order preservation makes $I_0$ invariant.
	
	By the definition of the fill, its complement has at most two components, an upper and a lower annular component $A^+$ and $A^-$, whenever these exist. If $A^+$ exists, choose an essential simple closed curve in $A^+$. The sea lies below this curve, while $A^+$ lies above $\gamma$. Hence $\partial A^+$ is compact. The lower case is analogous.
	
	For each existing $A^\pm$, the annular continuum $\Fill(\partial A^\pm)$ contains a unique circloid $\cE^\pm$. To recall the topological reason, consider the lower and upper extremal circloids of $\Fill(\partial A^+)$. Their boundaries lie in $\partial A^+$. If they were distinct, the boundary of the lower one would have a point strictly below the upper one, and hence a neighborhood disjoint from $A^+$, a contradiction. The same argument applies to $A^-$. Uniqueness implies invariance, and
	\[
	\partial\cE^\pm\subset\partial A^\pm\subset\partial\Fill(\mathcal S(R)).
	\]
	
	The circloid $\cE^+$ lies above $\gamma$, and $\cE^-$ lies below it; in particular, they are disjoint when both exist. Since $z\in I_0\cap\mathcal S(R)$, Lemma~\ref{lem:circloid-does-not-separate-generating-continua} gives
	\[
	\mathcal S(R)\subset\Cl\bigl(\cU^-(\cE^+)\bigr),
	\qquad
	\mathcal S(R)\subset\Cl\bigl(\cU^+(\cE^-)\bigr),
	\]
	whenever the corresponding circloid exists. Thus $A^+=\cU^+(\cE^+)$ and $A^-=\cU^-(\cE^-)$.
	
	Consider the open annular region between these circloids, using the corresponding end of $\A$ when an annular complementary component is absent. This region is contained in $\Interior(\Fill(\mathcal S(R)))$ and contains $I_0$. Its boundary lies in $\partial\Fill(\mathcal S(R))$, so it is exactly $I_0$. Any other component of this interior lies in the interior of one of the circloids and is therefore inessential. This proves uniqueness and regularity. The two displayed inclusions also show that $\mathcal S(R)\subset\Cl(I_0)$.
\end{proof}

The unique annular connected component of $\Interior(\Fill(\mathcal S(R)))$ will be denoted by $\mathcal I(R)$ and called the \emph{instability region associated with the chaotic sea}. Every neighborhood of either end inside $\mathcal I(R)$ meets $\mathcal S(R)$: otherwise, an essential annular neighborhood would lie in a complementary component of the sea, contrary to its inclusion in the fill.

\begin{thm}
	\label{prop:chaotic-sea-instability-region-birkhoff}
	The instability region $\mathcal I(R)$ is a regular Birkhoff instability region.
\end{thm}

\begin{proof}
	We already know that $\cI(R)$ is a regular invariant annulus. Choose two distinct rational numbers $\rho_1<\rho_2$ in $(1,k)$, different from the rotation numbers of its boundary circloids, and with reduced denominators greater than $2$. For each $i$, choose a periodic bilateral word $\theta^i$ with average $\rho_i$. Its least period exceeds $2$, so neither one-sided itinerary is eventually $2$-periodic. An intersection of a horizontal boundary continuum with past $\theta^i_-$ and a vertical boundary continuum with future $\theta^i_+$ gives a point
	\[
	z_i\in\mathcal S(R)\cap K
	\]
	with itinerary $\theta^i$.
	
	The orbit closure of $z_i$ is a compact invariant subset of $\mathcal S(R)\cap K$. By continuity of the coding, every point in this closure has an itinerary in the finite shift orbit of $\theta^i$, and therefore rotation number $\rho_i$. This compact set avoids the boundary circloids and is contained in $\cI(R)$. It supports an invariant ergodic probability measure, hence contains a recurrent point with rotation number $\rho_i$. Franks' realization theorem~\cite{Franks(PoincBirkh)}, applied to $f|_{\cI(R)}$, realizes every rational number strictly between $\rho_1$ and $\rho_2$ by a periodic orbit in $\cI(R)$. In particular, this annulus contains two periodic points with different rotation numbers.
	
	It remains to exclude invariant circloids in $\cI(R)$. If such a circloid existed, Lemma~\ref{lem:circloid-does-not-separate-generating-continua} would place the sea in the closure of one of its complementary components. This is impossible, since the sea accumulates on both ends of $\cI(R)$. Proposition~\ref{prop:characterization-birkhoff-instability-region} now proves the result.
\end{proof}

\medskip
We now justify the passage to the original homeomorphism when an iterate or a finite cover was used. Write $f_0$ for the original map, let $p:\check\A\to\A$ be the finite covering, and let $\check g$ lift $f_0^q$. Denote by $\check{\mathcal S}$ and $\check{\mathcal I}$ the sea and regular instability region constructed for $\check g$. This map is non-wandering, as are the lifts considered below; see \cite[Lemma~5.9]{fenleypotrie}.

\begin{prop}
	\label{prop:chaotic-sea-descent}
	With the notation above, $\check{\mathcal S}$ and $\check{\mathcal I}$ are invariant under every lift of $f_0$ to $\check\A$ and every deck transformation of $p$. Their projections are $f_0$-invariant. The projected region is a regular Birkhoff instability region, and the projected sea is externally topologically mixing. Within the projected region, the projected sea is precisely the set of dynamically essential points of $f_0$.
\end{prop}

\begin{proof}
	Let $h$ be either a lift of $f_0$ to $\check\A$ or a deck transformation. It commutes with $\check g$, and $\check{\mathcal I}$ has a finite orbit under $h$: if the covering has degree $d$, then $h^{qd}=\check g^d$ in the first case and $h^d=\operatorname{Id}$ in the second. By equivariance, each $h^j(\check{\mathcal I})$ is the region associated with the horseshoe on $h^j(\check R)$. Lemma~\ref{lem:circloid-does-not-separate-generating-continua} places each of these seas on one side of every finite boundary circloid of the other regions. The corresponding annular components of their fills therefore avoid those circloids. Consequently, two of these regions are either equal or disjoint: if they intersect, each is contained in the other. Since disjoint essential annuli are vertically ordered and $h$ preserves this order, the finite orbit consists of a single region. Thus $h(\check{\mathcal I})=\check{\mathcal I}$.
	
	Moreover, since $\partial\check{\mathcal I}\subset\check{\mathcal S}\subset\Cl(\check{\mathcal I})$, Proposition~\ref{prop:chaotic-sea-dynamically-essential} gives
	\[
	\check{\mathcal S}
	=\bigl(\operatorname{Ess}(\check g)\cap\check{\mathcal I}\bigr)
	\cup\partial\check{\mathcal I}.
	\]
	Commutation with $\check g$ preserves dynamical essentiality, so $h(\check{\mathcal S})=\check{\mathcal S}$.
	
	It follows that the sea and its region descend to $f_0$-invariant sets. The projected region is regular and Birkhoff: its boundary circloids descend, and the visits between its ends and its two distinct periodic rotations project from those upstairs.
	
	External mixing first descends for $f_0^q$. Let $U_1,U_2$ be open sets meeting the projected sea. For each $0\leq r<q$, apply this mixing property to $f_0^r(U_1)$ and $U_2$; invariance of the sea gives the intersections at all sufficiently large times $qm+r$. Taking the maximum of the finitely many bounds proves external mixing for $f_0$.
	
	Essential loops also project, while the disk complementary components of the invariant sea consist of dynamically inessential points, as in Proposition~\ref{prop:chaotic-sea-dynamically-essential}. Hence that characterization holds for the original map as well.
\end{proof}

\medskip

Theorem~\ref{thm:stable-unstable-chaotic-seas-coincide}, Proposition~\ref{prop:unique-annular-component-filled-chaotic-sea}, and Theorem~\ref{prop:chaotic-sea-instability-region-birkhoff}, together with Proposition~\ref{prop:chaotic-sea-descent}, prove Theorem A from the introduction, which we restate here.

\begin{thmsinnum}{A}
	\label{thm:chaotic-seas-main-A-section}
	Let $f\in\Homeo_{0,\mathrm{nw}}(\A)$ admit a rotational horseshoe with generating rectangle $R$. Then
	\[
	\mathcal S^u(R)=\mathcal S^s(R).
	\]
	Their common value $\mathcal S(R)$ determines a regular Birkhoff instability region $\cI(R)$, with $\mathcal S(R)\subset\Cl(\cI(R))$.
\end{thmsinnum}

\subsection{Dynamics of the islands}

Recall that the \emph{islands} of the chaotic sea $\mathcal S(R)$ are the disk components of $\A\setminus\mathcal S(R)$. Since $\mathcal S(R)$ is $f$-invariant, $f$ permutes the connected components of its complement. Moreover, since $f$ is non-wandering, every island is periodic.

Throughout this section, we assume that the regular Birkhoff instability region $\mathcal I(R)$ determined by the chaotic sea is bounded. Thus,
\[
\mathcal I(R)
=
\mathcal U^+(\mathcal C^-)\cap\mathcal U^-(\mathcal C^+),
\]
where $\mathcal C^-$ and $\mathcal C^+$ are disjoint $f$-invariant circloids with $\mathcal C^-\preccurlyeq\mathcal C^+$. Fix a lift $F$ of $f$ and write
\[
\rho_{\mathcal C^-}(F)=\{r^-\},
\qquad
\rho_{\mathcal C^+}(F)=\{r^+\}.
\]

An island not contained in $\mathcal I(R)$ lies in the interior of one of the boundary circloids. Its rotation agrees with that circloid: if its period is $q$, Brouwer's theorem gives a fixed point of $f^q$ in that island, whose rotation is the displacement of the island. Its closure also meets that circloid. Thus, in the proofs below, it suffices to consider islands contained in $\mathcal I(R)$.

Our goal in this section is to control the homotopical size of the islands in terms of their behavior with respect to the boundary circloids of $\mathcal I(R)$. We will show that a homotopically unbounded island can occur only in a very particular situation: it must accumulate on one of the boundary circloids, and its displacement under the corresponding iterate must agree with the rotation number of that circloid. Moreover, after fixing a bound on their periods, islands with rotation different from both boundary rotations admit a uniform homotopical bound.

An island $D$ is \emph{homotopically bounded} if some lift $\widetilde D$ of $D$ has compact closure. We say that a family of islands is \emph{uniformly homotopically bounded} if there exists a compact set $P$ in the universal cover such that every island $D$ in the family admits a lift $\widetilde D$ satisfying
\[
\widetilde D\subset P.
\]

Let $D$ be a periodic island of period $q$. For every lift $\widetilde D$ of $D$, there exists $p\in\Z$ such that
\[
F^q(\widetilde D)=\widetilde D+(p,0).
\]
We will say, with a slight abuse of terminology, that $D$ \emph{rotates $p/q$}. Notice that, in general, this does not mean that the rotation set associated with the dynamics on $D$ is the singleton $\{p/q\}$. However, when $D$ is homotopically bounded, the boundedness of its lifts implies that its rotation set is precisely $\{p/q\}$.

We can now state the main result of this section.

\begin{thm}
	\label{thm:islands-homotopical-bounds}
	Let $r^\pm$ be the rotation numbers of the boundary circloids $\mathcal C^\pm$ of the bounded instability region $\mathcal I(R)$. Then:
	\begin{enumerate}
		\item every island which rotates a number different from both $r^-$ and $r^+$ is homotopically bounded. Conversely, every homotopically unbounded island accumulates on at least one of the boundary circloids and rotates the same number as that circloid;
		\item for every $Q\geq1$, the family of islands of period at most $Q$ which rotate a number different from both $r^-$ and $r^+$ is uniformly homotopically bounded.
	\end{enumerate}
\end{thm}

We first analyze the possible homotopically unbounded islands. The first step is to show that such an island cannot remain away from the boundary of the instability region.

\begin{prop}
	\label{prop:island-away-boundary-bounded}
	Let $D\subset\mathcal I(R)$ be an island such that $\Cl(D)\cap\partial\mathcal I(R)=\emptyset$. Then $D$ is homotopically bounded.
\end{prop}

\begin{proof}
	Assume, by contradiction, that $D$ is homotopically unbounded, and let $q$ be its period. Since $\Cl(D)$ is compact, Lemma~\ref{lem:essential-set-unbounded-lift} implies that $\Cl(D)$ is essential. Equivalently, if it were contained in an inessential disk, the lifts of $D$ would be bounded.
	
	The annular continuum
	\[
	\cC:=\Fill(\Cl(D))
	\]
	is compactly contained in $\mathcal I(R)$ and invariant under $f^q$. Its extremal circloids are therefore also $f^q$-invariant and contained in $\mathcal I(R)$. By Lemma~\ref{lem:circloid-does-not-separate-generating-continua}, either such circloid places the sea on one side. This contradicts the fact that the sea accumulates on both ends of $\mathcal I(R)$.
\end{proof}

Thus, a homotopically unbounded island must accumulate on at least one of the two boundary circloids. We next show that an island accumulating on a boundary circloid must rotate the same number as that circloid.

\begin{lemma}
	\label{lem:island-accumulating-boundary-circloid}
	Let $D\subset\mathcal I(R)$ be an island rotating $r$, and let $\mathcal C\in\{\mathcal C^-,\mathcal C^+\}$ satisfy
	\[
	\Cl(D)\cap\mathcal C\neq\emptyset.
	\]
	Then
	\[
	\rho_{\mathcal C}(F)=\{r\}.
	\]
\end{lemma}

\begin{proof}
	Let $D$ have period $q$ and write $r=p/q$. Set
	\[
	g:=f^q,
	\qquad
	G:=F^q-(p,0).
	\]
	Then $G(\widetilde D)=\widetilde D$ for every lift $\widetilde D$ of $D$. It is enough to prove that $\rho_{\mathcal C}(G)=\{0\}$.
	
	By Proposition~\ref{prop:invariant-circloid-singleton-rotation}, write
	\[
	\rho_{\mathcal C}(G)=\{\alpha\},
	\]
	and assume, by contradiction, that $\alpha\neq0$. The set $\Cl(D)\cap\mathcal C$ is nonempty, compact, and $g$-invariant. Choosing an ergodic invariant probability measure supported on this set, Birkhoff's ergodic theorem and Poincaré recurrence provide a recurrent point
	\[
	x\in\Cl(D)\cap\mathcal C,
	\qquad
	\rho_x(G)=\alpha.
	\]
	Fix a lift $\widetilde x$ of $x$ and a lift $\widetilde D$ of $D$.
	
	Every translate of $\widetilde D$ is $G$-invariant, and the restriction of $G$ to it is conjugate to the non-wandering homeomorphism $g|_D$. Since $\alpha\neq0$, we have $G(\widetilde x)\neq\widetilde x$. By \cite[Lemma~2.13]{Conejeros2019Applications}, a consequence of the triple boundary lemma~\cite[Theorem~4]{tripleboundary}, there exists a neighborhood of $\widetilde x$ intersecting at most two translates of $\widetilde D$. Choose a bounded open topological disk $\widetilde U$ contained in this neighborhood, containing $\widetilde x$, and projecting injectively onto $U:=\pi(\widetilde U)$. Denote the translates meeting $\widetilde U$ by
	\[
	T_{i_1}(\widetilde D),\qquad T_{i_2}(\widetilde D),
	\]
	allowing $i_1=i_2$ if there is only one. Since $x\in\Cl(D)$, we have
	\[
	\widetilde x\in\Cl(T_a(\widetilde D))
	\]
	for some $a\in\{i_1,i_2\}$.
	
	By recurrence, there exists a sequence $n_j\to\infty$ such that $g^{n_j}(x)\to x$. The points $G^{n_j}(\widetilde x)$ remain in $\Cl(T_a(\widetilde D))$ and, for all sufficiently large $j$, project into $U$. Therefore,
	\[
	G^{n_j}(\widetilde x)\in T_{a-i_1}(\widetilde U)\cup T_{a-i_2}(\widetilde U).
	\]
	Indeed, if $G^{n_j}(\widetilde x)\in T_k(\widetilde U)$, this open set meets $T_a(\widetilde D)$, so $\widetilde U$ meets $T_{a-k}(\widetilde D)$ and hence $a-k\in\{i_1,i_2\}$. Since the displayed union is bounded,
	\[
	\lim_{j\to\infty}\frac{\pr_1(G^{n_j}(\widetilde x)-\widetilde x)}{n_j}=0.
	\]
	As $\rho_x(G)$ exists, this implies $\alpha=0$, a contradiction. Consequently,
	\[
	\rho_{\mathcal C}(G)=\{0\},
	\qquad
	\rho_{\mathcal C}(F)=\left\{\frac pq\right\}=\{r\}.
	\]
\end{proof}

Combining Proposition~\ref{prop:island-away-boundary-bounded} and Lemma~\ref{lem:island-accumulating-boundary-circloid}, we obtain the following immediate consequence.

\begin{cor}
	\label{cor:islands-different-boundary-rotation-bounded}
	Let $r^\pm$ be the rotation numbers of the boundary circloids $\mathcal C^\pm$ of the bounded instability region $\mathcal I(R)$. Every island which rotates a number different from both $r^-$ and $r^+$ is homotopically bounded. Conversely, every homotopically unbounded island accumulates on at least one of the boundary circloids and rotates the same number as that circloid.
\end{cor}

We now strengthen this individual boundedness result to a uniform bound for islands with bounded period.

\begin{prop}
	\label{prop:islands-bounded-period-uniform-bound}
	Let $r^\pm$ be the rotation numbers of the boundary circloids $\cC^\pm$ of the bounded instability region $\cI(R)$. For every $Q\geq1$, the family of islands of period at most $Q$ which rotate a number different from both $r^-$ and $r^+$ is uniformly homotopically bounded.
\end{prop}

\begin{proof}
	Fix $Q\geq1$. By Corollary~\ref{cor:islands-different-boundary-rotation-bounded}, every island under consideration is homotopically bounded. Thus, if such an island $D$ has period $q$ and rotates $p/q$, its rotation set is the singleton $\{p/q\}$. In particular,
	\[
	\frac pq\in\rho_{\cI(R)}(F).
	\]
	Since $\rho_{\cI(R)}(F)$ is bounded, there are only finitely many pairs $(q,p)$ with $1\leq q\leq Q$ such that
	\[
	\frac pq\in\rho_{\cI(R)}(F)
	\qquad\text{and}\qquad
	\frac pq\notin\{r^-,r^+\}.
	\]
	If there are no such pairs, the conclusion is immediate.
	
	For each of these pairs $(q,p)$, define
	\[
	\mathcal N_{q,p}=\left\{x\in\A: F^q(\widetilde x)\neq\widetilde x+(p,0) \text{ for every lift $\widetilde x$ of $x$}\right\}.
	\]
	The set $\mathcal N_{q,p}$ is open and $f$-invariant. Moreover,
	\[
	\cC^-\cup\cC^+\subset\mathcal N_{q,p}.
	\]
	Indeed, an equality $F^q(\widetilde x)=\widetilde x+(p,0)$ for some $x\in\cC^\pm$ would give a periodic point in $\cC^\pm$ with rotation number $p/q$, and hence $p/q=r^\pm$.
	
	Since only finitely many pairs $(q,p)$ are involved, we may choose connected open neighborhoods $V^-$ and $V^+$ of $\cC^-$ and $\cC^+$, respectively, contained in every corresponding $\mathcal N_{q,p}$. By the Birkhoff instability property, there exists $n\geq1$ such that
	\[
	f^n(V^-)\cap V^+\neq\emptyset.
	\]
	Since every $\mathcal N_{q,p}$ is $f$-invariant, the connected open set $f^n(V^-)\cup V^+$ is contained in all of them. We may therefore choose an arc $\gamma\subset f^n(V^-)\cup V^+$ joining $\cC^-$ to $\cC^+$.
	
	By compactness, choose finitely many closed topological disks $B_1,\ldots,B_k$ whose interiors cover
	\[
	\gamma\cup\cC^-\cup\cC^+
	\]
	and such that every lift $\widetilde B_i$ satisfies
	\[
	F^q(\widetilde B_i)\cap\bigl(\widetilde B_i+(p,0)\bigr)=\emptyset
	\]
	for every relevant pair $(q,p)$. We may assume that each $\Interior(B_i)$ meets the connected set $\gamma\cup\cC^-\cup\cC^+$, so their union is connected.
	
	This union contains two disjoint essential simple closed curves, one below $\cC^-$ and the other above $\cC^+$, bounding a closed annulus $A_0$ with
	\[
	\Cl(\cI(R))\subset\Interior(A_0).
	\]
	Since the disks cover the entire circloids, including their interiors, a finite chain of their interiors connects these two curves. Within this chain, choose a simple arc joining the boundary components of $A_0$ and otherwise contained in $\Interior(A_0)$. Its lifts divide the lift of $A_0$ into consecutive regions $\mathcal V_j$, whose closures are compact fundamental disks satisfying
	\[
	\Cl(\mathcal V_j)=\Cl(\mathcal V_0)+(j,0).
	\]
	After repeating some disks in the family if necessary, choose lifts $\widetilde B_1,\ldots,\widetilde B_k$ covering the common side of $\Cl(\mathcal V_0)$ and $\Cl(\mathcal V_1)$. Their translates then cover the corresponding sides between all consecutive regions.
	
	Let now $D$ be an island of period $q\leq Q$ which rotates $p/q\notin\{r^-,r^+\}$, and choose a lift $\widetilde D$ such that
	\[
	F^q(\widetilde D)=\widetilde D+(p,0).
	\]
	Set $G=F^q-(p,0)$. Then every translate of $\widetilde D$ is a $G$-invariant open topological disk, while
	\[
	G(\widetilde B_i)\cap\widetilde B_i=\emptyset
	\]
	for every $i=1,\ldots,k$.
	
	We claim that $\widetilde D$ cannot intersect three distinct translates of the same $\widetilde B_i$. Otherwise, $\widetilde B_i$ would intersect three pairwise disjoint $G$-invariant translates of $\widetilde D$. By the triple boundary lemma~\cite[Theorem~4]{tripleboundary}, $\partial\widetilde B_i$ would be trapping in one of these disks. Projecting the corresponding boundary trapping region to $D$ would give a boundary trapping region for $f^q$, which is impossible since $f^q$ is non-wandering.
	
	Thus $\widetilde D$ intersects at most two translates of each $\widetilde B_i$, and consequently at most $2k$ of the sides separating consecutive regions $\mathcal V_j$. Since $\widetilde D$ is connected and contained in the lift of $\Interior(A_0)$, it is contained in the union of at most $2k+1$ consecutive closed fundamental disks. After applying an integer translation, we may assume that
	\[
	\widetilde D\subset\bigcup_{j=0}^{2k}\Cl(\mathcal V_j).
	\]
	The set on the right is compact and independent of $D$. Hence the family under consideration is uniformly homotopically bounded.
\end{proof}

Corollary~\ref{cor:islands-different-boundary-rotation-bounded} and Proposition~\ref{prop:islands-bounded-period-uniform-bound} complete the proof of Theorem~\ref{thm:islands-homotopical-bounds}.

\subsection{Rational realization}
\label{sec:rational-realization-instability}

We first establish rational realization in bounded regular instability regions and in the chaotic sea. These arguments use the non-wandering hypothesis and the structure of the islands, independently of the Mather construction that follows.

We begin with a standard consequence of the realization theory for non-wandering annulus homeomorphisms.

\begin{lemma}
	\label{lem:rational-realization-instability-region}
	Let $f\in\Homeo_{0,\mathrm{nw}}(\A)$, and let $\cI$ be a bounded regular invariant open annulus with invariant boundary circloids. Every rational number in $\rho_{\Cl(\cI)}(F)$ is realized by a periodic orbit in $\Cl(\cI)$. Moreover, every rational number strictly between the extremal rotation numbers of $\Cl(\cI)$ is realized by a periodic orbit in $\cI$.
\end{lemma}

\begin{proof}
	Write $a$ and $b$ for the extremal rotation numbers of $\Cl(\cI)$. They are realized by invariant ergodic probability measures; see~\cite[Lemma~1(a)]{BoylandAndreHall}. By the Birkhoff ergodic theorem and Poincar\'e recurrence, these measures have recurrent points with rotation numbers $a$ and $b$.
	
	Compactify both ends of $\cI$ by prime ends, using the construction recalled in Subsection~\ref{subsec:prime-ends-compactification}. Denote the resulting closed annulus by $\cI^{\mathrm{pe}}$, the extension of the dynamics by $f^{\mathrm{pe}}$, and its lift compatible with $F$ by $F^{\mathrm{pe}}$. The natural identification of $\cI$ with $\Interior(\cI^{\mathrm{pe}})$ conjugates the dynamics in the interior. Its compatible lifted identification preserves the deck displacement of returns to a small disk. Thus the recurrent points lying in $\cI$ supply returns with the same asymptotic rotations in these coordinates. If one of the extremal points lies on a boundary circloid, use instead a recurrent point on the corresponding prime-ends circle, whose rotation is the same singleton rotation number.
	
	For a rational $p/q\in(a,b)$, these returns give returning disks of opposite displacement for $T_{-p}\circ(F^{\mathrm{pe}})^q$. Franks' returning-disk argument~\cite{Franks(PoincBirkh)} gives a fixed point in the lifted interior. The returning disks may be taken in the interior even when the recurrent points lie on the boundary, by using half-disk neighborhoods. Thus $p/q$ is realized by a periodic orbit in $\cI$.
	
	It remains to consider a rational endpoint. As observed above, this endpoint is the rotation number of a recurrent point in $\Cl(\cI)$. Apply \cite[Theorem~A(3)]{KoropeckiRealizing} to the invariant annular continuum $\Fill(\Cl(\cI))$. It gives a periodic orbit with this rotation. If the orbit lies outside $\Cl(\cI)$, it belongs to an added component inside a boundary circloid. Proposition~\ref{prop:invariant-circloid-singleton-rotation} then supplies a periodic orbit with the same rotation on the boundary of that circloid, and hence in $\Cl(\cI)$.
\end{proof}

For the region $\cI(R)$ generated by the horseshoe, the periodic realizations can be found in the chaotic sea itself. To prove this, we use the fixed point index introduced in the preliminaries.

Recall that, if $P$ is a compact fixed point set which can be isolated in an inessential neighborhood, we denote its fixed point index by $i(f,P)$. The following lemma extends the index-zero property for homeomorphisms of the closed annulus to bounded invariant regular annuli in the non-wandering setting.

\begin{lemma}
	\label{lem:index-bounded-regular-annulus}
	Let $f\in\Homeo_{0,\mathrm{nw}}(\A)$ and let $A\subset\A$ be a bounded $f$-invariant regular open annulus, with lower and upper boundary circloids $\cC^-$ and $\cC^+$. Assume that
	\[
	\Fix(f)\cap(\cC^-\cup\cC^+)=\emptyset,
	\]
	and that no connected component of $\Fix(f)\cap A$ is essential. Then
	\[
	i(f,\Fix(f)\cap A)=0.
	\]
\end{lemma}

\begin{proof}
	Since $A$ is bounded and $\Fix(f)$ is disjoint from the boundary circloids $\cC^-$ and $\cC^+$, the set $\Fix(f)\cap A$ is compact. Since none of its connected components is essential, compactness allows us to decompose $\Fix(f)\cap A$ into finitely many pairwise disjoint compact fixed point sets
	\[
	P_1,\ldots,P_s,
	\]
	each of which can be isolated in an inessential open neighborhood contained in $A$. Thus the fixed point index of $\Fix(f)\cap A$ is well defined by additivity:
	\[
	i(f,\Fix(f)\cap A)=\sum_{j=1}^s i(f,P_j).
	\]
	
	We now compactify the two ends of $A$ successively by prime ends. We use the construction recalled in Subsection~\ref{subsec:prime-ends-compactification}, with the lifts determined by $F$. We begin with the upper end. Consider the open annulus $\cU^-(\cC^+)$ and its prime-ends compactification at the end determined by $\cC^+$. Under the natural identification of $\cU^-(\cC^+)$ with the interior of the resulting annulus with boundary, the restriction of $f$ is conjugated to a homeomorphism which extends to the prime-ends boundary circle. Moreover, this identification can be lifted compatibly with the chosen lift $F$, so that the corresponding lift of the extended homeomorphism has rotation number $\rho^-_{\cC^+}(F)$ on the added boundary circle.
	
	Through this identification, $A$ is represented as an open subannulus whose upper end is the prime-ends boundary circle, while its lower end is still determined by the image of $\cC^-$. We then compactify the lower end in the same way, using the prime-ends compactification of $\cU^+(\cC^-)$ transported through the identification obtained in the first step. The identification in the interior again conjugates the dynamics and can be lifted compatibly with the lift obtained after the first compactification. In particular, this second compactification does not modify the previously added boundary circle or its lifted dynamics. We thus obtain a closed annulus $\widehat A$, a homeomorphism
	\[
	\widehat f:\widehat A\longrightarrow\widehat A,
	\]
	and a lift $\widehat F$ such that the dynamics of $\widehat f$ in $\Interior(\widehat A)$ is conjugate to that of $f|_A$, while the rotation numbers of $\widehat F$ on the lower and upper boundary components are, respectively,
	\[
	\rho^+_{\cC^-}(F)
	\qquad\text{and}\qquad
	\rho^-_{\cC^+}(F).
	\]
	
	By the prime-ends results recalled in the preliminaries and the non-wandering hypothesis, an integer prime-ends rotation number would imply the existence of a fixed point of $f$ on the corresponding boundary circloid. Our assumption therefore implies that both prime-ends rotation numbers are noninteger. Hence $\widehat f$ has no fixed points on $\partial\widehat A$. All its fixed points thus lie in $\Interior(\widehat A)$ and correspond, under the above conjugacy, to the points of $\Fix(f)\cap A$. By invariance under conjugacy and additivity of the fixed point index,
	\[
	i(\widehat f,\Fix(\widehat f))
	=
	i(f,\Fix(f)\cap A).
	\]
	
	Finally, $\widehat f$ is isotopic to the identity on the closed annulus. Hence, by the fixed point index results recalled in the preliminaries,
	\[
	i(f,\Fix(f)\cap A)
	=
	i(\widehat f,\Fix(\widehat f))
	=
	0.
	\]
\end{proof}

\begin{prop}
	\label{prop:rational-realization-chaotic-sea}
	Let $f\in\Homeo_{0,\mathrm{nw}}(\A)$ and assume that $\cI(R)$ is bounded. Every rational number in $\rho_{\Cl(\cI(R))}(F)$ is realized by a periodic orbit in $\mathcal S(R)$. In particular,
	\begin{equation}
		\label{eq:chaotic-sea-full-rotation-set}
		\rho_{\mathcal S(R)}(F)=\rho_{\Cl(\cI(R))}(F).
	\end{equation}
\end{prop}

\begin{proof}
	Fix such a rational number $\rho$, and let $r^-$ and $r^+$ be the rotation numbers of the lower and upper boundary circloids of $\cI(R)$. We will show that a periodic realization cannot remain confined to the islands: otherwise their positive fixed point indices would contradict the zero total index in the annulus.
	
	If $\rho=r^-$ or $\rho=r^+$, Proposition~\ref{prop:invariant-circloid-singleton-rotation} gives a periodic point realizing $\rho$ in the boundary of the corresponding circloid. Since $\partial\cC^\pm\subset\mathcal S(R)$, the assertion follows. We may therefore assume that
	\[
	\rho\neq r^-,r^+.
	\]
	
	Suppose, by contradiction, that every periodic orbit realizing $\rho$ is contained in the union of the islands. By Lemma~\ref{lem:rational-realization-instability-region}, choose a periodic orbit $Q_\rho\subset\Cl(\cI(R))$ realizing $\rho$. Let $N$ be its period and let $P\in\Z$ be its corresponding displacement, so that
	\[
	F^N(\widetilde x)=\widetilde x+(P,0)
	\]
	for every lift $\widetilde x$ of a point $x\in Q_\rho$. In particular,
	\[
	\rho=\frac{P}{N}.
	\]
	Set
	\[
	g=f^N
	\qquad\text{and}\qquad
	G=F^N-(P,0).
	\]
	Since $\Cl(\cI(R))$ is compact, $\rho_{\Cl(\cI(R))}(F)$ is bounded. We may therefore choose $m\geq1$ sufficiently large so that
	\[
	N\,\rho_{\Cl(\cI(R))}(F)-P\subset(-m/2,m/2).
	\]
	Let
	\[
	\A_m=\R^2/\langle T_m\rangle
	\]
	be the corresponding finite cover of $\A$, and let $g_m$ be the homeomorphism induced by $G$. By \cite[Lemma~5.9]{fenleypotrie}, $g_m$ is non-wandering. Let $\cI_m$ be the lift of $\cI(R)$ to $\A_m$.
	
	If $x\in\cI_m$ is fixed by $g_m$ and $\widetilde x$ is a lift of $x$ to $\R^2$, then
	\[
	G(\widetilde x)=\widetilde x+(km,0)
	\]
	for some $k\in\Z$. Since
	\[
	km\in N\,\rho_{\Cl(\cI(R))}(F)-P\subset(-m/2,m/2),
	\]
	we must have $k=0$. Hence every fixed point of $g_m$ in $\cI_m$ projects to a periodic point of $f$ realizing $\rho$. By our assumption, all these fixed points lie in lifts of islands.
	
	Any lifted island containing a fixed point rotates $\rho$, so the island bounds above imply that its closure is compactly contained in $\cI_m$. Since every such lift is an open disk, every connected component of $\Fix(g_m)\cap\cI_m$ is inessential. Moreover, the boundary circloids of $\cI_m$ contain no fixed points of $g_m$: such a point would project to a periodic point realizing $\rho$, whereas those circloids have rotation numbers $r^-$ and $r^+$, both different from $\rho$. Lemma~\ref{lem:index-bounded-regular-annulus} therefore gives
	\[
	i(g_m,\Fix(g_m)\cap\cI_m)=0.
	\]
	
	On the other hand, $\Fix(g_m)\cap\cI_m$ is compact and, by assumption, is contained in the union of the lifts of the islands. Hence it meets only finitely many such lifted islands, say $\widehat D_1,\ldots,\widehat D_s$. Since $g_m$ permutes these disks and each $\widehat D_i$ contains a fixed point, each $\widehat D_i$ is $g_m$-invariant. Moreover, $\partial\widehat D_i$ is a compact invariant continuum contained in the lifted chaotic sea and has no fixed points. Compactify the two ends of $\A_m$ to fixed points. The extended map is non-wandering, hence chain recurrent everywhere. Thus, by \cite[Theorem~D]{koropeckipasseggi},
	\[
	i(g_m,\widehat D_i)=1
	\]
	for every $i=1,\ldots,s$. Consequently,
	\[
	i(g_m,\Fix(g_m)\cap\cI_m)
	=
	\sum_{i=1}^s i(g_m,\widehat D_i)
	=
	s>0,
	\]
	contradicting the previous equality. This proves the first assertion.
	
	\medskip
	
	The set $\rho_{\Cl(\cI(R))}(F)$ is a nondegenerate compact interval, and every rational number in it belongs to $\rho_{\mathcal S(R)}(F)$ by the first assertion. Since the latter set is closed and $\mathcal S(R)\subset\Cl(\cI(R))$, density of the rationals gives the asserted equality.
\end{proof}

Recall that our definition of $\rho_X(F)$ allows both the initial point and the time to vary. In particular, $\rho_X(F)$ is closed, even when $X$ is not closed: if $r_j\in\rho_X(F)$ converges to $r$, choose $x_j\in X$ and $n_j\geq j$ so that the corresponding rotation average differs from $r_j$ by less than $1/j$. These averages converge to $r$. Moreover, continuity of each fixed iterate allows points of $\Cl(X)$ to be approximated by points of $X$ without changing the limiting averages. Thus
\begin{equation}
	\label{eq:rotation-set-closure}
	\rho_X(F)=\rho_{\Cl(X)}(F).
\end{equation}
Here both rotation sets are computed with the same lift $F$ in the original annulus.

\subsection{Mather instability regions}
\label{sec:mather-instability-regions}

In the integrable twist model, invariant circles foliate the annulus and prevent transport between different levels. For nearly integrable exact area-preserving twist maps, KAM theory guarantees the persistence of many circles with Diophantine rotation numbers \cite{MoserStableRandom}. The persistence threshold depends on the Diophantine constants, so for a fixed perturbation this does not ensure a dense family of invariant circles. Birkhoff regions of instability may coexist with the surviving circles, leaving annular regions without essential invariant circles in their interior. In the twist setting, Mather's variational methods construct orbits asymptotic to opposite boundaries of such regions \cite[Introduction]{MatherConnectingOrbits}.

For annulus homeomorphisms, Conejeros and Tal introduced mixed instability regions, whose defining condition is stronger than Birkhoff instability but weaker than Mather instability \cite[Section~2.8]{Conejeros2019Applications}. Roughly, forward and backward orbits approaching one end can be found arbitrarily close to the other, without requiring a single orbit to connect the two ends asymptotically. This intermediate notion provides the first step of our construction; the precise definitions are recalled below.

We prove that every bounded invariant open annulus whose ends are Birkhoff-related and which contains two recurrent points with different rotation numbers contains a Mather instability subregion, without assuming that $f$ is non-wandering. The hypotheses yield a rotational horseshoe through forcing. Using its global stable and unstable structures, we first construct a region satisfying the mixed instability condition in both directions. The crossing properties of these structures then give the asymptotic connections between its ends required for Mather instability.
We first recall and introduce several notions of instability regions. Let $f\in\Homeo_0(\A)$, let $\mathcal A\subset\A$ be an $f$-invariant open subannulus, and let $N$ and $S$ denote the upper and lower ends of $\mathcal A$, respectively.

\medskip

Recall that $\mathcal A$ is a \emph{Birkhoff instability region} if it contains two periodic points with different rotation numbers and its two ends are Birkhoff-related. We use this definition without imposing non-wandering. The relation between the ends means that, for every pair of neighborhoods $U_S$ and $U_N$ of $S$ and $N$, respectively, there exist $m,n>0$ such that
\[
f^m(U_S)\cap U_N\neq\emptyset,
\qquad
f^n(U_N)\cap U_S\neq\emptyset.
\]

It is enough to start with two recurrent points in $\mathcal A$ having well-defined distinct rotation numbers. Indeed, the relation between the ends implies the curve intersection property: an essential simple closed curve disjoint from its image would prevent communication in one of the two directions. By \cite[Proposition~3.3]{LeCalvezFromBrouwertheory}, applied to $f|_{\mathcal A}$, every rational strictly between the two recurrent rotation numbers is realized by a periodic orbit in $\mathcal A$. Choosing two distinct such rationals gives the periodic points required by our definition. This use of the curve intersection property for periodic realization is also recalled in \cite[Introduction]{fabiosalvadorMather}; no non-wandering hypothesis is needed.

We will also use the following stronger notions of instability.
\begin{itemize}
	\item A Birkhoff instability region $\mathcal A$ is called a \emph{Mather instability region} if there exist points $z_1,z_2\in\mathcal A$ such that $f^{-n}(z_1)$ and $f^n(z_2)$ converge to $S$, while $f^n(z_1)$ and $f^{-n}(z_2)$ converge to $N$, as $n\to+\infty$.
	\item A Birkhoff instability region $\mathcal A$ is called an \emph{$SN$-mixed instability region} if, for every neighborhood $U$ of $S$, there exist points $z_1,z_2\in U$ such that $f^n(z_1)$ and $f^{-n}(z_2)$ both converge to $N$ as $n\to+\infty$. The notion of an \emph{$NS$-mixed instability region} is defined analogously. If $\mathcal A$ satisfies both properties, we say that it is an \emph{$SN+NS$-mixed instability region}.
\end{itemize}

Every Mather instability region is an $SN+NS$-mixed instability region, and every $SN$- or $NS$-mixed instability region is, by definition, a Birkhoff instability region.

\begin{figure}[h!]
	\centering
	\includegraphics[width=350pt]{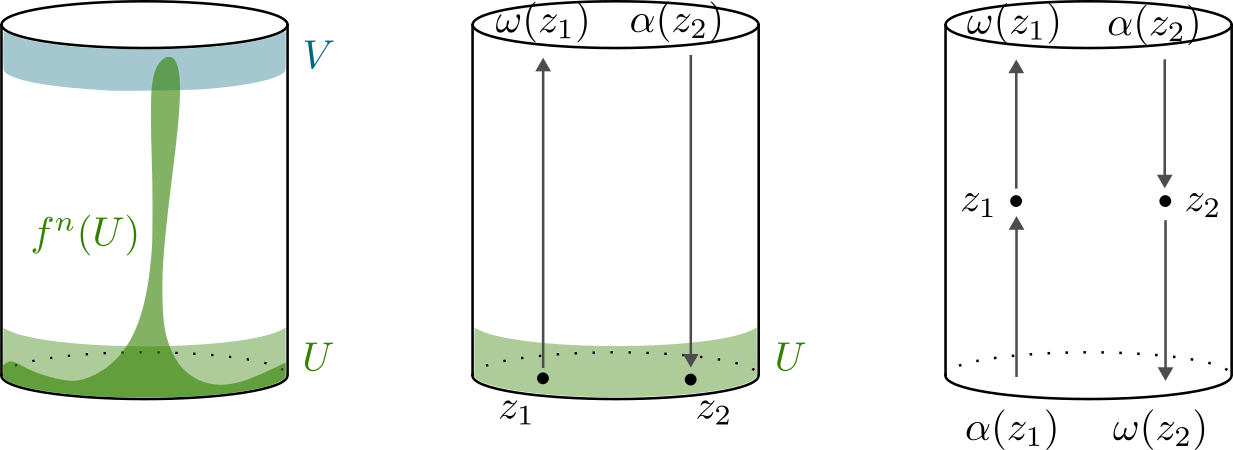}
	\caption{\centering\small From left to right: a Birkhoff instability region, an $SN$-mixed instability region, and a Mather instability region.}
\end{figure}

The existence of Mather instability regions inside Birkhoff instability regions was proved by Addas-Zanata and Tal in \cite{fabiosalvadorMather} in the differentiable setting. More precisely, for $C^{1+\varepsilon}$ diffeomorphisms of the closed annulus preserving orientation and its boundary components, they proved that a Birkhoff instability region with nontrivial rotation set contains an invariant open essential subannulus exhibiting the two connections between its ends. Their argument uses stable and unstable branches of hyperbolic periodic points.

Here the distinguished boundary continua of a rotational horseshoe play the corresponding role. We retain the construction of the sets associated with the ends used by Conejeros and Tal in \cite[Section~2.8]{Conejeros2019Applications}, but prove their stabilization using rectangular refinements. In particular, we do not need rotational rigidity of the invariant continua attached to the ends.

We recall this construction in some detail, since the stable and unstable sets that arise from it will play a fundamental role in the proof. Let $\mathcal A\subset\A$ be a bounded invariant open annulus with Birkhoff-related ends and two recurrent points with different rotation numbers. By the preceding argument, it is a Birkhoff instability region. We do not require $\mathcal A$ to be regular or to coincide with a region generated by a horseshoe. Compactify its two ends by prime ends, using the construction recalled in Subsection~\ref{subsec:prime-ends-compactification}. This yields a closed annulus $\widehat{\mathcal A}$ whose interior is naturally identified with $\mathcal A$, together with a homeomorphism $\widehat f:\widehat{\mathcal A}\to\widehat{\mathcal A}$ extending the dynamics of $f|_{\mathcal A}$. We identify $\widehat{\mathcal A}$ with $S^1\times[0,1]$, with the boundary circles corresponding to the ends $S$ and $N$ of $\mathcal A$. To simplify notation, throughout the following construction we continue to denote the extended homeomorphism by $f$. The lift $F$ determines the compatible lift of this extension, with respect to which the rotation number of each boundary circle is the corresponding prime-ends rotation number.

We can now apply Theorem~\ref{thm:app-birkhoff-markov} to $\mathcal A$. Its forcing construction gives a rotational horseshoe satisfying the Markovian hypotheses of the preliminaries, without a non-wandering assumption. The appendix obtains a generating rectangle in the universal cover of the annulus; after passing to the adapted finite cover of Subsection~\ref{subsec:horseshoe-finite-cover}, if necessary, this rectangle projects injectively. For the rectangular arguments, pass to the iterate corresponding to the period of the horseshoe and write again $f$ for this map and $R$ for its generating rectangle. The finite cover requires no further iterate. The two ends remain Birkhoff-related under these operations. At the end of the construction we explain why the resulting annulus is invariant under the original map and descends through the finite cover.

We first record the crossing consequence that will be used in the barrier argument.

\begin{lemma}
	\label{lem:crossings-generate-chaotic-sea}
	Every horizontal continuum $C$ of $R$ satisfies
	\[
	\mathcal S^u(R)\subset
	\Cl\left(\bigcup_{n\geq0}f^n(C)\right).
	\]
	Similarly, every vertical continuum $D$ of $R$ satisfies
	\[
	\mathcal S^s(R)\subset
	\Cl\left(\bigcup_{n\geq0}f^{-n}(D)\right).
	\]
\end{lemma}

\begin{proof}
	Let $U$ be a connected open set meeting $\mathcal S^u(R)$. By Lemma~\ref{lem:backward-iterates-open-set-vertical-crossing}, $f^{-n}(U)\cap R$ contains a vertical arc for all sufficiently large $n$. This arc meets $C$, so $f^n(C)\cap U\neq\emptyset$. This proves the first inclusion. The second follows by reversing time.
\end{proof}

The Birkhoff instability property also forces both chaotic seas to accumulate on both ends. Here and below this refers to their closures in the closed annulus; the two seas need not coincide.

\begin{lemma}
	\label{lem:chaotic-seas-accumulate-ends}
	Both $\mathcal S^u(R)$ and $\mathcal S^s(R)$ accumulate on $S$ and on $N$.
\end{lemma}

\begin{proof}
	First observe that, for every compact essential continuum $\Gamma\subset\mathcal A$, both $\bigcup_{n\geq0}f^n(\Gamma)$ and $\bigcup_{n\geq0}f^{-n}(\Gamma)$ accumulate on both ends. Indeed, if all forward iterates avoided a fixed neighborhood of $S$, a sufficiently small neighborhood of $N$, chosen above $\Gamma$, could never reach that neighborhood of $S$: its $n$th image lies above $f^n(\Gamma)$. This contradicts the Birkhoff relation. The other cases are analogous.
	
	Choose a distinguished unstable boundary continuum $C_1$ with a past itinerary which is not eventually $2$-periodic. Its image $\gamma=f(C_1)$ lies in $\mathcal S^u(R)$ and contains horizontal crossing continua $X_1,X_2$ in $R$ coming from two consecutive receiving copies in the universal cover. Let $D$ be a distinguished stable boundary continuum of $R$. It meets both $X_1$ and $X_2$, and $\gamma\cup D$ is essential: a lift of $\gamma$ joins two consecutive translates of a lift of $D$.
	
	Every forward iterate of $D$ remains in $R$, by the one-sided invariance of the distinguished stable boundaries. Since the forward iterates of the essential continuum $\gamma\cup D$ accumulate on both ends, the same is true of the forward iterates of $\gamma$. Invariance of $\mathcal S^u(R)$ proves the assertion for the unstable sea. Reversing time proves it for the stable sea.
\end{proof}

For $\epsilon\in(0,1)$, define $B_\epsilon(f)$ as the connected component containing $S^1\times\{1\}$ of
\[
\bigcap_{i\geq0}f^{-i}\bigl(S^1\times[\epsilon,1]\bigr).
\]
This is a closed connected forward-invariant set. Since a Birkhoff instability region has the curve intersection property, the classical construction of Birkhoff gives
\[
B_\epsilon(f)\cap\bigl(S^1\times\{\epsilon\}\bigr)\neq\emptyset;
\]
see \cite[Lemma~7]{fabiosalvadorMather}. This fact uses only the curve intersection property, not non-wandering. 

Define $\omega_\epsilon(f)$ as the connected component containing $S^1\times\{1\}$ of
\[
\bigcap_{i\in\Z}f^{-i}\bigl(S^1\times[\epsilon,1]\bigr).
\]
This set is closed, connected, and $f$-invariant. It satisfies the following properties:
\begin{enumerate}
	\item the interior of $B_\epsilon(f)$ contains no essential annulus;
	\item $\omega_\epsilon(f)=\omega_\epsilon(f^{-1})$;
	\item for every $x\in B_\epsilon(f)$, the $\omega$-limit set of $x$ is contained in $\omega_\epsilon(f)$.
\end{enumerate}
The first property follows from the Birkhoff instability property. The second follows directly from the definition, while the third follows from
\[
\omega_\epsilon(f)=\bigcap_{n\geq0}f^n(B_\epsilon(f)).
\]

The family $\omega_\epsilon(f)$ is nested: if $\epsilon_1>\epsilon_2$, then
\[
\omega_{\epsilon_1}(f)\subseteq\omega_{\epsilon_2}(f).
\]
Moreover, if in this situation
\[
\omega_{\epsilon_2}(f)\subset S^1\times[\epsilon_1,1],
\]
then
\[
\omega_{\epsilon_1}(f)=\omega_{\epsilon_2}(f).
\]
For the lower end, use the same definitions with $S^1\times[0,1-\epsilon]$ and the component containing $S^1\times\{0\}$; denote the resulting sets by $B^-_\epsilon(f)$ and $\omega^-_\epsilon(f)$.

The idea of the next proof is to surround a central part of $R$ by two horizontal and two vertical refinement rectangles. An invariant continuum coming from an end cannot enter this central region without crossing one of these rectangles. Such a crossing would force it to contain one of the chaotic seas, and hence to accumulate on the opposite end.

\begin{lemma}
	\label{lem:mixed-region-stabilization}
	The two families $\omega_\epsilon(f)$ and $\omega^-_\epsilon(f)$ stabilize for sufficiently small $\epsilon$. Their stabilized sets are disjoint.
\end{lemma}

\begin{proof}
	Choose sufficiently deep refinements, and let $P\subset\Interior(R)$ be the intersection of the open band between the uppermost and lowermost horizontal refinement rectangles with the open band between the leftmost and rightmost vertical refinement rectangles. We do not require $P$ to be connected. We choose the levels so that $P$ contains an intersection of a distinguished unstable boundary and a distinguished stable boundary, both with itineraries which are not eventually $2$-periodic. This is possible by Proposition~\ref{prop:eventually-two-periodic} and the nesting of the refinements. In particular, $P$ meets both chaotic seas.
	
	We claim that every $\omega_\epsilon(f)$ and $\omega^-_\epsilon(f)$ avoids $P$. Otherwise, one of these continua joins a point of $P$ to a point outside $R$. It therefore contains a vertical crossing of one of the two horizontal refinement rectangles, or a horizontal crossing of one of the two vertical refinement rectangles. For an arc starting in $P$ and ending outside $R$, consider its first meeting with $\partial R$. Suppose, for instance, that this meeting occurs on $R_u$, and denote the uppermost horizontal refinement rectangle by $H$. The arc must meet $H_d$ and then $H_u$ before reaching $R_u$. Take its first meeting with $H_u$ and its last meeting with $H_d$ before that time. The resulting subarc is contained in $H$: it cannot leave through $H_d$ or $H_u$ by the choice of these times, and it cannot leave through a lateral side of $H$, since these sides lie in $\partial R$. Thus it is a vertical crossing of $H$. The other three sides of $R$ are treated analogously.
	
	For a continuum $K$ meeting both $P$ and the complement of $R$, fix a point in each of these intersections and join them by arcs in arbitrarily small connected neighborhoods of $K$. After passing to a subsequence, the crossing portions of these arcs lie in the same refinement rectangle and converge in the Hausdorff topology to a continuum contained in $K$ that meets the required opposite sides.

	\begin{figure}[h!]
		\noindent\hspace*{0.8cm}
		\includegraphics[width=220pt]{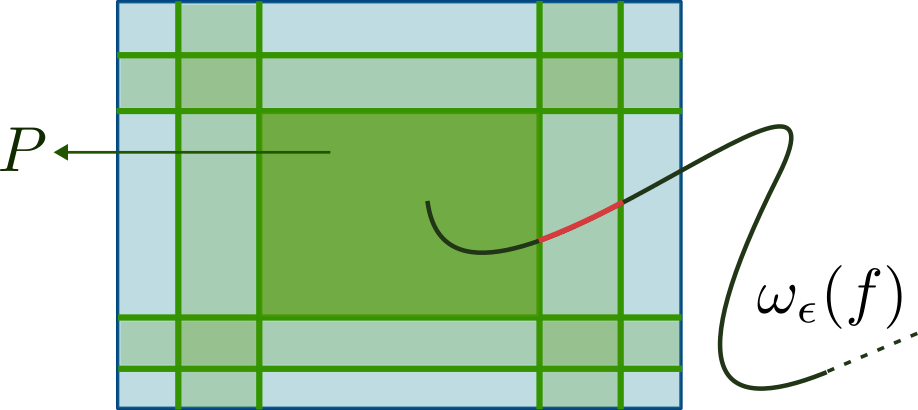}
		\caption{\centering If $\omega_{\epsilon}(f)$ intersects $P$, it must contain a vertical or horizontal continuum in a horizontal or vertical Markovian refinement, respectively. The figure shows in red the case where $\omega_{\epsilon}(f)$ contains a horizontal continuum in a vertical refinement.}
	\end{figure}

	By Lemma~\ref{lem:iterated-refinement-crossing}, a suitable backward or forward iterate of this crossing contains, respectively, a vertical or horizontal continuum of $R$. The same assertion for continua follows from the arc assertion by approximation and compactness. Invariance and Lemma~\ref{lem:crossings-generate-chaotic-sea} would then force the end continuum to contain $\mathcal S^s(R)$ or $\mathcal S^u(R)$. This contradicts Lemma~\ref{lem:chaotic-seas-accumulate-ends}, since the end continuum is closed and avoids a neighborhood of the opposite end. Thus all the end continua avoid $P$.
	
	By invariance, they also avoid the open set
	\[
	\mathcal U:=\bigcup_{j\in\Z}f^j(P).
	\]
	This set contains an essential simple closed curve. Indeed, choose an open disk $U\subset P$ containing the intersection of distinguished stable and unstable boundaries chosen above. Since $U$ meets both seas, Lemma~\ref{lem:backward-iterates-open-set-vertical-crossing} and its time-reversed version give a horizontal arc $C$ and a vertical arc $D$ of $R$, both contained in $\mathcal U$. The image of a lift of $C$ crosses two different translates of a lift of $D$. The corresponding portions of $f(C)$ and $D$ therefore form an essential loop in $\mathcal U$, which contains an essential simple closed curve $\eta$. Notice that $\eta$ is already contained in a finite union of iterates of $P$, by compactness.
	
	Every $\omega_\epsilon(f)$ is connected, contains the upper boundary circle and avoids $\eta$, so it lies above $\eta$. Choose $\epsilon_0>0$ with $S^1\times[0,\epsilon_0]$ below $\eta$. Then every $\omega_\epsilon(f)$ is contained in $S^1\times[\epsilon_0,1]$, and the nesting observation above gives
	\[
	\omega_\epsilon(f)=\omega_{\epsilon_0}(f)
	\qquad(0<\epsilon<\epsilon_0).
	\]
	The same argument at the lower end proves stabilization there. The two stabilized continua lie on opposite sides of $\eta$ and avoid it, so they are disjoint.
\end{proof}
Write $K_N=\omega_{\epsilon_0}(f)$ and $K_S=\omega^-_{\epsilon_0}(f)$, decreasing $\epsilon_0$ if necessary so that both families have stabilized.

\begin{lemma}
	\label{lem:mixed-region-properties}
	The region $\mathcal M:=\mathcal A\setminus(K_N\cup K_S)$ and the sets above satisfy the following properties.
	\begin{enumerate}
		\item Each of $K_N,K_S$ has connected complement in the closed annulus and is the largest compact invariant continuum containing its corresponding boundary circle and avoiding the other. Moreover, $\mathcal M$ is an invariant open essential subannulus of $\mathcal A$.
		\item There are sets $W^s(f,N),W^u(f,N),W^s(f,S),W^u(f,S)\subset\mathcal M$ whose points converge to the indicated end, forward or backward in time according to the superscript. Each set contains a compact continuum joining any prescribed neighborhoods of the two ends.
		\item The saturation $\mathcal U$ of $P$ satisfies
		\[
		\mathcal U\subset\mathcal M,
		\qquad
		\mathcal S^u(R)\cup\mathcal S^s(R)\subset\Cl(\mathcal U).
		\]
		Every number in the rotation interval of the chosen horseshoe is realized by a point of $\mathcal M$.
		\item The set $P$ contains two periodic points with different rotation numbers, whose full orbits lie in $\mathcal M$. Consequently, $\mathcal M$ is an $SN+NS$-mixed instability region.
	\end{enumerate}
\end{lemma}

\begin{proof}
	(1) The construction characterizes $K_N$ as the largest compact invariant continuum containing the upper boundary and avoiding the lower boundary; $K_S$ has the analogous characterization. This characterization implies that every homeomorphism commuting with the working map and preserving the ends preserves both $K_N$ and $K_S$. If an iterate or a finite cover was used, this applies to the lift of the original map and to the deck transformations. Consequently, $\mathcal M=\mathcal A\setminus(K_N\cup K_S)$ is preserved by these maps and descends to an invariant open subannulus of the original $\mathcal A$.
	
	Each of these continua has connected complement in the closed annulus. For example, fill the complementary components of $K_N$ other than the one containing the lower boundary. The resulting continuum is invariant, contains $K_N$, and still avoids a neighborhood of the lower boundary. By the definition of the stabilized set, it must equal $K_N$.
	
	We first remove the invariant set attached to the upper end and consider
	\[
	\mathcal A_{SN}:=\mathcal A\setminus K_N.
	\]
	This is an invariant open essential annulus.
	
	Reversing the roles of the ends, apply the same construction inside $\mathcal A_{SN}$. The invariant set removed in this second step is $K_S$. Indeed, $K_S$ is compact and disjoint from $K_N$, so it remains a compact invariant continuum attached to the lower boundary in the prime-ends compactification of $\mathcal A_{SN}$. Conversely, every such continuum avoiding the new upper boundary corresponds to a compact invariant continuum in the original closed annulus, containing its lower boundary and avoiding its upper boundary. By the definition of $K_S$, it is contained in $K_S$. Thus the second family also stabilizes, and the resulting subannulus is
	\[
	\mathcal M=\mathcal A_{SN}\setminus K_S
	=\mathcal A\setminus(K_N\cup K_S).
	\]
	
	\medskip
	
	(2) Each $B_\epsilon(f)$ is contained in $S^1\times[\epsilon,1]$ and intersects $S^1\times\{\epsilon\}$. For $\epsilon<\epsilon_0$, every point of
	\[
	B_\epsilon(f)\setminus K_N
	\]
	converges forward to the upper end of $\mathcal A_{SN}$. Since $\omega_\epsilon(f^{-1})=\omega_\epsilon(f)$, the same construction for $f^{-1}$ gives points converging backward to that same end.
	
	We use the notation
	\[
	W^s(f,N):=\bigcup_{0<\epsilon<\epsilon_0}
	\left(B_\epsilon(f)\setminus K_N\right),
	\qquad
	W^u(f,N):=\bigcup_{0<\epsilon<\epsilon_0}
	\left(B_\epsilon(f^{-1})\setminus K_N\right).
	\]
	
	Since $K_S$ is invariant and stays away from the upper end of $\mathcal A_{SN}$, neither $W^s(f,N)$ nor $W^u(f,N)$ can meet $K_S$. Thus both sets lie in $\mathcal M$, and their convergence to its upper end is preserved.
	
	Denote by $W^s(f,S)$ and $W^u(f,S)$ the sets obtained analogously by the second construction. We omit the dependence on $f$ whenever there is no ambiguity.
	
	Given neighborhoods $U_S$ and $U_N$ of the ends of $\mathcal M$, choose a compact annulus inside $\mathcal M$ with boundary curves in these neighborhoods. For sufficiently small $\epsilon$, each of the corresponding sets $B_\epsilon(f)$ and $B_\epsilon(f^{-1})$ crosses this annulus, so a connected component of its intersection with the annulus joins the two boundary curves. This component is compact and avoids the removed invariant sets, and therefore lies in the corresponding stable or unstable set. Applying this to both constructions gives the two mixed properties and, in particular, shows that the ends of $\mathcal M$ are Birkhoff-related.
	
	\medskip
	
	(3) There are two useful consequences of the barrier argument. First, the orbit of $P$ stays in $\mathcal M$, and
	\[
	\mathcal S^u(R)\cup\mathcal S^s(R)\subset\Cl(\mathcal U).
	\]
	Indeed, $\mathcal U$ is invariant and contains horizontal and vertical arcs of $R$, so Lemma~\ref{lem:crossings-generate-chaotic-sea} applies. The end continua avoid this open saturation, although they may meet its boundary.
	
	Second, the refinement levels defining $P$ can be increased. The resulting central regions are nested and all avoid $K_S\cup K_N$, by the same argument. Every intersection of distinguished stable and unstable boundaries whose two itineraries are not eventually $2$-periodic belongs to one of these central regions. For each number in the rotation interval of the horseshoe, choose such itineraries with that symbolic average. Their intersection gives a point in $\mathcal M$ with the prescribed rotation. Thus every number in the rotation interval of the chosen horseshoe is realized by a point of $\mathcal M$, with rotation numbers expressed relative to the original lift, using the conversion formulas in Subsection~\ref{subsec:horseshoe-finite-cover}.
	
	\medskip
	
	(4) Choose a horizontal refinement $B$ and a vertical refinement $V$ such that $B\cap V\subset P$. Every horizontal arc of $B$ contains a subarc crossing $V$. By Lemma~\ref{lem:iterated-refinement-crossing}, a suitable subarc is mapped to a horizontal crossing of $R$ after the iterates defining $V$. The two branches of the horseshoe give two new horizontal crossings of $R$ after one more iterate. Following the generating chain of $B$ from each of these crossings gives two returns to $B$ of the same length and with different displacements. In both cases, the initial subarcs lie in $B\cap V$. Applying the fixed-point argument used in Proposition~\ref{prop:crossing-realization} therefore gives a periodic point in $B\cap V\subset P$ for each return, and these points have different rotation numbers. Their full orbits remain in $\mathcal M$ by invariance. Together with the two mixed properties established above, this makes $\mathcal M$ an $SN+NS$-mixed instability region.
\end{proof}

We may now apply Theorem~\ref{thm:app-birkhoff-markov} to the prime-ends compactification of $\mathcal M$ to obtain a rotational horseshoe inside $\mathcal M$, considering its generating rectangle in the adapted finite cover when necessary.

\medskip

To prove that $\mathcal M$ is a Mather instability region, it remains to establish
\[
W^u(N)\cap W^s(S)\neq\emptyset,
\qquad
W^u(S)\cap W^s(N)\neq\emptyset.
\]
For this, we will use the compact continua supplied by Lemma~\ref{lem:mixed-region-properties}(2), together with the stable and unstable continua of the horseshoe contained in $\mathcal M$. We now prove Theorem B from the introduction, restated below.

\begin{thmsinnum}{B}
	\label{thm:mather-region-nonwandering}
	Let $f\in\Homeo_0(\A)$, and let $\mathcal A\subset\A$ be a bounded invariant open annulus whose ends are Birkhoff-related. If $\mathcal A$ contains two recurrent points with different rotation numbers, then it contains a Mather instability region $\mathcal M$.
\end{thmsinnum}

\begin{proof}
	We use the horseshoe to force a horizontal crossing by $W^u(N)$ and a vertical crossing by $W^s(S)$ in the same rectangle. Their intersection gives one connection; exchanging the ends gives the other.

	By Lemma~\ref{lem:mixed-region-properties}(4), the region $\mathcal M\subset\mathcal A$ constructed above is an $SN+NS$-mixed instability region and, in particular, a Birkhoff instability region. We use the rotational horseshoe inside $\mathcal M$ obtained immediately after that lemma by applying Theorem~\ref{thm:app-birkhoff-markov}.

	Passing to the iterate corresponding to the period of the horseshoe and to the adapted cover of Subsection~\ref{subsec:horseshoe-finite-cover}, we may assume that the lifted rectangle projects injectively to a rectangle $R\subset\mathcal M$ and that the horseshoe has period $1$. From this point on, $R$ denotes the generating rectangle of this new horseshoe inside $\mathcal M$. We retain the same notation for the resulting objects. Moreover, convergence to an end for a positive iterate is equivalent to convergence to that end for the original map, since the ends are fixed. The stable and unstable sets used below are the corresponding lifted sets, whose asymptotic properties persist for this iterate.
	
	Choose a past itinerary $\theta_-$ which is not eventually $2$-periodic, and let $X_{\theta_-}^{\alpha}$ be one of its unstable continua. Let $C$ be one of the horizontal boundary continua of $X_{\theta_-}^{\alpha}$. Recall that
	\[
	W^u(C)=\bigcup_{n\geq0}f^n(C_n),
	\]
	where each $C_n\subset R$ is a horizontal boundary continuum associated with the corresponding shifted past itinerary. Since $R\subset\mathcal M$ and $\mathcal M$ is invariant,
	\[
	W^u(C)\subset\mathcal M.
	\]
	
	Choose a lift $\widetilde C_1\subset\widetilde R$. By the Markovian construction, $F(\widetilde C_1)$ contains a horizontal crossing continuum in each translate of $\widetilde R$ corresponding to a symbol of the horseshoe. Since the branch displacements are consecutive and there are at least two symbols, we may choose
	\[
	\widetilde X_1\subset \widetilde R+(j,0),
	\qquad
	\widetilde X_2\subset \widetilde R+(j+1,0),
	\]
	both contained in $F(\widetilde C_1)$. Their projections $X_1,X_2\subset R$ are disjoint horizontal continua: otherwise $F(\widetilde R)$ would intersect a nontrivial translate of itself, contradicting the injectivity of the projection on $\widetilde R$.
	
	Set
	\[
	\widetilde\gamma:=F(\widetilde C_1),
	\qquad
	\gamma:=f(C_1).
	\]
	Thus $\gamma$ is a compact continuum contained in $W^u(C)$ and contains $X_1\cup X_2$. Denote by $R'_l$ a segment of $R_l$ joining $X_1$ to $X_2$, intersecting these continua only at its endpoints, and define $R'_r$ analogously.
	
	Both
	\[
	R'_l\cup\gamma
	\qquad\text{and}\qquad
	\gamma\cup R'_r
	\]
	are essential. Indeed, a lift of either side segment joins $\widetilde X_1$ to $\widetilde X_2-(1,0)$, and hence joins $\widetilde\gamma$ to $\widetilde\gamma-(1,0)$. Together with these two translates, it forms a connected set containing a point and its nontrivial deck translate. The same argument shows that $\gamma\cup Y$ is essential whenever $Y\subset R$ is a continuum joining $X_1$ to $X_2$.
	
	All these essential continua are contained in the fixed compact set $\gamma\cup R$. Choose neighborhoods of $S$ and $N$ on opposite sides of this compact set. By Lemma~\ref{lem:mixed-region-properties}(2), there exists a compact continuum
	\[
	\Gamma_N\subset W^u(N)
	\]
	intersecting both neighborhoods.
	
	Since every point of $W^u(C)$ has all sufficiently large backward iterates in $R$, whereas points in $W^u(N)$ converge to $N$ under backward iteration, we have
	\[
	W^u(N)\cap W^u(C)=\emptyset.
	\]
	In particular, $\Gamma_N\cap\gamma=\emptyset$. As the essential continua $R'_l\cup\gamma$ and $\gamma\cup R'_r$ separate the two chosen neighborhoods, $\Gamma_N$ must intersect each of them. Therefore,
	\[
	\Gamma_N\cap R'_l\neq\emptyset,
	\qquad
	\Gamma_N\cap R'_r\neq\emptyset.
	\]
	
	Moreover, for every continuum $Y\subset R$ joining $X_1$ to $X_2$, the essential set $\gamma\cup Y$ separates the same neighborhoods. Hence $\Gamma_N$ intersects $\gamma\cup Y$, and its disjointness from $\gamma$ gives
	\[
	\Gamma_N\cap Y\neq\emptyset.
	\]
	
	It follows that $\Gamma_N\cap R$ has a connected component joining $R_l$ to $R_r$. Indeed, otherwise, by compactness, in rectangle coordinates a sufficiently fine finite union of closed squares covering $\Gamma_N\cap R$ would have no connected component joining these two sides. Its complement would then contain an arc joining $R_u$ to $R_d$. A subarc joining $X_1$ to $X_2$ would give a continuum $Y$ disjoint from $\Gamma_N$, contradicting the preceding conclusion. The resulting component is compact. See Figure~\ref{Matherhorizontalint}.
	
	\begin{figure}[h!]
		\centering
		\includegraphics[width=140pt]{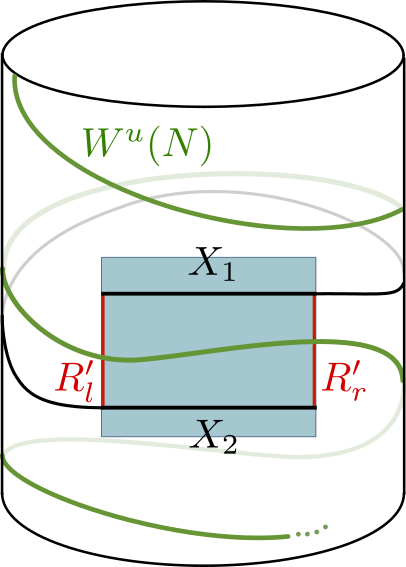}
		\caption{\centering The unstable set $W^u(N)$, represented in green, crosses the rectangle $R$, represented in blue, horizontally.}
		\label{Matherhorizontalint}
	\end{figure}
	
	For $W^s(S)$, use the compact continua supplied by Lemma~\ref{lem:mixed-region-properties}(2) and repeat the argument with a future itinerary which is not eventually $2$-periodic and the corresponding global stable set generated by a vertical boundary continuum. This gives a compact continuum in $W^s(S)\cap R$ joining $R_u$ to $R_d$. These two compact continua must intersect, and hence
	\[
	W^u(N)\cap W^s(S)\neq\emptyset.
	\]
	Any point $z_2$ in this intersection satisfies
	\[
	f^n(z_2)\to S\quad\text{as }n\to+\infty,
	\qquad
	f^n(z_2)\to N\quad\text{as }n\to-\infty.
	\]
	
	Exchanging the roles of the two ends and of the stable and unstable constructions, the same argument gives
	\[
	W^u(S)\cap W^s(N)\neq\emptyset.
	\]
	Thus there exists $z_1$ satisfying
	\[
	f^n(z_1)\to N\quad\text{as }n\to+\infty,
	\qquad
	f^n(z_1)\to S\quad\text{as }n\to-\infty.
	\]
	
	If a finite intermediate cover was required, project the points obtained above back to $\mathcal M$. Their convergence to the corresponding ends is preserved under this projection. If an iterate was used, the same convergence holds for the original homeomorphism, as noted above. Therefore $\mathcal M$ is a Mather instability region.
\end{proof}

\subsection{Realization in the chaotic sea}
\label{sec:realization-chaotic-sea}

We return to the non-wandering setting and assume that $\cI(R)$ is bounded. We first show that the region constructed in the preceding subsection retains the whole rotation set of $\cI(R)$. We will then apply the realization theorem of Conejeros and Tal and use the islands to place the realizing sets in the chaotic sea.

Apply the Mather construction to $\mathcal A=\cI(R)$, using the horseshoe that defines this region. The resulting Mather region is
\[
\cM=\cI(R)\setminus(K_S\cup K_N).
\]
Recall that $P$ is the central region used in the barrier argument and that $\mathcal U$ is its saturation. We consider all these sets in the original annulus and compute their rotation sets with the original lift $F$. If an iterate or a finite cover was used in the construction, take the saturation of the projected $P$ under the original map.

\begin{prop}
	\label{prop:mather-full-rotation-set}
	The Mather region $\cM$ satisfies
	\begin{equation}
		\label{eq:mather-full-rotation-set}
		\rho_{\cM}(F)=\rho_{\cI(R)}(F)=\rho_{\mathcal S(R)}(F).
	\end{equation}
\end{prop}

\begin{proof}
	Lemma~\ref{lem:mixed-region-properties}(3) gives
	\[
	\mathcal U\subset\cM\subset\cI(R),
	\qquad
	\mathcal S(R)\subset\Cl(\mathcal U).
	\]
	Using equation~\eqref{eq:rotation-set-closure}, we obtain
	\begin{equation}
		\label{eq:mather-rotation-inclusions}
		\rho_{\mathcal S(R)}(F)
		\subseteq\rho_{\mathcal U}(F)
		\subseteq\rho_{\cM}(F)
		\subseteq\rho_{\cI(R)}(F).
	\end{equation}
	The first and last sets are equal by Proposition~\ref{prop:rational-realization-chaotic-sea} and equation~\eqref{eq:rotation-set-closure}. Hence all the inclusions are equalities.
\end{proof}

Following the terminology used by Conejeros and Tal~\cite{Conejeros2019Applications}, an \emph{Aubry--Mather set with rotation number $\alpha$} is a nonempty compact $f$-invariant set $Q_\alpha$ such that
\[
\lim_{n\to\infty}
\frac{\pr_1(F^n(\widetilde x)-\widetilde x)}{n}=\alpha
\]
for every $x\in Q_\alpha$ and every lift $\widetilde x$ of $x$.

For $n\in\Z\setminus\{0\}$, let $\phi^n:\A\to\R$ be the function
\[
\phi^n(x)=\frac{\pr_1(F^n(\widetilde x)-\widetilde x)}{n},
\]
where $\widetilde x$ is any lift of $x$. The value does not depend on the chosen lift.

\begin{lemma}
	\label{lem:aubry-mather-rotation-averages}
	Let $Q_\alpha$ be an Aubry--Mather set with rotation number $\alpha$. Then the following properties hold.
	\begin{enumerate}
		\item Every $f$-invariant probability measure supported on $Q_\alpha$ has rotation number $\alpha$.
		\item The functions $\phi^n$ converge uniformly on $Q_\alpha$ to the constant function $\alpha$, both as $n\to+\infty$ and as $n\to-\infty$. In particular, $\rho_{Q_\alpha}(F)=\{\alpha\}$.
		\item Every point whose forward orbit approaches $Q_\alpha$ has forward rotation number $\alpha$. Every point whose backward orbit approaches $Q_\alpha$ has backward rotation number $\alpha$.
	\end{enumerate}
\end{lemma}

\begin{proof}
	Apply Birkhoff's ergodic theorem to $\phi^1$, the horizontal displacement in one iterate. For an ergodic measure supported on $Q_\alpha$, almost every point has the rotation number of the measure, which must therefore be $\alpha$. By ergodic decomposition, every invariant probability measure supported on $Q_\alpha$ has rotation number $\alpha$.
	
	The uniform convergence as $n\to+\infty$ follows from \cite[Lemma~2.16]{Conejeros2019Applications}. For $n\geq1$, we have $\phi^{-n}(x)=\phi^n(f^{-n}(x))$. Since $f^{-n}(x)\in Q_\alpha$ whenever $x\in Q_\alpha$, the same estimate gives uniform convergence as $n\to-\infty$.
	
	If a forward orbit approaches $Q_\alpha$, every weak limit of its empirical measures is invariant and supported on $Q_\alpha$. These limit measures all have rotation number $\alpha$, so the orbit has forward rotation number $\alpha$. The backward statement follows in the same way.
\end{proof}

Conejeros and Tal prove that every rotation number of a homeomorphism of the closed annulus whose interior is an $SN$-mixed region is realized by such a set~\cite[Proposition~6.1]{Conejeros2019Applications}. We apply this result to $\cM$, which is an $SN+NS$-mixed region by Lemma~\ref{lem:mixed-region-properties}(4), by compactifying its ends by prime ends. We must check that all the desired rotations remain available after compactification. If a realizing set meets an added boundary circle, we must obtain a realization on the corresponding boundary continuum in the original annulus. The following consequence of the non-wandering hypothesis provides the boundary information needed for both steps.

\begin{lemma}
	\label{lem:realization-prime-ends-boundary}
	Let $f\in\Homeo_{0,\mathrm{nw}}(\A)$, let $V$ be a bounded invariant open essential annulus, and let $\cE$ be a boundary component of $V$ with prime-ends rotation number $r$, computed using the lift compatible with $F$. If $r$ is rational, every periodic orbit in $\cE$ has rotation number $r$. If $r$ is irrational, $\cE$ is an Aubry--Mather set with rotation number $r$: every point of $\cE$ has a well-defined rotation number equal to $r$.
\end{lemma}

\begin{proof}
	Compactify the two ends of $\A$ by points and extend $f$ by fixing them. On the resulting sphere, let $D$ be the component of the complement of $\cE$ containing $V$. It is an invariant open topological disk with boundary $\cE$, and its closure avoids one of the added points. The extended map is non-wandering, and the prime-ends dynamics at $\cE$ is unchanged. We can therefore work on the sphere or on the plane obtained by removing that point. The same construction applies in finite annular covers.
	
	Theorem~B of Koropecki, Le Calvez and Nassiri~\cite{Koropecki_2015} states that a non-wandering homeomorphism of the plane with nonzero prime-ends rotation number modulo $\Z$ has no fixed points on the boundary of its invariant open disk. Let $x\in\cE$ be a periodic point of period $q$, and choose a lift $\widetilde x$. There is an integer $p$ such that
	\[
	F^q(\widetilde{x})=\widetilde{x}+(p,0).
	\]
	Thus $x$ has rotation number $p/q$, and $T_{-p}\circ F^q$ fixes $\widetilde x$. Apply this result to the map induced by $T_{-p}\circ F^q$ on the finite cover of degree $m$, where $m>|qr-p|$. This map is non-wandering by \cite[Lemma~5.9]{fenleypotrie}, has a fixed point on the corresponding boundary, and has prime-ends rotation number $(qr-p)/m$ modulo $\Z$. Theorem~B of~\cite{Koropecki_2015} therefore forces this number to be an integer. Our choice of $m$ implies that it is zero, and hence $p/q=r$.
	
	Suppose now that $r$ is irrational. Since $D$ is not dense in the sphere, case~(ii) of Theorem~A in~\cite{Koropecki_2015} is excluded. Case~(i) gives that $\cE$ is an annular continuum without periodic points. The observation immediately following that theorem states that every invariant probability measure supported on $\cE$ has the same rotation number as the prime ends. With the compatible lifts, this number is $r$.
	
	We use \cite[Lemma~2.16]{Conejeros2019Applications}, which states that if every invariant ergodic probability measure supported on a compact invariant set has the same rotation number, then the rotation averages converge uniformly to that number. Applied to $\cE$, this gives uniform convergence of the functions $\phi^n$ to $r$ on $\cE$ as $n\to+\infty$. In particular, every point of $\cE$ has rotation number $r$, so $\cE$ is an Aubry--Mather set with rotation number $r$.
\end{proof}

We continue to assume that $f\in\Homeo_{0,\mathrm{nw}}(\A)$ admits a rotational horseshoe with generating rectangle $R$ and that $\cI(R)$ is bounded. Recall that $\cM\subset\cI(R)$ is the Mather instability region constructed in the preceding subsection. We can now prove Theorem C from the introduction, which we restate below.

\begin{thmsinnum}{C}
	\label{prop:realization-chaotic-sea}
	\label{thm:realization-instability-region}
	Every number in $\rho_{\mathcal S(R)}(F)$ is realized by an Aubry--Mather set contained in $\mathcal S(R)$. For rational numbers, this set can be chosen to be a periodic orbit.
\end{thmsinnum}

\begin{proof}
	The rational assertion was proved in Proposition~\ref{prop:rational-realization-chaotic-sea}. For an irrational number, we first obtain a compact realization using the Mather region. We then intersect it with the sea: if that intersection were empty, the compact set would lie in periodic islands and would have rational rotation.
	
	Let $\cM^{\mathrm{pe}}$ be the prime-ends compactification of $\cM$, let $f^{\mathrm{pe}}$ be the extended homeomorphism, and let $F^{\mathrm{pe}}$ be its lift compatible with $F$. We first check that its rotation set contains $\rho_{\mathcal S(R)}(F)$, so that we do not lose any of the rotations we wish to realize when passing to this mixed region.  By Proposition~\ref{prop:rational-realization-chaotic-sea}, every rational number in this interval is realized by a periodic orbit in $\mathcal S(R)$. As established in Lemma~\ref{lem:mixed-region-properties}(3), the saturation set $\mathcal U$ is contained in $\cM$ and its closure contains the chaotic sea. Thus
	\[
	\mathcal S(R)\subset\Cl(\mathcal U)\subset\Cl(\cM).
	\]
	A realizing periodic orbit therefore lies either in $\cM$ or in one of its two boundary continua. By Lemma~\ref{lem:realization-prime-ends-boundary}, the second possibility occurs only at the corresponding prime-ends rotation number. Thus, except possibly for these two values, every rational number in $\rho_{\mathcal S(R)}(F)$ is realized in $\cM$. As the interiors are identified, it is preserved the displacement of each periodic orbit. Since $\rho_{\mathcal S(R)}(F)$ is a nondegenerate interval, its rational numbers remain dense after excluding these two values. As the rotation set of $F^{\mathrm{pe}}$ is closed, we have
	\[
	\rho_{\mathcal S(R)}(F)
	\subseteq\rho_{\cM^{\mathrm{pe}}}(F^{\mathrm{pe}}).
	\]
	
	Now let $\alpha\in\rho_{\mathcal S(R)}(F)$ be irrational. Apply \cite[Proposition~6.1]{Conejeros2019Applications} to $f^{\mathrm{pe}}$ and obtain a compact invariant set realizing $\alpha$. If this set lies in the interior, the natural identification with $\cM$ gives a compact invariant set $Q_\alpha\subset\cM$ with the same rotation number. If the realizing set meets an added boundary circle, then $\alpha$ is its prime-ends rotation number. Lemma~\ref{lem:realization-prime-ends-boundary} gives instead an Aubry--Mather set $Q_\alpha$ on the corresponding boundary continuum in $\Cl(\cI(R))$.
	
	It remains to localize the realization in the sea. Suppose that
	\[
	Q_\alpha\cap\mathcal S(R)=\emptyset.
	\]
	Then $Q_\alpha$ is contained in the union of the islands. Since $Q_\alpha$ is compact, it is covered by finitely many islands. Let $D$ be one of them and let $N$ be its period. Since the islands are pairwise disjoint and finitely many of them cover $Q_\alpha$, the set
	\[
	K:=Q_\alpha\cap D
	\]
	is a nonempty compact subset of $Q_\alpha$. Moreover, since $Q_\alpha$ is $f$-invariant and $D$ has period $N$, the set $K$ is $f^N$-invariant.
	
	Choose a lift $\widetilde D$ and let $p\in\Z$ satisfy
	\[
	F^N(\widetilde D)=\widetilde D+(p,0).
	\]
	Then $G=F^N-(p,0)$ preserves $\widetilde D$ and the compact lift $\widetilde K\subset\widetilde D$ of $K$. Thus the displacements of $G^n$ on $\widetilde K$ stay bounded, and every point of $K$ has rotation number $p/N$ with respect to $F$. On the other hand, $K\subset Q_\alpha$, and hence every point of $K$ has rotation number $\alpha$. Thus $\alpha=p/N$, contradicting its irrationality.
	
	It follows that $Q_\alpha\cap\mathcal S(R)\neq\emptyset$. This intersection is a nonempty compact invariant set, and every one of its points has rotation number $\alpha$. It is therefore an Aubry--Mather set contained in the chaotic sea.
\end{proof}

For the connecting-orbit construction, we will use compact realizations contained in $\cM$. Denote the rotation numbers of the lower and upper boundary circles of $\cM^{\mathrm{pe}}$ by $r_{\cM}^{S}$ and $r_{\cM}^{N}$, respectively.

\begin{cor}
	\label{cor:irrational-realization-mather-sea}
	Every number
	\[
	\alpha\in\rho_{\mathcal S(R)}(F)
	\setminus\{r_{\cM}^{S},r_{\cM}^{N}\}
	\]
	is realized by an Aubry--Mather set contained in $\cM\cap\mathcal S(R)$. For rational numbers, this set can be chosen to be a periodic orbit.
\end{cor}

\begin{proof}
	If $\alpha$ is rational, Proposition~\ref{prop:rational-realization-chaotic-sea} gives a periodic orbit realizing $\alpha$ in $\mathcal S(R)\subset\Cl(\cM)$. Since $\alpha$ differs from both prime-ends rotation numbers, Lemma~\ref{lem:realization-prime-ends-boundary} excludes either boundary continuum of $\cM$. Thus this periodic orbit is contained in $\cM\cap\mathcal S(R)$.
	
	If $\alpha$ is irrational, the realizing compact set in the preceding proof cannot meet either boundary circle of $\cM^{\mathrm{pe}}$, since $\alpha$ differs from both prime-ends rotation numbers. The interior identification therefore gives an Aubry--Mather set $Q_\alpha\subset\cM$. The same island argument shows that $Q_\alpha\cap\mathcal S(R)$ is nonempty, and this intersection is the required set.
\end{proof}

For a rational rotation equal to $r_{\cM}^{S}$ or $r_{\cM}^{N}$, the construction below applies whenever a compact realization in $\cM\cap\mathcal S(R)$ has been chosen.

\subsection{Connecting orbits between Aubry--Mather sets}
\label{sec:connecting-orbits}

We now use the stable and unstable structures of the chaotic sea to obtain connections between compact sets realizing prescribed rotations. This is motivated by Mather's connecting-orbit results in the twist setting; see \cite[Introduction, Theorem~A]{MatherConnectingOrbits}. We first extend each realizing set by the invariant components attached to it. The long stable and unstable continua will converge to this extension, and the central region used in the Mather construction will force them to cross.

Throughout this subsection, let $f\in\Homeo_{0,\mathrm{nw}}(\A)$ and assume that $\cI=\cI(R_0)$ is bounded. The notation $R_0$ serves only to identify the original chaotic sea $\mathcal S(R_0)$ and its associated instability region $\cI$.

Let $\mathcal M\subset\cI$ be the Mather region constructed above. For the rectangular arguments below, we use the horseshoe already obtained inside $\mathcal M$, and denote its generating rectangle by $R\subset\mathcal M$. We first assume that this horseshoe has period $1$ and that no finite cover is needed. The general case is treated after the proof of Theorem D. The central region $P$ used below is constructed from the refinements of this rectangle $R$, following the barrier argument of Lemma~\ref{lem:mixed-region-stabilization}.

Fix an Aubry--Mather set
\[
Q_\alpha\subset\mathcal S(R_0)\cap\mathcal M
\]
with rotation number $\alpha$. Corollary~\ref{cor:irrational-realization-mather-sea} supplies these sets for every rotation number of $\mathcal S(R_0)$ except possibly the two prime-ends rotation numbers of $\mathcal M$. For rational numbers, the realizing set can be chosen to be a periodic orbit. At either prime-ends rotation number, the construction also applies whenever such a compact realization has been chosen.

Let $\widehat{\cI}$ be the prime-ends compactification of $\cI$, identified with $S^1\times[0,1]$. We continue to write $f$ for the extended map. Recall that
\[
\mathcal M=\cI\setminus(K_S\cup K_N).
\]
All rotation numbers are computed with the original lift $F$. By Lemma~\ref{lem:mixed-region-properties}(1), $K_N$ is the largest compact invariant continuum containing the upper boundary circle and avoiding the lower one; $K_S$ has the analogous property.

To obtain continua extending towards the lower end, we use the band
\[
A_\epsilon^S=S^1\times[\epsilon,1],
\]
with $\epsilon$ sufficiently small that $Q_\alpha\subset S^1\times(\epsilon,1-\epsilon)$. Define $B_\epsilon^{s,S}(Q_\alpha)$ as the union of the components of
\[
\bigcap_{n\geq0}f^{-n}(A_\epsilon^S)
\]
which meet $Q_\alpha$. Define $B_\epsilon^{u,S}(Q_\alpha)$ in the same way, using $f^{-1}$ instead of $f$. For the upper end, use $A_\epsilon^N=S^1\times[0,1-\epsilon]$ and denote the corresponding sets by $B_\epsilon^{s,N}(Q_\alpha)$ and $B_\epsilon^{u,N}(Q_\alpha)$. We omit $Q_\alpha$ when it is fixed.

The superscripts have the following meaning:
\begin{center}
	\renewcommand{\arraystretch}{1.3}
	\begin{tabular}{ccc}
		\hline
		Set & Time direction & Direction of extension \\
		\hline
		$B_\epsilon^{s,S}(Q_\alpha)$ & Forward & Towards the lower end $S$ \\
		$B_\epsilon^{s,N}(Q_\alpha)$ & Forward & Towards the upper end $N$ \\
		$B_\epsilon^{u,S}(Q_\alpha)$ & Backward & Towards the lower end $S$ \\
		$B_\epsilon^{u,N}(Q_\alpha)$ & Backward & Towards the upper end $N$ \\
		\hline
	\end{tabular}
\end{center}

The last column describes the direction in which the continua extend as $\epsilon\to0$. Each band has only one boundary circle in the interior of $\widehat{\cI}$, which is the circle reached by the first-exit construction. The next lemma shows that the selected components remain inside $\mathcal M$.

\begin{lemma}
	\label{lem:long-stable-unstable-continua}
	The set $B_\epsilon^{s,S}$ is a compact subset of $\mathcal M$ containing $Q_\alpha$, and
	\[
	f(B_\epsilon^{s,S})\subset B_\epsilon^{s,S}.
	\]
	It contains a continuum meeting both $Q_\alpha$ and $S^1\times\{\epsilon\}$, and every point of $B_\epsilon^{s,S}$ has forward rotation number $\alpha$.
	
	The analogous assertions hold for $B_\epsilon^{s,N}$, with $S^1\times\{1-\epsilon\}$ in place of $S^1\times\{\epsilon\}$, and for the unstable sets after reversing time.
\end{lemma}

\begin{proof}
	Write $B=B_\epsilon^{s,S}$ and
	\[
	X=\bigcap_{n\geq0}f^{-n}(A_\epsilon^S).
	\]
	We first check compactness and invariance, then exclude the removed end sets, and finally construct the required long continuum.
	
\begin{figure}[h!]
	\centering
	\hspace*{-20pt}
	\includegraphics[width=180pt]{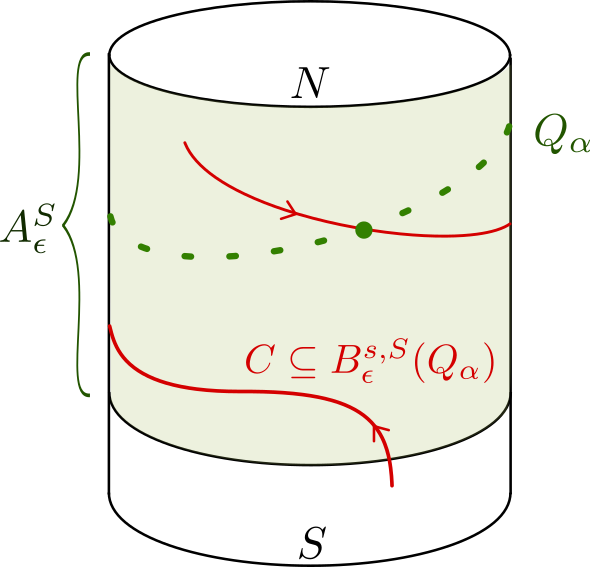}
	\caption{\centering There exists a connected component $C$ of $B_{\epsilon}^{s,S}(Q_{\alpha})$ joining $S^1\times\{\epsilon\}$ to $Q_{\alpha}$.}
\end{figure}
	
	The union $B$ of the components of $X$ meeting $Q_\alpha$ is compact. Indeed, if $z_j\to z$ with $z_j$ in selected components $C_j$, a Hausdorff limit of a subsequence of the $C_j$ is a continuum in $X$ containing $z$ and meeting $Q_\alpha$. Now take an arbitrary $z\in B$ and let $C$ be the component of $X$ containing $z$. Then $f(C)$ is connected, lies in $X$, and meets $Q_\alpha$, since $C$ meets $Q_\alpha$ and $f(Q_\alpha)=Q_\alpha$. Thus $f(B)\subset B$, and clearly $Q_\alpha\subset B$.
	
	No selected component can meet the upper boundary circle. Otherwise it would be the component $B_\epsilon(f)$ associated with that end in the Mather construction. Its points have their forward limit sets in $\omega_\epsilon(f)\subset K_N$. A point in its intersection with $Q_\alpha$ would then have a nonempty forward limit set in $Q_\alpha\cap K_N$, which is empty. Since $B$ also avoids the lower boundary, it is compactly contained in $\cI$.
	
	We next show that $B$ avoids $K_N$ and $K_S$. Consider its invariant part
	\[
	L=\bigcap_{n\geq0}f^n(B).
	\]
	It contains $Q_\alpha$, and every component of $L$ meets $Q_\alpha$. To see this, for $z\in L$ take the component $C_n$ of $f^n(B)$ containing $z$. These continua are nested, and each meets $Q_\alpha$, since the components of $f^n(B)$ are the images of the selected components of $B$. Their intersection is a continuum in $L$ containing $z$ and meeting $Q_\alpha$.
	
	Suppose that a component $C$ of $L$ meets $K_N$. Then
	\[
	K_N\cup\Cl\left(\bigcup_{j\in\Z}f^j(C)\right)
	\]
	is a compact invariant continuum containing the upper boundary and a point of $Q_\alpha$. It avoids the lower boundary, since all iterates of $C$ lie in the compact set $L\subset\cI$. This contradicts the maximality of $K_N$  in Lemma~\ref{lem:mixed-region-properties}(1). The same argument applies to $K_S$, so $L\subset\mathcal M$.
	
	Every point of $B$ has its forward limit set in $L$, because the compact sets $f^n(B)$ decrease to $L$. A point of $B\cap K_N$ or $B\cap K_S$ would therefore have a nonempty forward limit set in $L\cap K_N$ or $L\cap K_S$. Both intersections are empty. Thus $B\subset\mathcal M$.
	
	Every component of $B$ is inessential. Otherwise, all forward iterates of an essential component would remain in the fixed compact set $B\subset\cI$. Neighborhoods of the two ends chosen below and above $B$ could then never meet under forward iteration, contradicting the Birkhoff instability property.
	
	The horizontal diameters of the lifts of these components are uniformly bounded. Otherwise, components with unbounded lift diameters would have a subsequence converging to a continuum in $B$. This limit lies in an inessential component, and hence in the interior of a closed topological disk in $\cI$. All sufficiently late components of the subsequence lie in that disk, contradicting the unbounded lift diameters.
	
	For $z\in C\subset B$, choose $x\in C\cap Q_\alpha$ and lifts in the same lift of $C$. Since $f^n(C)$ lies in a component of $B$ for every $n\geq0$, the difference between the horizontal displacements of $z$ and $x$ is bounded independently of $z$ and $n$.By Lemma~\ref{lem:aubry-mather-rotation-averages}(2), the rotation averages on $Q_\alpha$ converge uniformly to $\alpha$. The same is therefore true on $B$.
	
	It remains to reach $S^1\times\{\epsilon\}$. Fix $x\in Q_\alpha$, and choose closed disks $D_j\subset S^1\times(\epsilon,1)$ containing $x$ in their interiors and shrinking to $x$. Since $\mathcal S(R_0)$ accumulates on the lower end of $\cI(R_0)$, there is an open set $V\subset S^1\times(0,\epsilon)$ meeting this sea. External topological mixing, Proposition~\ref{prop:chaotic-sea-external-mixing}, implies that some backward iterate of each $D_j$ meets $V$. Let
	\[
	N_j=\min\{n\geq1:f^{-n}(D_j)\not\subset S^1\times(\epsilon,1)\}.
	\]
	Since the orbit of $x$ lies in $Q_\alpha\subset S^1\times(\epsilon,1)$, we have $N_j\to\infty$.
	
	Inside $f^{-N_j}(D_j)$, choose an arc from $f^{-N_j}(x)$ to its first intersection with $S^1\times\{\epsilon\}$, and denote it by $\Gamma_j$. This intersection must occur, since each finite iterate of $D_j$ stays inside $\cI$ and cannot meet the added upper boundary circle. By the choice of $N_j$,
	\[
	f^k(\Gamma_j)\subset A_\epsilon^S
	\qquad(0\leq k\leq N_j).
	\]
	A Hausdorff limit in $\widehat{\cI}$ is a continuum in $X$ meeting both $Q_\alpha$ and $S^1\times\{\epsilon\}$. Its component is selected, so it lies in $B$.
	
	Exchanging the ends proves the statement for $B_\epsilon^{s,N}$. Applying these arguments to $f^{-1}$ proves the unstable assertions, with backward rotation written as
	\[
	\lim_{n\to\infty}
	\frac{\pr_1(F^{-n}(\widetilde z)-\widetilde z)}{-n}=\alpha.
	\]
\end{proof}

As $\epsilon$ decreases, these continua reach arbitrarily small neighborhoods of the corresponding ends of $\mathcal M$. Indeed, a compact essential subannulus of $\mathcal M$ is compactly contained in $\cI$; the circles at heights $\epsilon$ and $1-\epsilon$ lie on its lower and upper sides for sufficiently small $\epsilon$.

We now show that the invariant parts of the four constructions agree. Define
\[
Q_{\alpha,\epsilon}^{S}
:=\bigcap_{n\geq0}f^n\bigl(B_\epsilon^{s,S}(Q_\alpha)\bigr),
\]
and define $Q_{\alpha,\epsilon}^{N}$ analogously using $B_\epsilon^{s,N}$. The component argument in the preceding proof shows that $Q_{\alpha,\epsilon}^{S}$ is precisely the union of the components of
\[
\bigcap_{j\in\Z}f^{-j}(A_\epsilon^S)
\]
which meet $Q_\alpha$. Indeed, each component of $Q_{\alpha,\epsilon}^{S}$ meets $Q_\alpha$. Conversely, if a component $C$ of the displayed invariant set meets $Q_\alpha$, then $f^{-n}(C)$ is in the forward trapped set and meets $Q_\alpha$ for every $n\geq0$. Thus $C\subset f^n(B_\epsilon^{s,S})$ for every $n$.

This description is unchanged by time reversal, so
\begin{equation}
	\label{eq:invariant-extension-time-symmetry}
	Q_{\alpha,\epsilon}^{S}
	=\bigcap_{n\geq0}f^{-n}\bigl(B_\epsilon^{u,S}(Q_\alpha)\bigr).
\end{equation}
The same holds at the upper end. Both families consist of compact invariant subsets of $\mathcal M$ realizing $\alpha$, and increase as $\epsilon$ decreases. Every component of each set meets $Q_\alpha$.

The long sets $B_\epsilon^{s,S}$ continue to reach towards the lower end as $\epsilon$ decreases. Their invariant parts, however, will stabilize. The idea is to show that these invariant parts all remain in a fixed compact subannulus. Otherwise, a limit of their components would give a continuum meeting both $Q_\alpha$ and an end. The barrier from the Mather construction would force this continuum into $K_S$ or $K_N$, contradicting $Q_\alpha\subset\mathcal M$.

\medskip

Recall that the central region $P\subset\Interior(R)$ is surrounded by two horizontal and two vertical refinement rectangles. A continuum meeting $P$ and the complement of $R$ crosses one of these rectangles; by Lemma~\ref{lem:iterated-refinement-crossing}, one of its iterates contains a horizontal or vertical continuum of $R$. This is the argument used in Lemma~\ref{lem:mixed-region-stabilization}, including the passage from arcs to continua.

Recall that
\[
\mathcal U=\bigcup_{j\in\Z}f^j(P)
\]
is invariant and contains an essential simple closed curve $\eta$. Thus, if a continuum avoids $\mathcal U$, all its iterates also avoid $\mathcal U$, and in particular avoid $\eta$. Recall also that $\widehat{\cI}$ is the prime-ends compactification of $\cI$, identified with $S^1\times[0,1]$. Using the characterization of $K_S$ and $K_N$ in Lemma~\ref{lem:mixed-region-properties}(1), we obtain the following corollary.

\begin{cor}
	\label{cor:end-continua-outside-saturation}
	Let $C\subset\widehat{\cI}\setminus\mathcal U$ be a continuum. If $C$ meets the lower boundary circle, then $C\subset K_S$. If it meets the upper boundary circle, then $C\subset K_N$. 
\end{cor}

\begin{proof}
	Suppose that $C$ meets the lower boundary circle. For every $j\in\Z$, the continuum $f^j(C)$ also meets that circle and avoids $\eta$, so it lies below $\eta$. Therefore
	\[
	\bigl(S^1\times\{0\}\bigr)\cup
	\Cl_{\widehat{\cI}}\left(\bigcup_{j\in\Z}f^j(C)\right)
	\]
	is a compact invariant continuum containing the lower boundary circle and avoiding the upper one. It is connected because each $f^j(C)$ meets the lower boundary circle. By Lemma~\ref{lem:mixed-region-properties}(1), $K_S$ is the largest compact invariant continuum containing the lower boundary circle and avoiding the upper one. Hence the displayed set is contained in $K_S$, and so is $C$. The upper-boundary case is analogous.
\end{proof}

Recall that $Q_\alpha\subset\mathcal M$ is the Aubry--Mather set fixed at the beginning of this subsection. Since $\mathcal M$ is disjoint from $K_S\cup K_N$, the corollary implies that a continuum avoiding $\mathcal U$ and meeting either boundary circle cannot meet $Q_\alpha$.

\begin{prop}
	\label{prop:invariant-extension-qalpha}
	The families $Q_{\alpha,\epsilon}^{S}$ and $Q_{\alpha,\epsilon}^{N}$ stabilize as $\epsilon\to0$ at the same Aubry--Mather set $\widehat Q_\alpha\subset\mathcal M$, with rotation number $\alpha$.
	
	The set $\widehat Q_\alpha$ is the largest compact invariant subset of $\cI$ containing $Q_\alpha$ whose components all meet $Q_\alpha$.
\end{prop}

\begin{proof}
	We prove stabilization for $Q_{\alpha,\epsilon}^{S}$. First, suppose that all these sets remain in a fixed compact subannulus of $\cI$, and choose $\epsilon_0>0$ so small that this subannulus is contained in $A_{\epsilon_0}^{S}$. For $0<\epsilon<\epsilon_0$, invariance gives
	\[
	Q_{\alpha,\epsilon}^{S}\subset
	\bigcap_{j\in\Z}f^{-j}(A_{\epsilon_0}^{S}),
	\]
	since the whole orbit of each point stays in $Q_{\alpha,\epsilon}^{S}$ and hence in $A_{\epsilon_0}^{S}$. Each component of $Q_{\alpha,\epsilon}^{S}$ is therefore contained in a component of the displayed set. Since it meets $Q_\alpha$, that component was already selected in the definition of $Q_{\alpha,\epsilon_0}^{S}$. Thus
	\[
	Q_{\alpha,\epsilon}^{S}\subset Q_{\alpha,\epsilon_0}^{S}.
	\]
	The reverse inclusion follows from monotonicity. This proves stabilization whenever there is a common compact subannulus containing the family.
	
	It remains to show that the components cannot approach the ends. For each fixed $\epsilon$, no component of $Q_{\alpha,\epsilon}^{S}$ can meet both $P$ and the complement of $R$. Otherwise, the barrier property gives an iterate containing a horizontal or vertical continuum of $R$. Invariance and Lemma~\ref{lem:crossings-generate-chaotic-sea} would then force $Q_{\alpha,\epsilon}^{S}$ to contain one of the chaotic seas. This contradicts its compact containment in $\cI$, since those seas accumulate on both ends by Lemma~\ref{lem:chaotic-seas-accumulate-ends}.
	
	Suppose now that the family is not contained in any fixed compact subannulus. We can then choose $\epsilon_j\to0$ and components $C_j$ of $Q_{\alpha,\epsilon_j}^{S}$ containing points approaching a boundary circle of $\widehat{\cI}$. Consider first the lower circle. Passing to a subsequence, the $C_j$ converge in the Hausdorff topology to a continuum $C$ meeting that circle. Since every $C_j$ meets the compact set $Q_\alpha$, we also have $C\cap Q_\alpha\neq\varnothing$.
	
	We show that this hypothetical continuum and all its iterates avoid $P$. Fix $k\in\Z$. The continuum $f^k(C)$ still meets the lower circle, which lies outside $R$. If it also met the open set $P$, then $f^k(C_j)$ would meet both $P$ and the complement of $R$ for all sufficiently large $j$. But $f^k(C_j)$ is a component of the same invariant set $Q_{\alpha,\epsilon_j}^{S}$, contradicting the preceding paragraph. Thus every iterate of $C$ avoids $P$, and consequently
	\[
	C\cap\mathcal U=\varnothing.
	\]
	By Corollary~\ref{cor:end-continua-outside-saturation}, $C\subset K_S$. This is impossible, since $C$ meets $Q_\alpha$ and $Q_\alpha\cap K_S=\varnothing$. If the components approach the upper circle, the same argument places their limit in $K_N$ and gives the same contradiction.
	
	The family therefore remains in a fixed compact subannulus, and the first paragraph proves stabilization. The same proof applies to $Q_{\alpha,\epsilon}^{N}$.
	
	The two stabilized sets coincide: each is compact and invariant, has all its components meeting $Q_\alpha$, and lies in a sufficiently large band used for the other construction. Each is therefore contained in the other. Denote their common value by $\widehat Q_\alpha$.
	
	More generally, any compact invariant set in $\cI$ containing $Q_\alpha$ and whose components all meet $Q_\alpha$ lies in some $A_\epsilon^S$. Each of its components is contained in a selected component of the full invariant set of that band, and hence in $\widehat Q_\alpha$. This proves maximality. The other assertions follow from the corresponding properties of $Q_{\alpha,\epsilon}^{S}$.
\end{proof}

We call $\widehat Q_\alpha$ the \emph{invariant extension} of $Q_\alpha$. Stabilization and~\eqref{eq:invariant-extension-time-symmetry} give, for all sufficiently small $\epsilon$,
\begin{equation}
	\label{eq:invariant-extension-qalpha}
	\widehat Q_\alpha
	=\bigcap_{n\geq0}f^n(B_\epsilon^{s,S})
	=\bigcap_{n\geq0}f^{-n}(B_\epsilon^{u,S}),
\end{equation}
and the same equalities hold with $N$ in place of $S$. The decreasing compact sets in these intersections eventually lie in every neighborhood of $\widehat Q_\alpha$. Thus points of the stable sets converge forward to this extension, and points of the unstable sets converge backward to it. The sets $B_\epsilon^{s,S}$ themselves do not stabilize: they continue to reach the circles at height $\epsilon$. The same applies to the other three families.

For a compact invariant set $Q\subset\mathcal M$, write
\[
\begin{aligned}
	W^s(Q)&=\{z\in\mathcal M:\operatorname{dist}(f^n(z),Q)\to0\},\\
	W^u(Q)&=\{z\in\mathcal M:\operatorname{dist}(f^{-n}(z),Q)\to0\}.
\end{aligned}
\]
Both sets are invariant. By Lemma~\ref{lem:aubry-mather-rotation-averages}(3), every point of $W^s(\widehat Q_\alpha)$ has forward rotation $\alpha$, and every point of $W^u(\widehat Q_\alpha)$ has backward rotation $\alpha$.

We can now obtain the connections in Theorem D, restated below. The stable set must cross $R$ vertically and the unstable set horizontally. To force these crossings, we again use the long continua and $P$: avoiding both crossing directions would place their Hausdorff limits in an end set, contradicting that they meet $Q_\alpha$. Different rotations rule out the wrong crossing direction. This argument does not require joining the branches through $Q_\alpha$.

\begin{thmsinnum}{D}
	\label{thm:connecting-invariant-extensions}
	Let $Q_\alpha,Q_\beta\subset\mathcal S(R_0)\cap\mathcal M$ be Aubry--Mather sets with rotation numbers $\alpha$ and $\beta$. Their invariant extensions satisfy
	\[
	W^u(\widehat Q_\alpha)\cap W^s(\widehat Q_\beta)\neq\varnothing.
	\]
	Each extension $\widehat Q_\alpha$ also admits a homoclinic orbit outside $\widehat Q_\alpha$.
\end{thmsinnum}

\begin{proof}
	\noindent\textbf{Claim} 1. The set $W^s(\widehat Q_\alpha)\cap R$ contains a vertical continuum of $R$, and $W^u(\widehat Q_\alpha)\cap R$ contains a horizontal continuum of $R$.
	
	Suppose that the stable set contains no vertical continuum of $R$. It cannot contain a horizontal continuum either: such a continuum would intersect a distinguished vertical stable continuum of the horseshoe whose future rotation differs from $\alpha$. An intersection point would have two different forward rotation numbers.
	
	The property of $P$ recalled above now implies that no continuum in $W^s(\widehat Q_\alpha)$ can meet $P$ and have a point outside $R$. Indeed, one of its iterates would contain a horizontal or vertical continuum of $R$, and this iterate still belongs to the invariant set $W^s(\widehat Q_\alpha)$.
	
	For $\epsilon_j\to0$, choose continua
	\[
	\Gamma_j\subset B_{\epsilon_j}^{s,S}\subset W^s(\widehat Q_\alpha)
	\]
	meeting $Q_\alpha$ and $S^1\times\{\epsilon_j\}$. A Hausdorff limit $\Gamma$ in $\widehat{\cI}$ meets $Q_\alpha$ and the lower boundary circle. For every fixed integer $k$, the continuum $f^k(\Gamma)$ also meets that circle. If it met $P$, then $f^k(\Gamma_j)$ would meet both $P$ and the complement of $R$ for all large $j$, contradicting the preceding paragraph. Thus every iterate of $\Gamma$ avoids $P$.
	
	Consequently $\Gamma\subset\widehat{\cI}\setminus\mathcal U$. Since $\Gamma$ meets the lower boundary circle, Corollary~\ref{cor:end-continua-outside-saturation} gives $\Gamma\subset K_S$. This contradicts $\Gamma\cap Q_\alpha\neq\varnothing$. The vertical crossing exists. Reversing time gives the horizontal crossing in the unstable set; there, a vertical crossing is ruled out by a horizontal unstable continuum with a different backward rotation. This proves Claim~1.
	
	\medskip
	
	Apply the claim to $Q_\alpha$ and $Q_\beta$. A horizontal continuum in $W^u(\widehat Q_\alpha)\cap R$ intersects a vertical continuum in $W^s(\widehat Q_\beta)\cap R$. Any intersection point has its past limit set in $\widehat Q_\alpha$ and its future limit set in $\widehat Q_\beta$. If $\alpha\neq\beta$, it belongs to neither compact set.
	
	\medskip
	\noindent\textbf{Claim} 2. The set $\widehat Q_\alpha$ has a homoclinic orbit outside itself.
	
	Choose horizontal and vertical continua
	\[
	H\subset W^u(\widehat Q_\alpha)\cap R,
	\qquad
	V\subset W^s(\widehat Q_\alpha)\cap R
	\]
	as in Claim~1. We look for points that follow, for arbitrarily long times, an itinerary whose displacements in the universal cover are incompatible with rotation $\alpha$.
	
	Choose a Markovian return of the horseshoe with displacement $r$ in the universal cover, where $r\neq\alpha$. Such a return exists because the horseshoe has at least two different displacements. Repeatedly applying Lemma~\ref{lem:markov-crossing-arcs}(2) along this return gives a horizontal continuum
	\[
	H_n\subset f^n(H)\cap R
	\]
	whose points follow this return for the preceding $n$ iterates. At each step we retain the selected subcontinuum and its preimage, as in Proposition~\ref{prop:crossing-realization}. Choose $z_n\in H_n\cap V$. Then
	\[
	z_n\in W^u(\widehat Q_\alpha)\cap W^s(\widehat Q_\alpha),
	\]
	and the finite-itinerary displacement estimate gives
	\[
	\frac{\pr_1\bigl(\widetilde z_n-F^{-n}(\widetilde z_n)\bigr)}{n}
	\longrightarrow r.
	\]
	If $z_n\in\widehat Q_\alpha$ for arbitrarily large $n$, invariance gives $f^{-n}(z_n)\in\widehat Q_\alpha$. By Lemma~\ref{lem:aubry-mather-rotation-averages}(2), uniform convergence of the rotation averages on $\widehat Q_\alpha$ would force the same subsequence to converge to $\alpha$, contradicting $r\neq\alpha$. Thus $z_n\notin\widehat Q_\alpha$ for all sufficiently large $n$, proving the claim.
\end{proof}

If the rectangular arguments required an iterate or an adapted finite cover, the connections descend as in Theorem~\ref{thm:mather-region-nonwandering}. Lift the compact sets by their full preimages, and express all rotation numbers with respect to the original lift $F$, using the conversion formulas in Subsection~\ref{subsec:horseshoe-finite-cover}. The maximal characterization of the invariant extension makes it invariant under the original map and the deck transformations, since these commuting homeomorphisms preserve the defining family of compact sets. The extensions and connecting points therefore project to the original annulus. Convergence to a compact invariant set is equivalent for the original map and a positive iterate.

The extensions retain the prescribed rotations. Thus the connecting orbit has backward rotation $\alpha$ and forward rotation $\beta$, with its limit sets contained in the corresponding extensions. No connectedness assumption on the original Aubry--Mather sets is needed.

\bigskip

	\appendix
\section{Forcing and Markovian rotational horseshoes}
\label{sec:appendix-forcing}

Forcing theory gives rotational horseshoes in bounded Birkhoff instability regions with nondegenerate rotation interval. We first give an argument due to Fabio Tal which extends this result to arbitrary Birkhoff instability regions. The purpose of this appendix is to obtain the geometric form needed in this article: a generating rectangle embedded in the annulus itself or in a finite annular cover, with the Markovian intersections of the preliminaries.

Le Calvez and Tal show that a transverse self-intersection of an admissible path forces a topological horseshoe \cite{fabiopatriceforcing,fabiopatricehorseshoes}. In the annular setting, the argument of Conejeros and Tal, adapted by Addas-Zanata and Tal, gives such an intersection with nonzero displacement in the universal cover of the annulus in the case of the closed annulus \cite[Section~6.1.2]{Conejeros2019Applications}\cite[Proposition~2]{fabiosalvadorMather}. Guih\'{e}neuf describes the horseshoe construction in terms of rectangles and Markovian intersections \cite[Theorem~B.19]{GuiHDR}\cite[Lemma~3.14]{GuiheneufRotationalHyperbolic}. We recall the results we need below.

The geometric construction takes place in the universal cover of the domain of a maximal isotopy, obtained by removing the points fixed throughout the isotopy. Its rectangle need not project injectively to the universal cover of the original annulus. We will find a subrectangle on which this projection is injective and obtain two Markovian returns with different displacements. This rectangle will project injectively to a suitable finite annular cover. We prove the following.

\begin{thm}
	\label{thm:app-birkhoff-markov}
	Let $f:A\to A$ be a homeomorphism of an open annulus isotopic to the identity. If $A$ is a Birkhoff region of instability, then $f$ admits a rotational horseshoe in $A$ in the sense of the preliminaries.
\end{thm}

As in the preliminaries, after taking an iterate, the generating rectangle lies in the universal cover of $A$ and projects injectively to a suitable finite annular cover. If it projects injectively to $A$, the generating rectangle lies in $A$ itself. Neither a non-wandering hypothesis nor preservation of area is used.

We first show that, after passing to an iterate, there is an admissible transverse path with a transverse self-intersection with nonzero annular displacement. This is the argument of Fabio Tal presented in Subsection~\ref{subsec:forcing-annular}. We then obtain a geometric rotational horseshoe in an auxiliary annulus, the quotient of the universal cover of the isotopy domain by the cyclic group generated by the relevant deck transformation. We apply the stable and unstable boundary constructions in this annulus and lift them to find a refinement on which the projection is injective. We then construct two Markovian returns. Only at the end do we pass to a finite cover of the original annulus.

\subsection{Basic notions of forcing theory}
\label{subsec:forcing-basics}

We recall the basic notions of forcing theory. An isotopy gives paths joining successive iterates of a point, and a transverse foliation allows us to study the leaves crossed by these paths. Certain intersections of transverse paths give new admissible paths.

\medskip
\noindent\textbf{Identity isotopies and maximality.} Let $f:M\to M$ be a homeomorphism of an oriented surface isotopic to the identity. An \emph{identity isotopy} of $f$ is a continuous family of homeomorphisms $I=(f_t)_{t\in[0,1]}$ with $f_0=\operatorname{id}$ and $f_1=f$. The trajectory $I(z):t\mapsto f_t(z)$ joins $z$ to $f(z)$. Concatenating these paths along the orbit of $z$ joins $z,f(z),f^2(z),\ldots$.

Write
\[ \Fix(I)=\bigcap_{t\in[0,1]}\Fix(f_t), \qquad \operatorname{dom}(I)=M\setminus\Fix(I). \]
The set $\Fix(I)$ consists of the points that remain fixed throughout the isotopy. A point fixed by $f$ need not belong to $\Fix(I)$: its isotopy trajectory may be a nonconstant loop.

\smallskip
\noindent We call $I$ \emph{maximal} if, for every $z\in\Fix(f)\setminus\Fix(I)$, this loop is noncontractible in $\operatorname{dom}(I)$. The existence of maximal isotopies follows from the theorem of B\'{e}guin, Crovisier and Le Roux~\cite[Corollary~1.3]{BeguinCrovisierLeRouxIsotopies}.

\medskip
\noindent\textbf{The canonical lift.} Fix such an isotopy. Lifting its restriction to $\operatorname{dom}(I)$ from the identity defines a canonical lift $\widehat f$ on the universal cover of each component. A fixed point of this lift would project to a fixed point of $f$ whose isotopy trajectory is contractible in $\operatorname{dom}(I)$. Maximality therefore implies that $\widehat f$ has no fixed points. This allows us to apply Brouwer theory in the universal cover. The lift $\widehat f$ commutes with the deck transformations, that is, the homeomorphisms of the covering space that preserve the covering projection.

\medskip
\noindent\textbf{Transverse foliations and Brouwer lines.} An oriented topological foliation is a decomposition into oriented curves, called leaves, which locally look like parallel lines. Le Calvez's equivariant foliation theorem~\cite{LeCalvez2005IHES} gives such a foliation $\mathcal F$ on $\operatorname{dom}(I)$ for which every trajectory $I(z)$ is homotopic, with endpoints fixed, to a positively transverse path. Here positively transverse means locally crossing the oriented leaves from right to left; all transverse paths below are understood in this sense. We regard $\Fix(I)$ as the singular set of $\mathcal F$.

\smallskip
\noindent The lifted foliation $\widehat{\mathcal F}$ is preserved by the deck transformations. Each lifted leaf is a \emph{Brouwer line}: a properly embedded line whose image under $\widehat f$ lies on its left and whose inverse image lies on its right. In particular, the leaf separates these two images. The leaves need not be invariant under the map, and the transverse representative of $I(z)$ need not coincide with the original isotopy path.

\medskip
\noindent\textbf{Transverse trajectories and admissibility.} Two transverse paths are \emph{equivalent} if they admit lifts crossing the same leaves of $\widehat{\mathcal F}$, in the same order. The points of intersection with the leaves may differ.

Denote by $I_{\mathcal F}(z)$ a transverse representative of $I(z)$ and define, by concatenation,
\[ I_{\mathcal F}^n(z) =I_{\mathcal F}(z)*I_{\mathcal F}(f(z))*\cdots*I_{\mathcal F}(f^{n-1}(z)). \]
\begin{itemize}
	\setlength{\itemsep}{\smallskipamount}
	\item A transverse path is \emph{admissible of order $n$} if it is equivalent to $I_{\mathcal F}^n(z)$ for some $z$. Thus it crosses the same leaves as the transverse trajectory of an orbit segment of length $n$.
	\item We also say that it is \emph{admissible of order $\leq n$} if it is equivalent to a subpath of a trajectory $I_{\mathcal F}^n(z)$.
	\item A transverse path on a compact interval is \emph{admissible} if it is admissible of order $\leq n$ for some $n\geq1$; for a path on an arbitrary interval, this is required of every compact subpath.
\end{itemize}
These are the conventions of \cite[Section~4]{fabiopatriceforcing}. Admissibility does not require the paths to be close to one another.

For $z\in\operatorname{dom}(I)$, we denote by $I_{\mathcal F}^{\Z}(z)$ its whole transverse trajectory, obtained by concatenating the paths $I_{\mathcal F}(f^j(z))$, $j\in\Z$. We will use the following continuity property of transverse trajectories: for every $z\in\operatorname{dom}(I)$ and every $n\geq1$, there is a neighborhood $V$ of $z$ such that $I_{\mathcal F}^n(z)$ is equivalent to a subpath of $I_{\mathcal F}^{n+2}(f^{-1}(z'))$ for every $z'\in V$; see \cite[Proposition~3]{fabiopatricehorseshoes}. In particular, any compact subpath of $I_{\mathcal F}^{\Z}(z)$ is equivalent to a subpath of the whole transverse trajectory of every point sufficiently close to $z$.

\medskip
\noindent\textbf{Transverse intersections.} An ordinary intersection of two transverse paths is not enough for forcing. An \emph{$\mathcal F$-transverse intersection} depends on the order of the leaves crossed by the paths before and after a common leaf. It is invariant under equivalence of transverse paths.

\smallskip
\noindent We first describe this order. Let $\ell,\ell_1,\ell_2$ be three pairwise disjoint lifted leaves, none separating the other two. Join $\ell_1$ and $\ell_2$ to $\ell$ by disjoint arcs whose interiors avoid all three leaves. The order of their endpoints on the oriented leaf $\ell$ defines the order of $\ell_1$ and $\ell_2$ relative to $\ell$; it does not depend on the joining arcs.

Write $\widehat\phi_w$ for the leaf of $\widehat{\mathcal F}$ through $w$. Two transverse paths have an $\mathcal F$-transverse intersection if they have lifts $\widehat\gamma_i$, $i=1,2$, and parameters $a_i<t_i<b_i$ such that
\begin{itemize}
	\setlength{\itemsep}{\smallskipamount}
	\item they cross a common leaf:
	\[ \widehat\phi_{\widehat\gamma_1(t_1)}=\widehat\phi_{\widehat\gamma_2(t_2)}=\ell, \]
	\item the triples formed by $\ell$ and the two initial leaves, and by $\ell$ and the two terminal leaves, satisfy the preceding disjointness and nonseparation conditions;
	\item the relative orders are reversed: the order of $\widehat\phi_{\widehat\gamma_1(a_1)}$ and $\widehat\phi_{\widehat\gamma_2(a_2)}$ relative to $\ell$ is opposite to that of $\widehat\phi_{\widehat\gamma_1(b_1)}$ and $\widehat\phi_{\widehat\gamma_2(b_2)}$.
\end{itemize}
Equivalent representatives can then be chosen to meet at a point of $\ell$. See \cite[Definitions~B.14--B.15]{GuiHDR}.

\smallskip
\noindent An \emph{$\mathcal F$-transverse self-intersection} is an intersection of this kind between a lift of a path and one of its translates by a nontrivial deck transformation. It compares two portions of the same transverse path after projection to the surface.

\medskip
\noindent\textbf{The forcing rule.} The forcing rule gives new admissible paths from a transverse intersection. Suppose that $\gamma_1:[a_1,b_1]\to\operatorname{dom}(I)$ and $\gamma_2:[a_2,b_2]\to\operatorname{dom}(I)$ are admissible of orders $n_1$ and $n_2$, and have an $\mathcal F$-transverse intersection represented by $\gamma_1(t_1)=\gamma_2(t_2)$. Then both paths
\[ \gamma_1|_{[a_1,t_1]}*\gamma_2|_{[t_2,b_2]}, \qquad \gamma_2|_{[a_2,t_2]}*\gamma_1|_{[t_1,b_1]} \]
are admissible of order $n_1+n_2$~\cite[Proposition~20]{fabiopatriceforcing}. In terms of leaves, an orbit can thus follow one trajectory up to the intersection and the other afterwards.

\medskip
\noindent\textbf{The topological horseshoe.} For a transverse self-intersection, the forcing rule can be applied to a path and its successive translates. Le Calvez and Tal use this to obtain a topological horseshoe \cite[Theorem~N]{fabiopatricehorseshoes}.

\begin{thm}[Le Calvez--Tal]
	\label{thm:app-forcing-horseshoe}
	If an admissible path has an $\mathcal F$-transverse self-intersection, then $f$ has a topological horseshoe.
\end{thm}

\medskip
\noindent Here a \emph{topological horseshoe} means that some iterate $f^m$ has a compact invariant set $K$ and a homeomorphism $\psi:Z\to Z$ of a compact space, with continuous surjections
\[ v:Z\to K, \qquad u:Z\to\{1,\ldots,k\}^{\Z}, \qquad k\geq2, \]
such that
\[ v\circ\psi=f^m\circ v, \qquad u\circ\psi=\sigma\circ u. \]
\begin{itemize}
	\setlength{\itemsep}{\smallskipamount}
	\item The fibers of $v$ are finite with a uniform bound on their cardinalities; this is the \emph{finite extension} in their definition.
	\item Moreover, every periodic symbolic sequence has a periodic preimage under $u$ with the same period.
\end{itemize}
Here $\sigma$ is the full shift, $\sigma(\theta)(j)=\theta(j+1)$.

\medskip
\noindent The proof of Le Calvez and Tal also gives a rectangle with crossings in the universal cover of the isotopy domain. We will use Guih\'{e}neuf's description of these crossings. We first collect some properties of transverse paths in the annular setting.

\medskip
\noindent\textbf{Annular displacement.} Write $T=T_1$ for the translation $(x,y)\mapsto(x+1,y)$ in the universal cover of $A$. Given a maximal isotopy $I$ of an iterate of $f$, we denote by $\widehat{\operatorname{dom}(I)}$ the universal cover of the component of $\operatorname{dom}(I)$ under consideration, and by $\operatorname{pr}$ its projection to the universal cover of $A$. For each deck transformation $\widehat S$ of this covering of the isotopy domain, there is an integer $s$ such that
\[ \operatorname{pr}\widehat S=T^s\operatorname{pr}. \]
We call $s$ the displacement associated to $\widehat S$ in the universal cover of $A$.

If $\widehat\gamma$ is a lift of an admissible path and has a $\widehat{\mathcal F}$-transverse intersection with $\widehat S(\widehat\gamma)$ for $s\neq0$, then the horseshoe supplied by Le Calvez and Tal is rotational: its two symbolic branches have different displacements in the universal cover of $A$; see \cite[Section~3.4 and Remark~20]{fabiopatricehorseshoes}.

\medskip
\noindent\textbf{Simple transverse loops and leaf annuli.} For the following properties, work in the open annulus $A$, or in its end compactification with the two ends regarded as singularities of $\mathcal F$. If $\Gamma:\R/\Z\to A$ is a simple transverse loop, write
\[
U_\Gamma=\bigcup_{t\in\R/\Z}\phi_{\Gamma(t)},
\]
where $\phi_w$ denotes the leaf through $w$. This is an open annulus; each of its leaves meets $\Gamma$ exactly once. If $\Gamma$ is essential, the two components of the complement of $U_\Gamma$ in the end compactification contain the two ends, respectively. We call them the two sides of $U_\Gamma$. A transverse path \emph{draws $\Gamma$} if it contains a subpath equivalent to one turn of $t\mapsto\Gamma(t+\Z)$, the natural lift of $\Gamma$. To draw it twice in one passage, the path must meet every leaf of $U_\Gamma$ at least twice while remaining in $U_\Gamma$. A crossing of $U_\Gamma$ is a subpath joining its two sides, with its interior in $U_\Gamma$; a visit is such a passage with both endpoints on the same side. Entering or leaving $U_\Gamma$ refers to a passage with just its initial or terminal point, respectively, on a side.

We recall two results about transverse loops and the annuli they determine. We use the terminology of \cite[Section~4.1]{fabiopatricehorseshoes}.

\begin{lemma}[Le Calvez--Tal]
	\label{lem:app-simple-loops}
	\begin{enumerate}
		\item A bi-recurrent transverse path without a transverse self-intersection is equivalent to the natural lift of a simple transverse loop.
		\item Two non-equivalent simple transverse loops having no transverse intersection admit disjoint equivalent representatives.
	\end{enumerate}
\end{lemma}

The first assertion is \cite[Proposition~2]{fabiopatriceforcing}, applied on the end compactification of $A$. The second follows from \cite[Proposition~1]{fabiopatriceforcing}, since each leaf meeting a simple transverse loop is nonclosed and meets the loop only once.

\begin{figure}[htbp]
	\centering
	\includegraphics[width=320pt]{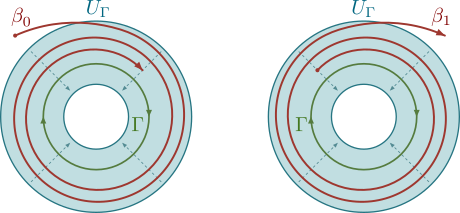}
	\caption{\small The two configurations considered in Lemma~\ref{lem:app-leaf-annuli}(3). In both pictures, the blue region is $U_\Gamma$ and the green curve is the simple transverse loop $\Gamma$. Left: a path entering $U_\Gamma$ and then drawing $\Gamma$ twice. Right: a path drawing $\Gamma$ twice and then leaving $U_\Gamma$ through the same side. The arrows indicate the orientations.}
	\label{fig:forcing-entry-exit}
\end{figure}

\begin{lemma}
	\label{lem:app-leaf-annuli}
	Let $\Gamma$ be an essential simple transverse loop and let $U_\Gamma$ be its associated annulus.
	\begin{enumerate}
		\item A transverse path crossing $U_\Gamma$ intersects the natural lift of $\Gamma$ transversally. If the crossing is admissible and all compact subpaths of the natural lift are admissible, there are admissible paths entering through the first side and drawing $\Gamma$ arbitrarily many times in $U_\Gamma$, and drawing $\Gamma$ arbitrarily many times in $U_\Gamma$ before leaving through the second side.
		\item A transverse path that draws $\Gamma$ during a visit to $U_\Gamma$ has a transverse self-intersection of nonzero displacement in the universal cover of $A$.
		\item Let $\beta_0$ and $\beta_1$ be admissible paths, the first entering $U_\Gamma$ and the second leaving it through the same side. Suppose that both meet every leaf of $U_\Gamma$ at least twice during these passages (Figure~\ref{fig:forcing-entry-exit}). Then there is an admissible path with a transverse self-intersection of nonzero displacement in the universal cover of $A$.
	\end{enumerate}
\end{lemma}

\begin{proof}
	For (1), apply \cite[Corollary~6]{fabiopatriceforcing} in the universal cover of $A$: the natural lift of $\Gamma$ lifts to a proper line, and the crossing joins leaves on opposite sides that do not meet this line. The second assertion follows by applying the forcing rule at the intersection and taking as many turns of the loop as needed.
	
	Assertion (2) follows from the proof of \cite[Proposition~24(3)]{fabiopatricehorseshoes}. We explain why the displacement is nonzero. In that proof the first and last turns of the visit are compared in the same lifted band of leaves. Fix a lift of the visiting path to the universal cover of the isotopy domain. Its interior lies in a single component of the preimage of $U_\Gamma$. The deck transformation giving the intersection sends this component to itself, since the two intersecting portions of the visit lie in the same lifted band. It is therefore a nontrivial power of the deck transformation associated to the loop $\Gamma$. As $\Gamma$ is simple and essential in $A$, this transformation projects to $T$ or $T^{-1}$, and every nontrivial power has nonzero displacement in the universal cover of $A$.
	
	For (3), the concatenation in the proof of \cite[Lemma~32]{fabiopatricehorseshoes} gives an admissible path visiting $U_\Gamma$ and drawing $\Gamma$ during that visit. By (2), this path has the required transverse self-intersection.
\end{proof}

\subsection{Rotational horseshoes in Birkhoff instability regions}
\label{subsec:forcing-annular}
\leavevmode\par

In this subsection we show that every Birkhoff instability region contains a rotational topological horseshoe. To do so, we prove the existence of an admissible path with a transverse self-intersection of nonzero displacement in the universal cover of the annulus.

For the closed annulus, Conejeros and Tal obtain such an intersection in \cite[Section~6.1.2]{Conejeros2019Applications} under a mixed instability condition, which allows them to control the rotation numbers realized by forcing. Addas-Zanata and Tal explain in \cite[Proposition~2]{fabiosalvadorMather} how to adapt this argument when the boundary components are Birkhoff-related and the rotation interval is nondegenerate. Thus, the mixed instability condition is not needed for the existence of a rotational horseshoe.

In the closed annulus the argument uses transverse trajectories on the boundary. In the open annulus we will instead use the trajectory of an accumulation point of periodic points with different rotation numbers.

The following proposition and its proof are due entirely to Fabio Tal, who explained the argument to me and gave his consent to include it in this appendix.

\begin{prop}[Fabio Tal]
	\label{prop:app-rotational-forcing}
	Let $A$ be a Birkhoff region of instability for $f$. There exist a positive iterate $g=f^r$, a maximal isotopy $I$ of $g$, a transverse foliation $\mathcal F$ and an admissible path $\gamma$ such that a lift $\widehat\gamma$ of $\gamma$ has a $\widehat{\mathcal F}$-transverse intersection with $\widehat T(\widehat\gamma)$ for a deck transformation $\widehat T$ satisfying
	\[ \operatorname{pr}\widehat T=T^\ell\operatorname{pr}, \qquad \ell\in\Z\setminus\{0\}. \]
\end{prop}

\begin{proof}
	Fix a lift $F$ of $f$. Suppose, by contradiction, that no positive iterate of $f$, for any choice of maximal isotopy and transverse foliation, has an admissible path with a transverse self-intersection of nonzero annular displacement. This holds in particular if there is no rotational horseshoe. In each step we use the fact that such an intersection cannot occur.
	
	Given two periodic points with different rotation numbers for $F$, we can choose a rational $p/q$ between their rotation numbers, with $q>0$. The lift $T^{-p}\circ F^q$ of $f^q$ then gives the two points rotation numbers of opposite signs. For each iterate and lift that we choose, we take a maximal isotopy determining that lift and a transverse foliation.
	
	The ends remain Birkhoff-related for every positive iterate $f^q$: shrink the target neighborhood so that its first $q-1$ images lie in the original neighborhood. Then extend a connection for $f$ by at most $q-1$ iterates to obtain one for $f^q$.
	
	We divide the proof into six steps. The reader may skip the proof of any step and use its statement.
	
	\medskip
	\noindent\textbf{Step 1.} \emph{For any positive iterate of $f$ and any maximal isotopy $I$ of this iterate with transverse foliation $\mathcal F$, the following properties hold.}
	\begin{enumerate}
		\item[(i)] \emph{The whole transverse trajectory of every periodic point $x$ with nonzero rotation number is equivalent to the natural lift of an essential simple transverse loop $\Gamma_x$. In particular, it is contained in the open essential annulus $U_{\Gamma_x}$ of leaves meeting $\Gamma_x$.}
		\item[(ii)] \emph{The whole transverse trajectories of two periodic points $x,y$ with nonzero rotation numbers cannot intersect transversally.}
		\item[(iii)] \emph{If $x$ has negative rotation number and $y$ has positive rotation number, then $U_{\Gamma_x}\cap U_{\Gamma_y}=\emptyset$. In particular, if both signs occur, every annulus associated to a periodic point with nonzero rotation number misses a neighborhood of one end of $A$.}
	\end{enumerate}
	
	\medskip
	For this step and the next, fix such an iterate, isotopy and foliation. Rotation numbers refer to the lift determined by $I$.
	
	\noindent (i) Let $x$ be a periodic point with nonzero rotation number. Its orbit lies in $\operatorname{dom}(I)$. We choose a lift $\widehat\gamma_x$ of $I_{\mathcal F}^{\Z}(x)$ by repeating a transverse path along one period of $x$. Let $\widehat S_x$ be the deck transformation corresponding to this period in the forward direction. Then
	\[
	\widehat S_x(\widehat\gamma_x)=\widehat\gamma_x,\qquad \operatorname{pr}\widehat S_x=T^{s_x}\operatorname{pr},\quad s_x\neq0.
	\]
	If $\widehat\gamma_x$ intersects a translate $\widehat S(\widehat\gamma_x)$ transversally, then it also intersects $\widehat S\widehat S_x^j(\widehat\gamma_x)$ transversally for every $j\in\Z$. Writing $\operatorname{pr}\widehat S=T^s\operatorname{pr}$, we can choose $j$ so that $s+js_x\neq0$. A sufficiently long compact subpath of $\widehat\gamma_x$ then gives a transverse self-intersection of nonzero displacement, contrary to our assumption.
	
	By Lemma~\ref{lem:app-simple-loops}(1), the whole transverse trajectory of $x$ is equivalent to the natural lift of a simple transverse loop $\Gamma_x$. Hence it lies in $U_{\Gamma_x}$ and draws $\Gamma_x$ arbitrarily many times. Since the trajectory over a period of $x$ has nonzero annular displacement, $\Gamma_x$ is essential in $A$.
	
	\medskip
	\noindent (ii) Suppose, by contradiction, that the whole transverse trajectories of two periodic points $x,y$ with nonzero rotation numbers have a transverse intersection. Choose lifts $\widehat\gamma_x,\widehat\gamma_y$ with such an intersection and equivalent representatives meeting at a point $\widehat p$. Let $\widehat S_x,\widehat S_y$ be the deck transformations associated to their periods, as in (i), with displacements $s_x,s_y$.
	
	Taking sufficiently large positive powers of $\widehat S_x$ and $\widehat S_y$, we may assume that $s_x+s_y\neq0$. We keep the same notation for these transformations and their displacements.
	
	By periodicity, the points
	\[
	\widehat p_x=\widehat S_x^{-1}(\widehat p),\qquad \widehat p_y=\widehat S_y(\widehat p)
	\]
	lie in the past of $\widehat p$ along $\widehat\gamma_x$ and in its future along $\widehat\gamma_y$, respectively.
	
	Let $\widehat\alpha_x$ be a subpath of $\widehat\gamma_x$ ending at $\widehat p$ and starting sufficiently far before $\widehat p_x$. Similarly, let $\widehat\alpha_y$ be a subpath of $\widehat\gamma_y$ starting at $\widehat p$ and ending sufficiently far after $\widehat p_y$. We choose these subpaths long enough to contain, up to equivalence, the corresponding translates of the compact subpaths giving the original transverse intersection.
	
	By the forcing rule,
	\[
	\widehat\beta=\widehat\alpha_x*\widehat\alpha_y
	\]
	is a lift of an admissible path. See Figure~\ref{fig:forcing-concatenation}.
	
	\begin{figure}[h!]
		\centering
		\includegraphics[width=400pt]{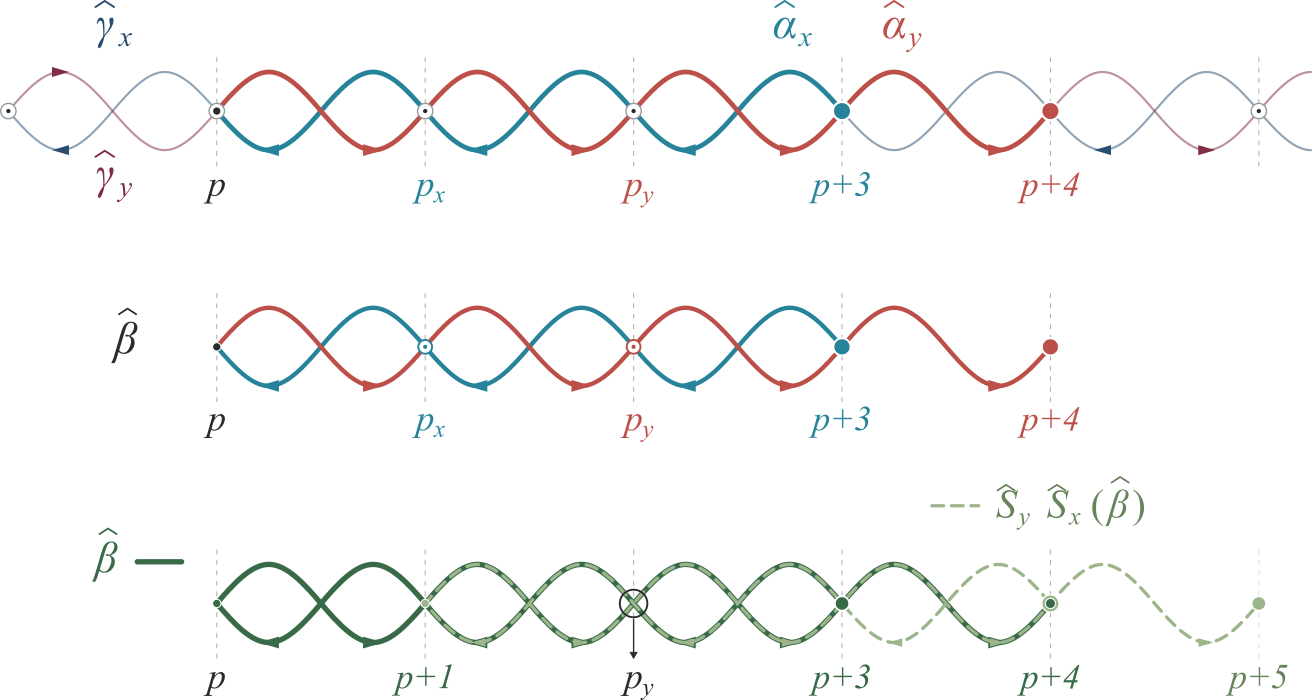}
		\caption{\small Illustration of Step~1(ii) in the case $s_x=-1$ and $s_y=2$. The pictures represent the projections to the universal cover of $A$, where $p$, $p_x$ and $p_y$ denote the projections of $\widehat p$, $\widehat p_x$ and $\widehat p_y$, respectively. By a slight abuse of notation, we write $p+k$ for the translate of $p$ by $(k,0)$ in annular coordinates. Top: the choice of the subpaths $\widehat\alpha_x$ and $\widehat\alpha_y$ along $\widehat\gamma_x$ and $\widehat\gamma_y$. Middle: the concatenated path $\widehat\beta$, from $p+3$ to $p$ and then to $p+4$. Bottom: the path $\widehat\beta$ in green and its translate $\widehat S_y\widehat S_x(\widehat\beta)$ in dashed green. The circle at $p_y$ indicates the projection of the transverse intersection.}
		\label{fig:forcing-concatenation}
	\end{figure}
	
	\medskip
	Observe that
	\[
	\widehat S_y\widehat S_x(\widehat p_x)=\widehat p_y.
	\]
	Moreover, by periodicity, the subpath of $\widehat\alpha_x$ around $\widehat p_x$, translated by $\widehat S_y\widehat S_x$, intersects $\widehat\alpha_y$ transversally at $\widehat p_y$. Thus $\widehat S_y\widehat S_x(\widehat\beta)$ and $\widehat\beta$ have a transverse intersection. Since
	\[
	\operatorname{pr}\widehat S_y\widehat S_x=T^{s_x+s_y}\operatorname{pr},
	\]
	this gives a transverse self-intersection with nonzero displacement in the universal cover of $A$, contrary to our assumption.
	
	\medskip
	\noindent (iii) Suppose that $x$ has negative rotation number and $y$ has positive rotation number. Then the simple loops $\Gamma_x,\Gamma_y$ have opposite orientations. They are not equivalent and, by (ii), have no transverse intersection. By Lemma~\ref{lem:app-simple-loops}(2), we may choose disjoint representatives without changing their associated annuli. The leaves cross both loops into the region between them, or both out of it. Hence no leaf can meet both loops (see also the proof of \cite[Proposition~33]{fabiopatricehorseshoes}), and $U_{\Gamma_x}\cap U_{\Gamma_y}=\emptyset$. Each annulus lies on one side of the other essential loop, so it misses a neighborhood of one end. This applies to every periodic point with nonzero rotation number when both signs occur.
	
	\medskip
	\noindent\textbf{Step 2.} \emph{No annulus $U_\Gamma$ associated to a periodic point with nonzero rotation is relatively compact in $A$. If both signs occur, each such annulus accumulates on exactly one end.}
	
	\medskip
	If $U_\Gamma$ were relatively compact, Birkhoff instability would give orbit segments crossing it in both directions, between neighborhoods of the ends disjoint from $U_\Gamma$. By Lemma~\ref{lem:app-leaf-annuli}(1), we obtain an entering path and an exiting path with two turns, through the same side. Lemma~\ref{lem:app-leaf-annuli}(3) contradicts our assumption. The last assertion follows from Step~1(iii).
	
	\medskip
	Fix two periodic points $x,y$ of $f$ with $\rho_x(F)<\rho_y(F)$. We keep these points fixed for the rest of the proof.
	
	\medskip
	\noindent\textbf{Step 3.} \emph{There exist an irrational number $\rho\in(\rho_x(F),\rho_y(F))$ and periodic points $z_n$ with distinct rotation numbers $\rho_{z_n}(F)\to\rho$, with whole orbits in a common compact set $K\subset A$, and such that $z_n\to z$. The whole orbit of $z$ lies in $K$, and $z$ is non-wandering for every positive iterate $g$ of $f$. For every open disk $D$ containing $z$, the components $C^+$ and $C^-$ containing $D$ of}
	\[
	\bigcup_{j\geq0}g^j(D)\qquad\text{and}\qquad\bigcup_{j\geq0}g^{-j}(D),
	\]
	\emph{respectively, are essential.}
	
	\medskip
	We first show that, for the lift $F$, at most one real number can be obtained as a limit of rotation numbers of periodic points approaching a given end of $A$. Suppose there are two such limits and choose a rational $p/q$ strictly between them, with $q>0$. For the lift $T^{-p}\circ F^q$ of $f^q$, there are then periodic points with positive and negative rotation numbers accumulating on the same end. Fix a maximal isotopy determining this lift and a transverse foliation. Choose a periodic point with positive rotation number and let $\Gamma_1$ be its simple loop given by Step~1(i). Choose a periodic point with negative rotation number on the side of $\Gamma_1$ containing the end, and denote its associated loop by $\Gamma_2$. Since the point belongs to $U_{\Gamma_2}$, Step~1(iii) implies that this annulus lies on that side of $\Gamma_1$. Similarly, we can choose a periodic point with positive rotation number whose associated annulus $U_{\Gamma_3}$ lies on the side of $\Gamma_2$ containing the end. By Step~1(iii), $U_{\Gamma_2}$ is disjoint from both $\Gamma_1$ and $\Gamma_3$, and hence is contained in the region between these two essential simple loops. Thus $U_{\Gamma_2}$ is relatively compact in $A$, contradicting Step~2.
	
	Choose an irrational $\rho\in(\rho_x(F),\rho_y(F))$ different from the possible limit at either end. Since the two ends belong to the same Birkhoff recurrence class, \cite[Lemma~40]{fabiopatricehorseshoes} shows that every rational in $(\rho_x(F),\rho_y(F))$ is realized by a periodic point. Choose periodic points $z_n$ with distinct rotation numbers $\rho_{z_n}(F)\to\rho$. Their whole orbits lie in a common compact set $K$: otherwise points on these orbits would accumulate at an end with rotation numbers tending to $\rho$. Taking a subsequence, $z_n\to z\in K$. The whole orbit of $z$ lies in $K$, and $z$ is non-wandering for every positive iterate of $f$ because it is accumulated by periodic points.
	
	Let $G$ be any lift of $g$. Since $D$ contains a periodic point of $g$, say of period $m$, the set $g^m(C^+)$ meets $C^+$ and is contained in the forward union. Hence $g^m(C^+)\subset C^+$. If $C^+$ were inessential, a lift $\widetilde C^+$ would satisfy
	\[
	G^m(\widetilde C^+)\subset T^k(\widetilde C^+),\qquad k\in\Z.
	\]
	For any periodic point $w\in D$ of period $s$ for $g$, take a lift $\widetilde w\in\widetilde C^+$. Iterating the inclusion gives $G^{ms}(\widetilde w)\in T^{ks}(\widetilde C^+)$. By periodicity and the disjointness of distinct translates of $\widetilde C^+$, $G^{ms}(\widetilde w)=T^{ks}(\widetilde w)$. Thus every periodic point in $D$ has rotation number $k/m$ for $G$, contradicting the distinct rotation numbers of the $z_n$ in $D$. Reversing time, we see that $C^-$ is essential as well.
	
	\medskip
	\noindent\textbf{Step 4.} \emph{There exist a positive iterate $g$ of $f$, a maximal isotopy $I$ of $g$ and a transverse foliation $\mathcal F$ such that, for the lift $G$ determined by $I$, we have $\rho_x(G)<0$ and $z\in\operatorname{dom}(I)$. The whole transverse trajectory of $z$ lies in an annulus $U_\Gamma$ associated to a periodic point with positive rotation number for $G$, and its forward trajectory draws $\Gamma$ arbitrarily many times.}
	
	\medskip
	Recall from Step~3 that $z_n\to z$, that the orbit of $z$ lies in $K$ and that $\rho_{z_n}(F)\to\rho$, where $\rho_x(F)<\rho<\rho_y(F)$. We do not assume that $z$ has a rotation number.
	
	Choose $a\in\omega_f(z)$, which is nonempty since the orbit of $z$ lies in $K$. Choose a rational $p/q\in(\rho_x(F),\rho)$, with $q>0$, different from the rotation numbers of $z$ and $a$ if they are periodic. This excludes at most two rational numbers. Set
	\[
	g=f^q,\qquad G=T^{-p}\circ F^q,
	\]
	and take a maximal isotopy $I$ determining $G$ and a transverse foliation $\mathcal F$.
	
	Every point of $\Fix(I)$ is fixed by $g$ and its lifts are fixed by $G$. Since $F^q=T^p\circ G$, such a point is periodic for $f$ with rotation number $p/q$ for $F$. Our choice of $p/q$ therefore ensures that $z$ belongs to $\operatorname{dom}(I)$. It also ensures that the whole orbit of $a$ lies in $\operatorname{dom}(I)$: if some iterate of $a$ belonged to $\Fix(I)$, then $a$ would be periodic with rotation number $p/q$ for $F$.
	
	\medskip
	We now show that $\omega_g(z)$ meets $\operatorname{dom}(I)$. Since $g=f^q$, by separating the iterates of $f$ according to their residue modulo $q$, we have
	\[
	\omega_f(z)=\bigcup_{j=0}^{q-1} f^j(\omega_g(z)).
	\]
	Thus $f^{-j}(a)$ belongs to $\omega_g(z)$ for some $0\leq j<q$. As we have just seen, this point is in $\operatorname{dom}(I)$.
	
	Choose a leaf $\phi$ crossed in the interior of the transverse path of this point. The forward iterates of $z$ under $g$ come arbitrarily close to this point at arbitrarily large times. By continuity of transverse trajectories, arbitrarily late segments of the forward transverse trajectory of $z$ cross $\phi$. In particular, this trajectory meets $\phi$ infinitely many times.
	
	\medskip
	We now use the periodic points $z_n$ to find the annulus containing the transverse trajectory of $z$. By our choice of $p/q$, for all sufficiently large $n$ we have
	\[
	\rho_{z_n}(G)=q\rho_{z_n}(F)-p>0,\qquad \rho_x(G)=q\rho_x(F)-p<0.
	\]
	By Step~1(i), the whole transverse trajectory of each of these $z_n$ is equivalent to the natural lift of a simple transverse loop $\Gamma_n$ oriented in the positive direction of $A$.
	
	Let $\gamma_0$ be a compact subpath of the forward transverse trajectory of $z$ between two visits to $\phi$. By continuity of transverse trajectories, $\gamma_0$ is equivalent to a subpath of the whole transverse trajectory of $z_n$ for every sufficiently large $n$.
	
	Each leaf of $U_{\Gamma_n}$ meets $\Gamma_n$ exactly once. Since $\gamma_0$ meets $\phi$ twice, the corresponding subpath of the natural lift of $\Gamma_n$ makes at least one full turn. Thus $\gamma_0$ crosses all the leaves of $U_{\Gamma_n}$ and no others. Thus, for every sufficiently large $n$, the annulus $U_{\Gamma_n}$ consists of precisely the leaves crossed by $\gamma_0$. All these annuli coincide. Write $U_\Gamma$ for this common annulus, with $\Gamma$ one of the loops $\Gamma_n$.
	
	\medskip
	Finally, by continuity, any compact subpath of the whole transverse trajectory of $z$ containing $\gamma_0$ is equivalent to a subpath of the whole transverse trajectory of $z_n$ for all sufficiently large $n$. Thus the whole transverse trajectory of $z$ stays in $U_\Gamma$. Since its forward part meets $\phi$ infinitely many times, it draws $\Gamma$ arbitrarily many times.
	
	\medskip
	\noindent\textbf{Step 5.} \emph{For the iterate $g$ of Step~4, $z$ has Birkhoff connections to and from both ends: for any neighborhoods $D$ of $z$ and $V$ of either end, there are $n,m>0$ with}
	\[
	g^n(D)\cap V\neq\emptyset,\qquad g^m(V)\cap D\neq\emptyset.
	\]
	
	\medskip
	Take an open disk $D$ containing $z$. By Step~3, $C^+$ is essential and satisfies $g^m(C^+)\subset C^+$ for some $m>0$. If it missed a neighborhood of one end, the complementary component $V_e$ containing that neighborhood would satisfy $g^{-m}(V_e)\subset V_e$, since $g^{-m}(V_e)$ is disjoint from $C^+$ and contains a neighborhood of the same end. An essential simple closed curve in $C^+$ separates $V_e$ from a neighborhood of the other end. The inclusion prevents a Birkhoff connection for $g^m$ from that other end into $V_e$, a contradiction. Thus $C^+$ meets every neighborhood of both ends, giving the forward connections. Reversing time gives the other connections; the neighborhoods can be shrunk so that the times are positive.
	
	\medskip
	\noindent\textbf{Step 6.} \emph{There are admissible paths entering $U_\Gamma$ and drawing $\Gamma$ twice, and drawing $\Gamma$ twice and leaving $U_\Gamma$, through the same side.}
	
	\medskip
	The periodic point $x$ has negative rotation number for $G$. By Step~1(iii), its annulus $U_{\Gamma_x}$ is disjoint from $U_\Gamma$. The loop $\Gamma_x$ separates $U_\Gamma$ from a neighborhood $V$ of one end, which we choose with closure in the end compactification disjoint from $K$.
	
	By Step~4 and continuity of transverse trajectories, there are $N>0$ and a neighborhood $D$ of $z$ such that $I_{\mathcal F}^N(w)$ draws $\Gamma$ twice for every $w\in D$. Here we apply continuity to a long trajectory segment starting at $g(z)$, so the double drawing occurs within the forward segment of length $N$. Shrink $D$ so that $g^j(D)\cap V=\emptyset$ for $0\leq j\leq N$.
	
	By Step~5, an orbit segment from $V$ to $D$, followed by $N$ iterates, gives a transverse path starting in $V$ and drawing $\Gamma$ twice. An orbit segment from $D$ to $V$ takes more than $N$ iterates and gives the reverse passage, with two turns before reaching $V$.
	
	Consider the passage of the first path through $U_\Gamma$ containing the two turns. If it enters from the side opposite to $V$, it must have crossed $U_\Gamma$ from the side of $V$ earlier. By Lemma~\ref{lem:app-leaf-annuli}(1), we can retain the entrance from the side of $V$ and insert two turns. The analogous argument gives an exiting path through that side. Lemma~\ref{lem:app-leaf-annuli}(3) gives the desired contradiction.
\end{proof}

\subsection{The geometric horseshoe in the auxiliary annulus}
\label{subsec:forcing-input}
\leavevmode\par

\medskip
\noindent\textbf{The two covering spaces.} Let $g=f^r$, $I$, $\mathcal F$, $\gamma$ and $\widehat T$ be given by Proposition~\ref{prop:app-rotational-forcing}. Put $\Sigma=\Fix(I)$. We distinguish the following two universal coverings.
\begin{itemize}
	\setlength{\itemsep}{\smallskipamount}
	\item \emph{The covering of the original annulus.} In annular coordinates, this is
	\[ \pi:\widetilde A=\R^2\longrightarrow A, \qquad \pi(x,y)=(x+\Z,y). \]
	Its deck group is generated by the translation $T$ introduced above. Write $\widetilde\Sigma=\pi^{-1}(\Sigma)$, and let $G:\widetilde A\to\widetilde A$ be the lift of $g$ determined by $I$. Thus $\pi\circ G=g\circ\pi$, and $G$ fixes every point of $\widetilde\Sigma$.
	\item \emph{The covering of the isotopy domain.} Let $U$ be the connected component of $A\setminus\Sigma$ containing the transverse path used in the forcing construction. We write
	\[ \widehat\pi:\widehat{\operatorname{dom}(I)}\longrightarrow U \]
	for its universal covering. Thus the hat notation refers to the universal cover of this particular component. Let $\widehat g$ be the canonical lift of $g|_U$ determined by the restriction of $I$ to $U$; it commutes with every deck transformation of $\widehat\pi$.
\end{itemize}

\smallskip
\noindent To relate these coverings, choose a connected component $\widetilde U$ of $\pi^{-1}(U)$. The restriction $\pi|_{\widetilde U}:\widetilde U\to U$ is a covering, and $\widehat\pi$ factors through it:
\[ \widehat{\operatorname{dom}(I)}\xrightarrow{\operatorname{pr}}\widetilde U\xrightarrow{\pi|_{\widetilde U}}U, \qquad (\pi|_{\widetilde U})\circ\operatorname{pr}=\widehat\pi. \]
Here $\operatorname{pr}$ is the universal covering of $\widetilde U$, which is contained in $\widetilde A\setminus\widetilde\Sigma$. In general, $\widetilde U$ is not simply connected: removing the lifted fixed set can create loops that remain noncontractible in the annular covering.

\medskip
\noindent By the choice of $G$, $\widehat g$ and $\widehat T$, we have
\begin{equation} \label{eq:app-deck} \operatorname{pr}\widehat g=G\operatorname{pr}, \qquad \operatorname{pr}\widehat T=T^\ell\operatorname{pr}, \qquad \ell\in\Z\setminus\{0\}. \end{equation}
The first identity relates the two lifts of $g$. The second gives the displacement associated to $\widehat T$: although $\widehat\pi\widehat T=\widehat\pi$, its projection under $\operatorname{pr}$ is the nontrivial translation $T^\ell$. In particular, $\widehat T$ is a deck transformation of $\widehat\pi$, not of $\operatorname{pr}$. The essential conclusion of the annular forcing argument is $\ell\neq0$.

\medskip
\noindent The projection $\operatorname{pr}$ may identify distinct points of a rectangle in $\widehat{\operatorname{dom}(I)}$, so nonzero annular displacement alone does not yet give the rectangle required by our theorem. We have to do two things:
\begin{itemize}
	\setlength{\itemsep}{\smallskipamount}
	\item obtain a rectangle on which $\operatorname{pr}:\widehat{\operatorname{dom}(I)}\to\widetilde U\subset\widetilde A$ is injective;
	\item project its image injectively under $\pi$ to $A$, or under the quotient by $\langle T^m\rangle$ to a finite annular cover $\widetilde A/\langle T^m\rangle$, for a suitable integer $m\geq1$.
\end{itemize}
We do this in the next two subsections.

\begin{figure}[htbp]
	\centering
	\includegraphics[width=350pt]{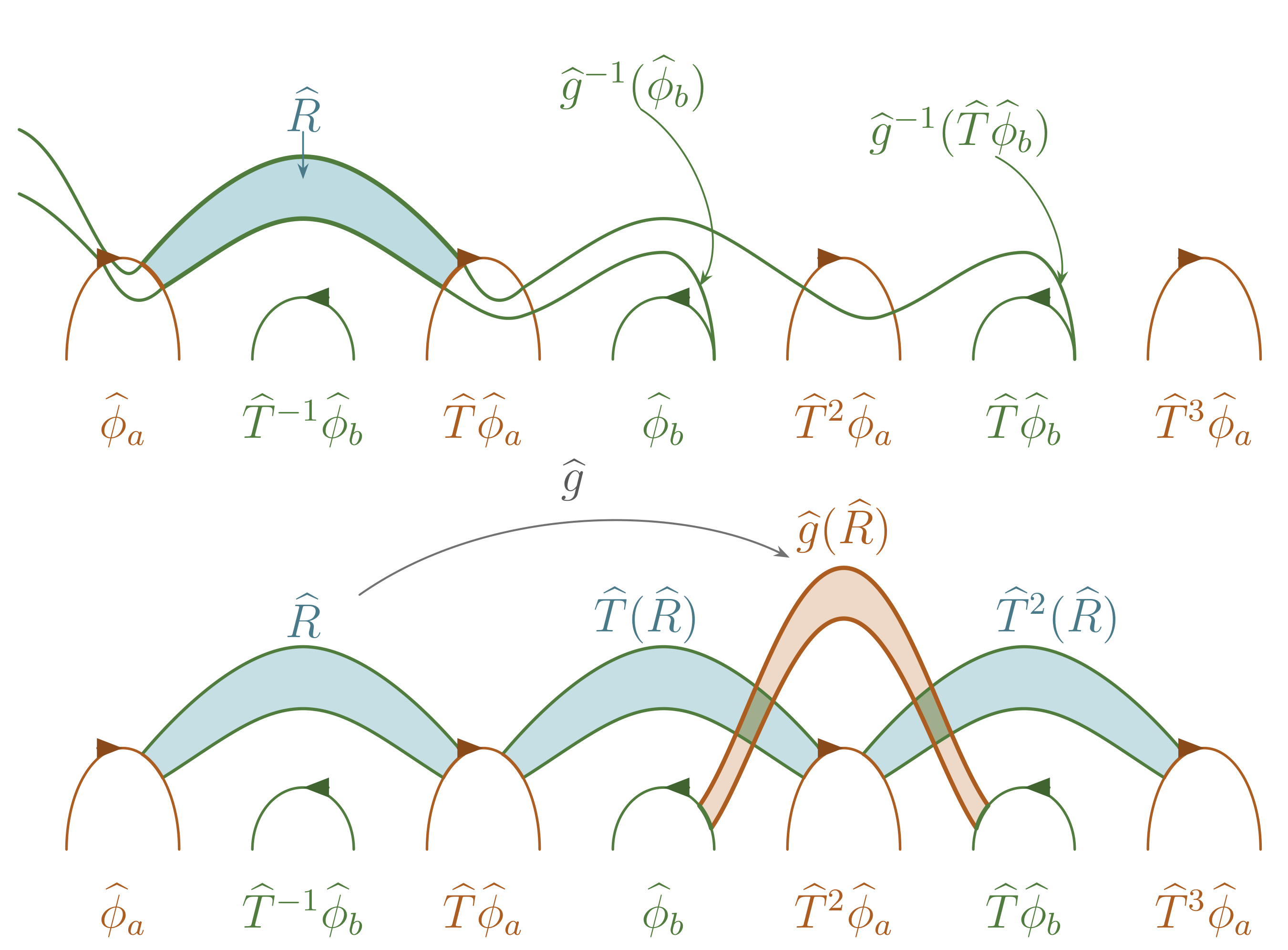}
	\caption{\small Geometry resulting from a transverse intersection of $\widehat\gamma$ and $\widehat T(\widehat\gamma)$, with endpoint leaves $\widehat\phi_a$ and $\widehat\phi_b$. The paths themselves are not drawn. Top: segments of $\widehat\phi_a$ and $\widehat T\widehat\phi_a$, together with the subarcs of $\widehat g^{-1}(\widehat\phi_b)$ and $\widehat g^{-1}(\widehat T\widehat\phi_b)$, bound $\widehat R$. Bottom: $\widehat g(\widehat R)$ crosses $\widehat T(\widehat R)$ and $\widehat T^2(\widehat R)$. In our convention, the brown leaf segments are the horizontal sides of $\widehat R$. Only portions of the leaves and their images are shown.}
	\label{fig:forcing-geometric-configuration}
\end{figure}

We now describe the geometric configuration given by forcing, starting with the transverse path and the leaves in Figure~\ref{fig:forcing-geometric-configuration}.

\medskip
\noindent\textbf{The transverse path and its endpoint leaves.} Let $\gamma:[a,b]\to U$ be the admissible path supplied by the annular forcing argument, and let $\widehat\gamma$ be a lift to $\widehat{\operatorname{dom}(I)}$. We use the standard reduction of \cite[Sections~3 and~3.5]{fabiopatricehorseshoes}: if necessary, replace $\widehat T$ by its largest positive power whose translate of $\widehat\gamma$ still has a transverse intersection with $\widehat\gamma$. We retain the notation $\widehat T$ and update $\ell$ accordingly; its annular displacement remains nonzero.

With this choice, representatives and parameters $a<s<t<b$ can be chosen so that the $\widehat{\mathcal F}$-transverse intersection is represented by
\[ \widehat\gamma(t)=\widehat T\bigl(\widehat\gamma(s)\bigr). \]
The two intersecting paths are therefore $\widehat\gamma$ and $\widehat T(\widehat\gamma)$. Following the endpoint notation of \cite[proof of Theorem~B.19]{GuiHDR}, set
\[ \widehat\phi_a=\widehat\phi_{\widehat\gamma(a)}, \qquad \widehat\phi_b=\widehat\phi_{\widehat\gamma(b)}. \]
These are the leaves through the initial and terminal points of $\widehat\gamma$. The translated path $\widehat T(\widehat\gamma)$ starts on $\widehat T\widehat\phi_a$ and ends on $\widehat T\widehat\phi_b$.

\medskip
\noindent\textbf{The order of the leaves.} The transverse intersection between $\widehat\gamma$ and $\widehat T(\widehat\gamma)$ gives the following order of their endpoint leaves, as described at the beginning of \cite[Section~3]{fabiopatricehorseshoes}. In the direction of $\widehat T$, we have
\[ \widehat\phi_a\prec\widehat T\widehat\phi_a\prec\widehat\phi_b\prec\widehat T\widehat\phi_b. \]
The reduction above excludes a transverse intersection between $\widehat\gamma$ and $\widehat T^2(\widehat\gamma)$. Hence $\widehat\phi_b$ must precede $\widehat T^2\widehat\phi_a$: otherwise, the endpoint leaves of these two paths would have the same alternating order. Thus $\widehat\phi_b$ lies between $\widehat T\widehat\phi_a$ and $\widehat T^2\widehat\phi_a$. Applying $\widehat T^{-1}$, we see that $\widehat T^{-1}\widehat\phi_b$ lies between $\widehat\phi_a$ and $\widehat T\widehat\phi_a$. Together, these relations give
\[ \ldots\prec\widehat\phi_a\prec\widehat T^{-1}\widehat\phi_b\prec\widehat T\widehat\phi_a\prec\widehat\phi_b\prec\widehat T^2\widehat\phi_a\prec\widehat T\widehat\phi_b\prec\ldots. \]
This is the arrangement represented schematically along the lower row of Figure~\ref{fig:forcing-geometric-configuration}, in the universal cover of the isotopy domain.

\medskip
\noindent\textbf{The rectangle supplied by forcing.} We use the two-branch construction in \cite[Theorem~3.11 and Lemma~3.14]{GuiheneufRotationalHyperbolic}; see also \cite[proof of Theorem~B.19]{GuiHDR}. After replacing $g$ by the required iterate and updating $r$, this construction gives a rectangle $\widehat R$ such that
\[ \widehat g(\widehat R)\quad\text{has pre-Markovian intersections with}\quad\widehat T(\widehat R)\ \text{and}\ \widehat T^2(\widehat R). \]
We take the corresponding powers of the lifts and concatenate the isotopy. This leaves unchanged the set $\Sigma=\operatorname{Fix}(I)$ of points fixed throughout the isotopy, as well as the covering spaces. For this two-branch construction, the pre-Markovian condition holds for the whole image rectangle $\widehat g(\widehat R)$.

We exchange the horizontal and vertical conventions of those references. The horizontal sides of $\widehat R$ are segments of $\widehat\phi_a$ and $\widehat T\widehat\phi_a$. Its lateral sides are selected arcs of $\widehat g^{-1}(\widehat\phi_b)$ and $\widehat g^{-1}(\widehat T\widehat\phi_b)$ joining these two leaves. Their interiors are components of these backward images in the common forward side of the leaves $\widehat T^j\widehat\phi_a$, $j\in\Z$. Here the forward side of a Brouwer leaf is the component of its complement containing its image under $\widehat g$.

Figure~\ref{fig:forcing-geometric-configuration} shows the resulting rectangle in the top panel and its two crossings in the bottom panel. The lateral arcs are chosen in the forcing construction so that their images give the two pre-Markovian crossings.

For clarity, we recall what pre-Markovian means with this choice of horizontal and vertical sides. A source rectangle $R'$ has a \emph{pre-Markovian intersection} with a receiving rectangle $R$ if a homeomorphism $h$ from a neighborhood of $R\cup R'$ to an open subset of $\R^2$ takes $R$ to $[0,1]^2$, with its marked sides, and, possibly exchanging left and right, satisfies
\[ h(R'_l)\subset(-\infty,0)\times\R, \qquad h(R'_r)\subset(1,\infty)\times\R, \]
\[ h(R')\subset\bigl((-\infty,0)\times\R\bigr)\cup[0,1]^2\cup\bigl((1,\infty)\times\R\bigr). \]
The source therefore crosses the receiving square from left to right, with its lateral sides outside the square. This is \cite[Definition~3.2]{GuiheneufRotationalHyperbolic} with the two conventions exchanged. The condition concerns the whole source rectangle. By itself, it does not exclude contact with the receiving horizontal sides; the forcing configuration has the additional separation described next.

\medskip
\noindent\textbf{Boundary separation.} We describe the boundaries involved in the two crossings above. For each $i=1,2$, the source rectangle is $\widehat g(\widehat R)$ and the receiving rectangle is $\widehat T^i(\widehat R)$, with the marked sides inherited from $\widehat R$. Write $\partial_h\widehat R=\widehat R_u\cup\widehat R_d$ and $\partial_v\widehat R=\widehat R_l\cup\widehat R_r$. The forcing configuration gives
\begin{equation} \label{eq:app-entry-exit} \widehat g(\partial_v\widehat R)\cap\widehat T^i(\widehat R)=\emptyset, \qquad \widehat g(\widehat R)\cap\widehat T^i(\partial_h\widehat R)=\emptyset, \qquad i=1,2. \end{equation}
The first exclusion says that the lateral sides of the source lie outside the receiving rectangle, as required by the pre-Markovian condition. The second says that the whole source avoids the horizontal sides of the receiving rectangle. To obtain it, the leaf separation in the proof of \cite[Lemma~3.14]{GuiheneufRotationalHyperbolic} first gives $\partial(\widehat g(\widehat R))\cap\widehat T^i(\partial_h\widehat R)=\emptyset$. The interior of $\widehat g(\widehat R)$ cannot meet those sides either: in the pre-Markovian coordinates, every neighborhood of a point on the top or bottom of the receiving square contains points outside the region in the definition.

\medskip
\noindent\textbf{Separation of the translates.} We now consider $\widehat R$ itself and its translates under $\widehat T$. Their disjointness allows $\widehat R$ to project as an embedded rectangle to the quotient by $\langle\widehat T\rangle$. For the rectangle supplied by this construction, \cite[proof of Proposition~19]{fabiopatricehorseshoes} gives
\[ \widehat R\cap\widehat T^j(\widehat R)=\emptyset \qquad\text{for every }j\in\Z\setminus\{0\}. \]
For adjacent translates, the separation argument in \cite[proof of Lemma~11]{fabiopatricehorseshoes} shows that a contact along their common leaf would force either $\widehat T(\widehat R)\subset\widehat R$ or $\widehat R\subset\widehat T(\widehat R)$, which is impossible.

\medskip
\noindent\textbf{The horseshoe in an auxiliary annulus.} 
The two crossings can now be viewed as returns to a single embedded rectangle. Since $\widehat g$ commutes with $\widehat T$, it induces a homeomorphism isotopic to the identity on the annulus
\[
\widehat{\operatorname{dom}(I)}/\langle\widehat T\rangle.
\]

For each $i=1,2$, the pre-Markovian condition ensures that every proper horizontal arc of $\widehat g(\widehat R)$ contains a horizontal subarc of $\widehat T^i(\widehat R)$. Moreover, by~\eqref{eq:app-entry-exit}, the boundary of the compact intersection $\widehat g(\widehat R)\cap\widehat T^i(\widehat R)$ lies on the horizontal sides of $\widehat g(\widehat R)$ and the lateral sides of $\widehat T^i(\widehat R)$. Corollary~\ref{cor:markov-component-selection-compact}, taking the whole receiving rectangle as the horizontal subrectangle, therefore gives a horizontal Markovian component in each intersection.

The disjointness of the translates makes the projection of $\widehat R$ an embedded rectangle. The quotient is also injective on $\widehat g(\widehat R)$, since $\widehat g$ commutes with $\widehat T$. Each selected open component projects to a whole component of the intersection of the projected interiors: its boundary projects to the boundaries of the two rectangles. The distinguished horizontal sides and the horizontal completion are also preserved, since the quotient is injective on the receiving rectangle.

Both receiving rectangles, $\widehat T(\widehat R)$ and $\widehat T^2(\widehat R)$, project to the same rectangle as $\widehat R$. The two selected components therefore give disjoint horizontal Markovian returns in the quotient, with lifted displacements $1$ and $2$ relative to the generator $\widehat T$. Thus we obtain a rotational horseshoe in this auxiliary annulus in the sense of the preliminaries.

The auxiliary annulus is a covering of the component $U$ of the isotopy domain, not the finite cover of the original annulus sought in the theorem. Although the translates by powers of $\widehat T$ are disjoint, other deck transformations may identify points of $\widehat R$. In particular, $\operatorname{pr}$ need not be injective on $\widehat R$, and its projection to the original annulus need not be an embedded rectangle. We will now find a subrectangle that projects injectively, construct two Markovian returns and pass to a suitable finite annular cover.

\subsection{A refinement with injective projection}

The rectangle $\widehat R$ need not project injectively under $\operatorname{pr}$. We will find a horizontal refinement on which $\operatorname{pr}$ is injective. The idea is that the backward iterates of an unstable continuum escape every compact set in the universal cover of $A$, whereas every point of $\widetilde\Sigma$ is fixed by $G$. We use this to find a neighborhood of a distinguished unstable horizontal boundary on which $\operatorname{pr}$ is injective.

We apply the rectangular refinement construction of Subsection~\ref{subsec:horizontal-refinements} to the horseshoe in the auxiliary annulus. We denote by $\widehat{\mathcal Q}_n$ and $\widehat{\mathcal P}_n$ the lifts of these families contained in the fixed rectangle $\widehat R$. Recall that:
\begin{itemize}
	\item $\widehat{\mathcal Q}_n$, for $n\geq0$, consists of horizontal refinement rectangles obtained by successively taking horizontal completions of Markovian components generated by forward images. The initial family $\widehat{\mathcal Q}_0$ consists of the completions of the two selected horizontal branches, translated back into $\widehat R$; level $n$ corresponds to $n+1$ forward steps.
	\item $\widehat{\mathcal P}_n$, for $n\geq1$, is the analogous family of vertical refinement rectangles obtained using backward images and vertical completions. The initial family $\widehat{\mathcal P}_1$ comes from the two corresponding backward branches; level $n$ corresponds to $n$ backward steps.
\end{itemize}
Nested chains in these families define the local unstable and stable continua, respectively. Their distinguished horizontal and vertical boundaries are obtained as limits of the corresponding sides of the refinement rectangles, as described in Subsection~\ref{subsec:rectangular-limit-continua}. Throughout these constructions, the symbols $1,2$ record displacements by $\widehat T$ and $\widehat T^2$, respectively.

\begin{figure}[htbp]
	\centering
	\includegraphics[width=200pt]{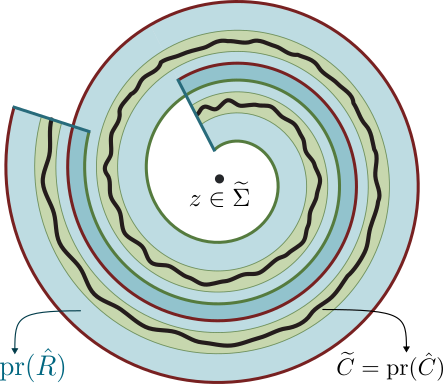}
	\caption{\small Projection of the generating rectangle around a lifted singularity. The projection of $\widehat R$ overlaps itself, while the unstable boundary $\widetilde C=\operatorname{pr}(\widehat C)$ is represented schematically by the simple black curve. The green strip illustrates the projection of a neighborhood of $\widehat C$ on which $\operatorname{pr}$ is injective.}
	\label{fig:app-injective-continuum}
\end{figure}

\begin{lemma}
	\label{lem:app-injective-continuum}
	Let $\widehat X$ be a limiting horizontal continuum, and let $\widehat C$ be either its upper horizontal boundary $\partial_h^+\widehat X$ or its lower horizontal boundary $\partial_h^-\widehat X$, as defined in Subsection~\ref{subsec:rectangular-limit-continua}. There is an open neighborhood of $\widehat C$ on which $\operatorname{pr}$ is injective.
\end{lemma}

\begin{proof}
	Suppose, by contradiction, that $\operatorname{pr}$ is not injective on any neighborhood of $\widehat C$. Set $\widetilde C=\operatorname{pr}(\widehat C)$, taking its filling in $\R^2$. Then $\Fill(\widetilde C)$ must contain a point $z\in\widetilde\Sigma$. Indeed, otherwise we could choose an open topological disk containing this filling and avoiding $\widetilde\Sigma$; the component of its preimage containing $\widehat C$ would be an injective neighborhood. Since $z\in\widetilde\Sigma$, we have $G(z)=z$.
	
	The past coding, together with the identities
	\[ \operatorname{pr}\circ\widehat g=G\circ\operatorname{pr}, \qquad \operatorname{pr}\circ\widehat T=T^\ell\circ\operatorname{pr}, \]
	gives integers $a_n$ such that
	\[ n\leq a_n\leq2n, \qquad G^{-n}(\widetilde C)\subset T^{-\ell a_n}\operatorname{pr}(\widehat R). \]
	The bounded regions enclosed by $\widetilde C$ move with it under $G^{-n}$. Taking fillings therefore gives
	\[ G^{-n}\Fill(\widetilde C)\subset T^{-\ell a_n}\Fill\bigl(\operatorname{pr}(\widehat R)\bigr). \]
	The sets on the right are translates of a fixed compact set and escape every compact subset, since $\ell\neq0$ and $a_n\geq n$. But $z=G^{-n}(z)$ belongs to the set on the left for every $n$, a contradiction.
\end{proof}

Choose a past itinerary which is not eventually $2$-periodic, a corresponding continuum $\widehat X$, and its upper horizontal boundary $\widehat C$. Let $\widehat W_k$ be a nested chain of horizontal refinement rectangles whose intersection is $\widehat X$. By Proposition~\ref{prop:eventually-two-periodic}, there are horizontal refinement rectangles above $\widehat X$ inside $\widehat W_k$ at arbitrarily deep levels. Choose one for each $k$. Every accumulation point of these rectangles belongs to $\widehat X$, by nesting, and to its upper boundary $\widehat C$, because the rectangles lie above $\widehat X$. Thus, for sufficiently large $k$, these rectangles are contained in the neighborhood of $\widehat C$ given by Lemma~\ref{lem:app-injective-continuum}. We therefore obtain the following corollary.

\begin{cor}
	\label{cor:app-injective-refinement}
	There exist $n\geq0$ and a horizontal refinement rectangle $\widehat B\in\widehat{\mathcal Q}_n$ on which $\operatorname{pr}$ is injective.
\end{cor}

Fix one such horizontal refinement rectangle
\begin{equation} \label{eq:app-small-B} \widehat B\in\widehat{\mathcal Q}_n. \end{equation}
It is a horizontal subrectangle of $\widehat R$, and its horizontal sides are the distinguished horizontal sides of its associated Markovian component $\widehat E_{\widehat B}$.

\subsection{The geometric horseshoe in a finite cover}

The horizontal refinement $\widehat B$ projects injectively under $\operatorname{pr}$, but we still have to construct two Markovian returns inside it. We divide the argument into two steps, stated below as claims.

In the first step, we cut $\widehat B$ by two vertical arcs near stable boundaries with different future rotation numbers. We use the corresponding displacements under forward iteration to keep the images of these lateral sides away from the two translates used for the returns, even after projection to the annular cover.

In the second step, we use finite symbolic itineraries to construct crossings with both translates and show that these crossings give whole Markovian components. After these two steps, we project the components to the annular cover and finally to a finite annular cover.

\begin{proof}[Proof of Theorem~\ref{thm:app-birkhoff-markov}]
	Recall that $g=f^r$ is the iterate fixed in Subsection~\ref{subsec:forcing-input}, $G$ is its lift to the usual annular cover determined by $I$, and $\widehat g$ is its lift to the universal cover of the isotopy domain, with $\operatorname{pr}\widehat g=G\operatorname{pr}$.
	
	Fix the horizontal refinement $\widehat B\in\widehat{\mathcal Q}_n$ on which $\operatorname{pr}$ is injective, and write $\widetilde B=\operatorname{pr}(\widehat B)$. Recall that a horizontal subrectangle has its lateral sides on those of the ambient rectangle, while a vertical subrectangle has its horizontal sides on those of the ambient rectangle. We use $\partial_h$ and $\partial_v$ for the unions of the horizontal and lateral sides, respectively.
	
	Recall that the generating chain of $\widehat B$ is
	\[ \widehat B_0=\widehat R\leadsto\widehat B_1\leadsto\cdots\leadsto\widehat B_{n+1}=\widehat B, \qquad \widehat B_j\in\widehat{\mathcal Q}_{j-1}\quad(1\leq j\leq n+1). \]
	Each arrow means that we apply $\widehat g$, select a Markovian component, and translate its horizontal completion back into $\widehat R$ to obtain the next rectangle. Since $\widehat{\mathcal Q}_0$ already corresponds to one iterate, following this chain requires $n+1$ iterates. The same chain of crossings holds for every horizontal subrectangle of $\widehat R$. In particular, starting from $\widehat B$ itself and following the same chain, we obtain a horizontal crossing of a translate of $\widehat B$ by $\widehat g^{n+1}(\widehat B)$.
	
	We will construct a vertical subrectangle $\widehat Q\subset\widehat B$ whose lateral sides are arcs close to two vertical continua $\widehat C_l$ and $\widehat C_r$ of $\widehat B$, lying on stable boundaries with future itineraries eventually constant $1$ and $2$, respectively. These itineraries will allow us to control the images of the arcs at a sufficiently large iterate.
	
	Our choice of $\widehat Q$ will ensure that every horizontal arc of $\widehat Q$ crosses a rectangle $\widehat V\in\widehat{\mathcal P}_2$. After two iterates, the image of a suitable subarc crosses a translate of $\widehat R$ horizontally. We can apply the generating chain to this horizontal crossing: after another $n+1$ iterates, we obtain a horizontal crossing of a translate of $\widehat B$, and hence of the corresponding translate of $\widehat Q$. This gives a horizontal return after $n+3$ iterates.
	
	To obtain returns at different translates, we continue iterating the horizontal crossing of $\widehat R$ before applying the generating chain. Each iterate produces crossings with the next two copies of $\widehat R$. Applying the chain to these crossings then gives crossings with different copies of $\widehat B$, and therefore of $\widehat Q$. We will take the total number of iterates to be $4m$. We will prove that, for $m>n+3$ sufficiently large, $\widehat g^{4m}(\widehat Q)$ has horizontal Markovian intersections with the two intermediate translates $\widehat T^{5m}(\widehat Q)$ and $\widehat T^{7m}(\widehat Q)$.
	
	We also need $m$ to be large enough to separate the images of the lateral sides from the receiving rectangles. After $4m$ iterates, the projected images of $\widehat C_l$ and $\widehat C_r$ have first coordinates within a bounded distance of $4\ell m$ and $8\ell m$, respectively. The receiving rectangles $T^{5\ell m}(\widetilde B)$ and $T^{7\ell m}(\widetilde B)$ are instead near $5\ell m$ and $7\ell m$. These bounds do not depend on $m$, while the distances between these positions grow with $m$. We therefore take $m$ sufficiently large to separate these sets and to make the translates $T^{2j\ell m}(\widetilde B)$ pairwise disjoint. With this $m$ fixed, we choose the nearby vertical arcs defining $\widehat Q$. Thus $m>n+3$ ensures the two horizontal crossings, but the separation of the sides may require a larger $m$.
	
	\begin{figure}[htbp]
		\centering
		\includegraphics[width=350pt]{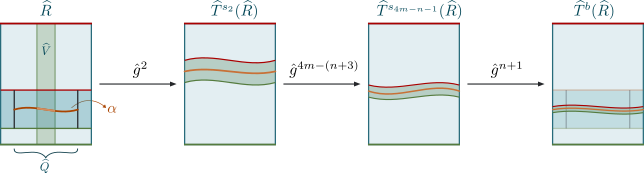}
		\caption{\small Horizontal crossings used to construct the returns. A subarc of $\alpha$ crosses $\widehat V$. After two iterates, the image of a suitable subarc crosses a copy of $\widehat R$ horizontally. Further iterates give intermediate crossings, to which we apply the generating chain of $\widehat B$. After another $n+1$ iterates, we obtain a horizontal crossing of a copy of $\widehat B$, and hence of the corresponding copy of $\widehat Q$.}
		\label{fig:app-return-chain}
	\end{figure}
	
	We choose $m$ and construct $\widehat Q$ in the first claim, and prove the two Markovian returns in the second.
	
	\medskip
	\noindent\textbf{Claim 1.} For some integer $m>n+3$, there are a rectangle $\widehat V\in\widehat{\mathcal P}_2$ and a vertical subrectangle $\widehat Q\subset\widehat B$ such that every horizontal arc of $\widehat Q$ contains a horizontal crossing of $\widehat V$ and
	\begin{equation} \label{eq:app-projected-exclusion} G^{4m}(\widetilde Q_l\cup\widetilde Q_r)\cap\bigl(T^{5\ell m}(\widetilde B)\cup T^{7\ell m}(\widetilde B)\bigr)=\emptyset, \qquad \widetilde Q=\operatorname{pr}(\widehat Q). \end{equation}
	The translates $T^{2j\ell m}(\widetilde Q)$, $j\in\Z$, are pairwise disjoint.
	
	Choose $\widehat V\in\widehat{\mathcal P}_2$ which is neither the leftmost nor the rightmost rectangle of this family, and denote its future itinerary by $(\nu(1),\nu(2))$. In deep refinements of the leftmost rectangle, choose a stable boundary with future itinerary eventually constant $1$. Similarly, in refinements of the rightmost rectangle, choose a stable boundary with future itinerary eventually constant $2$. Let $\widehat C_l$ and $\widehat C_r$ be vertical continua of $\widehat B$ contained in these boundaries, respectively. Each joins the two horizontal sides of $\widehat B$, with $\widehat C_l$ to the left of $\widehat V$ and $\widehat C_r$ to its right.
	
	By their future coding, the sets
	\[ T^{-\ell j}\operatorname{pr}\widehat g^j(\widehat C_l), \qquad T^{-2\ell j}\operatorname{pr}\widehat g^j(\widehat C_r) \qquad(j\geq0) \]
	remain in fixed compact subsets of the annular cover. At time $4m$, their projected images therefore have first coordinates within a bounded distance of $4\ell m$ and $8\ell m$, respectively. The receiving rectangles $T^{5\ell m}(\widetilde B)$ and $T^{7\ell m}(\widetilde B)$ lie instead within a bounded distance of $5\ell m$ and $7\ell m$. These bounds do not depend on $m$. Since $\ell\neq0$, the images of both continua avoid both receiving rectangles when $m$ is sufficiently large.
	
	Choose such an $m$ with $m>n+3$, also large enough that the translates $T^{2j\ell m}(\widetilde B)$ are pairwise disjoint, and keep it fixed. Take proper vertical arcs in $\widehat B$ sufficiently close to $\widehat C_l$ and $\widehat C_r$, respectively. By continuity, their images under $\operatorname{pr}\circ\widehat g^{4m}$ still avoid the two receiving rectangles. Let $\widehat Q$ be the vertical subrectangle of $\widehat B$ bounded by these arcs. Since $\widehat C_l$ lies to the left of $\widehat V$ and $\widehat C_r$ to its right, the nearby arcs also lie to the left and right of $\widehat V$, respectively. Thus every horizontal arc of $\widehat Q$ crosses $\widehat V$. Since $\widetilde Q\subset\widetilde B$, this proves Claim~1. In particular, $\widehat g^{4m}(\partial_v\widehat Q)$ avoids both $\widehat T^{5m}(\widehat Q)$ and $\widehat T^{7m}(\widehat Q)$.
	
	\medskip
	\noindent\textbf{Claim 2.} For the integer $m$ and the rectangle $\widehat Q$ constructed in Claim~1,
	\[ \widehat g^{4m}(\widehat Q)\xrightarrow{M}_h\widehat T^{5m}(\widehat Q), \qquad \widehat g^{4m}(\widehat Q)\xrightarrow{M}_h\widehat T^{7m}(\widehat Q). \]
	
	We prove both statements together. Let $b$ be either $5m$ or $7m$. We first show that every horizontal arc of $\widehat Q$ contains a subarc whose image under $\widehat g^{4m}$ crosses $\widehat T^b(\widehat Q)$ horizontally.
	
	For this, let $\alpha\subset\widehat Q$ be an arbitrary horizontal arc joining the two lateral sides of $\widehat Q$. By Claim~1, $\alpha$ contains a horizontal subarc of $\widehat V$. Since $\widehat V\in\widehat{\mathcal P}_2$, the vertical assertion of Lemma~\ref{lem:iterated-refinement-crossing} gives a further subarc whose image after two iterates crosses $\widehat T^{\nu(1)+\nu(2)}(\widehat R)$ horizontally.
	
	Whenever an arc crosses a copy of $\widehat R$ horizontally, its image contains horizontal crossings of the next two copies, by the two branches of the horseshoe. We continue this construction for $4m-(n+3)$ additional iterates. To each resulting horizontal crossing we then apply the translated generating chain of $\widehat B$. After the remaining $n+1$ iterates, we obtain horizontal crossings of translates of $\widehat B$. We concatenate these crossings using Lemma~\ref{lem:markov-concatenation} and Corollary~\ref{cor:markov-iteration}. Since $\widehat Q$ is a vertical subrectangle of $\widehat B$, each final crossing contains a horizontal crossing of the corresponding translate of $\widehat Q$. All these crossings are images of subarcs of $\alpha$ under $\widehat g^{4m}$.
	
	We now calculate their positions. A symbol $1$ records a passage from a copy of $\widehat R$ to its translate by $\widehat T$, and a symbol $2$ records a passage to its translate by $\widehat T^2$. If $(\omega(0),\ldots,\omega(n))$ is the past itinerary of $\widehat B$, its generating chain follows the symbols in the order $\omega(n),\ldots,\omega(0)$. Set
	\[ a_0=0,\qquad a_j=\sum_{k=0}^{j-1}\omega(n-k)\quad(1\leq j\leq n+1). \]
	Without translating back after each iterate, this chain is
	\[ \widehat R\leadsto\widehat T^{a_1}(\widehat B_1)\leadsto\cdots\leadsto\widehat T^{a_{n+1}}(\widehat B). \]
	Each arrow records a Markovian component and its horizontal completion, as explained after Lemma~\ref{lem:iterated-refinement-crossing}.
	
	The first two iterates and the final generating chain contribute a total displacement $\nu(1)+\nu(2)+a_{n+1}$, which lies between $n+3$ and $2(n+3)$. During the intermediate $4m-(n+3)$ iterates, the two branches produce every integer displacement between $4m-(n+3)$ and $2(4m-(n+3))$. Thus the smallest final exponent is at most $4m+(n+3)$, and the largest is at least $8m-(n+3)$. Since every integer between them occurs, the final exponents include every integer in
	\[ [\,4m+(n+3),\,8m-(n+3)\,]. \]
	Since $m>n+3$, this interval contains both $5m$ and $7m$. Thus the construction above gives horizontal crossings of both required translates.
	
	To check their boundaries, we record one of the chains of crossings ending in $\widehat T^b(\widehat Q)$ by its itinerary $(\theta(1),\ldots,\theta(4m))$. The construction gives
	\begin{equation} \label{eq:app-return-word} \theta(1)=\nu(1),\qquad \theta(2)=\nu(2),\qquad \theta(4m-j)=\omega(j)\quad(0\leq j\leq n). \end{equation}
	Write $s_0=0$ and $s_j=\theta(1)+\cdots+\theta(j)$, so that $s_{4m}=b$. This same chain applies to every horizontal arc $\alpha$ of $\widehat Q$: there is a subarc $\alpha'\subset\alpha$ following this itinerary and satisfying
	\begin{equation} \label{eq:app-return-crossing} \widehat g^{4m}(\alpha')\text{ is horizontal in }\widehat T^b(\widehat Q). \end{equation}
	
	The horizontal crossings alone do not give a Markovian intersection. We need the closure of a whole connected component of the intersection of the two interiors, with its boundary on the appropriate sides.
	
	Recall Corollary~\ref{cor:markov-component-selection-compact}: a compact subset of the intersection of two rectangles contains a horizontal Markovian component if its boundary lies on the horizontal sides of the source and the lateral sides of the receiving rectangle, and every proper horizontal arc of the source contains a horizontal subarc of the receiving rectangle lying in that compact set.
	
	Here the source rectangle is $\widehat g^{4m}(\widehat Q)$ and the receiving rectangle is $\widehat T^b(\widehat Q)$. To apply the corollary, let $Z$ be the set of final points of orbit segments starting in $\widehat Q$, following the itinerary above and ending in $\widehat T^b(\widehat Q)$:
	\begin{equation} \label{eq:app-finite-cylinder} Z=\left\{z\in\widehat g^{4m}(\widehat Q)\cap\widehat T^b(\widehat Q):\widehat g^{j-4m}(z)\in\widehat T^{s_j}(\widehat R)\text{ for }1\leq j<4m\right\}. \end{equation}
	The set $Z$ is compact and contains the crossings just constructed. We first show that the orbit points at times $1,\ldots,4m-1$ lie in the interiors of the corresponding copies of $\widehat R$.
	
	We use the two exclusions in~\eqref{eq:app-entry-exit}. Since $\widehat g$ commutes with $\widehat T$ and $s_{j+1}-s_j\in\{1,2\}$, they give
	\[ \begin{aligned} \widehat g\bigl(\widehat T^{s_j}(\partial_v\widehat R)\bigr)\cap\widehat T^{s_{j+1}}(\widehat R)&=\emptyset,\\ \widehat g\bigl(\widehat T^{s_j}(\widehat R)\bigr)\cap\widehat T^{s_{j+1}}(\partial_h\widehat R)&=\emptyset, \end{aligned}\qquad 0\leq j<4m. \]
	Fix $z\in Z$. Its orbit segment satisfies
	\[ \widehat g^{j-4m}(z)\in\widehat T^{s_j}(\widehat R),\qquad 0\leq j\leq4m. \]
	The initial and final inclusions also hold because $\widehat Q\subset\widehat R$.
	
	For $1\leq j<4m$, the point at time $j$ cannot belong to $\widehat T^{s_j}(\partial_h\widehat R)$: it is the image of a point in $\widehat T^{s_{j-1}}(\widehat R)$ and the second exclusion, applied with index $j-1$, rules out this intersection. Nor can it belong to $\widehat T^{s_j}(\partial_v\widehat R)$: the first exclusion would then force its next image outside $\widehat T^{s_{j+1}}(\widehat R)$, contrary to the choice of $z$. Therefore
	\[ \widehat g^{j-4m}(z)\in\Interior\bigl(\widehat T^{s_j}(\widehat R)\bigr),\qquad 1\leq j<4m. \]
	Since all intermediate iterates lie in the interiors of the corresponding copies of $\widehat R$, the boundary of $Z$ can only lie on the boundaries of the source and receiving rectangles. Thus
	\[ \partial Z\subset\widehat g^{4m}(\partial\widehat Q)\cup\widehat T^b(\partial\widehat Q). \]
	
	We next exclude the horizontal sides of the receiving rectangle. We have $\partial_h\widehat Q\subset\partial_h\widehat B$, and the horizontal sides of $\widehat B$ come from those of $\widehat R$ through its generating chain. Following this chain backwards through the last $n+1$ iterates gives
	\[ \widehat g^{-(n+1)}\bigl(\widehat T^b(\partial_h\widehat Q)\bigr)\subset\widehat T^{s_{4m-n-1}}(\partial_h\widehat R). \]
	Consequently, if $z\in Z$ belonged to $\widehat T^b(\partial_h\widehat Q)$, its orbit at time $4m-n-1$ would lie on a horizontal side of the corresponding copy of $\widehat R$. Since $0<4m-n-1<4m$, this contradicts the interior inclusion proved above. Hence
	\[ Z\cap\widehat T^b(\partial_h\widehat Q)=\emptyset. \]
	Claim~1 also gives
	\[ Z\cap\widehat g^{4m}(\partial_v\widehat Q)=\emptyset. \]
	Combining these exclusions with the preceding inclusion for $\partial Z$ gives
	\[ \partial Z\subset\widehat g^{4m}(\partial_h\widehat Q)\cup\widehat T^b(\partial_v\widehat Q). \]
	Every proper horizontal arc of the source is the image of a proper horizontal arc of $\widehat Q$, so~\eqref{eq:app-return-crossing} gives the required horizontal crossings in $Z$. Together with the boundary inclusion above, this verifies the hypotheses of Corollary~\ref{cor:markov-component-selection-compact}. The corollary therefore gives a whole horizontal Markovian component contained in $Z$, proving Claim~2.
	
	\medskip
	We next project the two components by $\operatorname{pr}$. This projection is injective on $\widehat Q\subset\widehat B$ and on its $\widehat T$-translates. It is also injective on $\widehat g^{4m}(\widehat Q)$, because
	\[ \operatorname{pr}\widehat g^{4m}=G^{4m}\operatorname{pr}. \]
	Each selected open component projects to an open connected subset of the intersection of the two projected interiors. Its boundary lies on the boundaries of the projected rectangles, so its image is a whole component of that intersection. The distinguished horizontal sides remain on the corresponding horizontal sides of $G^{4m}(\widetilde Q)$, and the horizontal completion projects injectively inside $T^{\ell b}(\widetilde Q)$. The boundary of the projected component still lies on the horizontal sides of $G^{4m}(\widetilde Q)$ and the lateral sides of $T^{\ell b}(\widetilde Q)$. Thus the component remains Markovian after projection.
	
	The receiving rectangles are $T^{5\ell m}(\widetilde Q)$ and $T^{7\ell m}(\widetilde Q)$, and their exponents differ by $2\ell m$. This determines the finite cover we use. Recall that $g=f^r$, and set
	\[ q=4rm,\qquad S=T^{2|\ell|m}. \]
	We translate $G^{4m}$ so that the two receiving rectangles become $S(\widetilde Q)$ and $S^2(\widetilde Q)$. If $\ell>0$, take
	\[ H=T^{-3\ell m}\circ G^{4m}. \]
	The receiving exponents become $2\ell m$ and $4\ell m$, corresponding to $S$ and $S^2$. If $\ell<0$, take instead
	\[ H=T^{-9\ell m}\circ G^{4m}. \]
	The receiving exponents become $-4\ell m$ and $-2\ell m$, corresponding to $S^2$ and $S$. In both cases, $H$ is a lift of $f^q$ and
	\[ H(\widetilde Q)\xrightarrow{M}_h S(\widetilde Q),\qquad H(\widetilde Q)\xrightarrow{M}_h S^2(\widetilde Q). \]
	
	In the finite annular cover $\check A=\widetilde A/\langle S\rangle$, the rectangle $\widetilde Q$ projects injectively by Claim~1. Its image under $H$ also projects injectively, since $H$ commutes with $S$. The same argument concerning components and their boundaries shows that the two intersections remain Markovian after projection. Both receiving rectangles now project to the same rectangle as $\widetilde Q$, and the two returns have displacements $1$ and $2$ with respect to $S$.
	
	We have obtained a geometric rotational horseshoe in this finite cover. Subsection~\ref{subsec:horseshoe-finite-cover} gives the associated invariant set and its projection to $A$. The two branches have distinct annular displacements, so their rotation interval is nondegenerate. For $f$, take the union of the first $q$ iterates of the compact set obtained for $f^q$.
\end{proof}

The construction also provides the rectangular refinements, their distinguished stable and unstable boundaries, and the periodic realizations established in the preceding sections.
	
	\bibliographystyle{amsalpha}
	\bibliography{biblio}
	
\end{document}